\documentclass[12pt]{amsart}
\usepackage{mathrsfs,amsmath,amsfonts}
\usepackage{amssymb}
\usepackage{mathtools}

\usepackage[all, cmtip]{xy} 
\usepackage{bbm}
\usepackage{bbding}
\usepackage{txfonts}
\usepackage[shortlabels]{enumitem}
\usepackage[colorlinks, final, backref=page, hyperindex]{hyperref}
\usepackage{mathrsfs}
\usepackage{amscd}
\usepackage{tikz-cd}
\usepackage{tikz}
\usepackage{forest}       
\usepackage{ulem}
\usetikzlibrary{calc}
\usetikzlibrary{arrows, shapes, chains}
\usetikzlibrary{decorations.markings}

\makeatletter

\newcommand{\nc}{\newcommand}

\nc{\delete}[1]{}

\nc{\ac}{\mathrm{\textup{!`}}}
\nc{\Alg}{{\mathrm{Alg}}}
\nc{\Lie}{{\mathrm{Lie}}}
\nc{\NR}{{\mathrm{NR}}}
\nc{\bfk}{{\mathbf k}}
\nc{\cala}{{\mathcal A}}    \nc{\calC}{{\mathcal C}}
\nc{\cald}{\mathcal{D}}     \nc{\calE}{{\mathcal E}}
\nc{\calF}{{\mathcal F}}    \nc{\calg}{{\mathcal G}}
\nc{\calh}{{\mathcal H}}    \nc{\calI}{{\mathcal I}}
\nc{\call}{{\mathcal L}}    \nc{\calm}{{\mathcal M}}
\nc{\caln}{{\mathcal N}}    \nc{\calo}{{\mathcal O}}
\nc{\calP}{{\mathcal P}}    \nc{\calr}{{\mathcal R}}
\nc{\calS}{{\mathcal S}}    \nc{\calt}{{\Omega}}
\nc{\calv}{{\mathcal V}}    \nc{\calw}{{\mathcal W}}
\nc{\calx}{{\mathcal X}}
\nc{\fraka}{{\mathfrak a}}
\nc{\frakb}{\mathfrak{b}}
\nc{\frakC}{\mathfrak{C}}
\nc{\frakg}{{\mathfrak g}}
\nc{\frakl}{{\mathfrak l}}
\nc{\fraks}{{\mathfrak s}}
\nc{\frakB}{{\mathfrak B}}
\nc{\frakm}{{\mathfrak m}}
\nc{\frakM}{{\mathfrak M}}
\nc{\frakP}{{\mathfrak P}}
\nc{\frakW}{{\mathfrak W}}
\nc{\frakX}{{\mathfrak X}}
\nc{\frakS}{{\mathfrak S}}
\nc{\frakT}{{\mathfrak{T}}}
\nc{\frakLT}{{\mathfrak{LT}}}
\nc{\frakST}{{\mathfrak{ST}}}
\nc{\frakA}{{\mathfrak A}}
\nc{\frakx}{{\mathfrak x}}

\nc{\Hom}{{\mathrm{Hom}}}
\nc{\End}{{\mathrm{End}}}
\nc{\id}{{\mathrm{id}}}
\nc{\Id}{{\mathrm{Id}}}
\nc{\MRA}{{\mathrm{MRBA}_\kappa}}
\nc{\MRL}{{\mathrm{MRBL}_\kappa}}
\nc{\MRO}{{\mathrm{MRBO}_\kappa}}
\nc{\MRBA}{{{}_\kappa\mathfrak{MRBA}}}
\nc{\MRBL}{{{}_\kappa\mathfrak{MRBL}}}
\nc{\MRBinfty}{{{}_\kappa\mathfrak{MRBA}_\infty}}
\nc{\MRBLinfty}{{{}_\kappa\mathfrak{MRBL}_\infty}}
\nc{\rmRBLA}{{{}_\lambda\mathrm{RBL}}}
\nc{\RBA}{{{}_\lambda\mathfrak{RBA}}}
\nc{\RBLA}{{{}_\lambda\mathfrak{RBL}}}
\nc{\RBinfty}{{{}_\lambda\mathfrak{RBA}_\infty}}
\nc{\RBLinfty}{{{}_\lambda\mathfrak{RBL}_\infty}}

\nc{\ot}{{\otimes}}
\nc{\pa}{\partial}
\nc{\RB}{{{}_\lambda\mathfrak{RBA}}}
\nc{\rmC}{\mathrm{C}}
\nc{\red}{\color{red}}
\nc{\blue}{\color{blue}}

\nc{\rmH}{\mathrm{H}}
\nc{\rs}{{\red\star}}
\nc{\sgn}{{\mathrm{sgn}}}

\nc{\Sh}{{\mathrm{Sh}}}

\nc{\wtm}{\widetilde{m}}
\nc{\wtmu}{\widetilde{\mu}}
\nc{\wtT}{\widetilde{T}}
\nc{\wtI}{\widetilde{I}}

\allowdisplaybreaks 

\newtheorem{thm}{Theorem}[section]
\newtheorem{prop}[thm]{Proposition}
\newtheorem{defn}[thm]{Definition}
\newtheorem{lemma}[thm]{Lemma}
\newtheorem{remark}[thm]{Remark}
\newtheorem{exam}[thm]{Example}
\newtheorem{prop-def}[thm]{Proposition-Definition}

\title{Curved deformation theory associated to the modified Yang-Baxter equation}
\author{Haihang Gu,  Kai Wang* and Guodong Zhou}

\address{Haihang Gu, Guodong Zhou
 \newline  School of Mathematical Sciences
   \newline  Key Laboratory of MEA (Ministry of Education)
   \newline   Shanghai Key laboratory of PMMP
 \newline  East China Normal University,
 \newline Shanghai 200241,
 \newline P.R. China}
\email{52275500014@stu.ecnu.edu.cn\\
gdzhou@math.ecnu.edu.cn}

\address{Kai Wang
\newline School of Mathematical Sciences
\newline University of Science and Technology of China
\newline Hefei, Anhui Province 230026
\newline P.R. China}
\email{wangkai17@ustc.edu.cn}

\date{\today}

\begin{document}
\renewcommand{\thefootnote}{\alph{footnote}}
\setcounter{footnote}{-1} \footnote{* Corresponding author.}
\setcounter{footnote}{-1} \footnote{\it{Mathematics Subject
Classification(2020)}:  
	  16E40, 
	  16S80 
	 17B38, 
	18N40, 
	18M60, 
	 18M65, 
	18M70, 
   }
\setcounter{footnote}{-1} \footnote{ \it{Keywords}:   Cohomology,  homotopy modified Rota-Baxter Lie algebra,  Koszul dual homotopy cooperad,   $L_{\infty}$-algebra,  minimal model, modified  Rota-Baxter algebra, modified Rota-Baxter operator,  operad,   Rota-Baxter algebra}

\begin{abstract}
We develop the deformation theory and the homotopy theory of modified Rota-Baxter Lie algebras from the viewpoint of the curved phenomenon associated to the modified Yang-Baxter equation. Freezing the underlying Lie bracket, the defining relation of a modified Rota-Baxter operator of weight $\kappa$ becomes an inhomogeneous quadratic equation with constant term $\kappa[-,-]$, of degree zero in the operator; accordingly, the operad $\MRBL$ of modified Rota-Baxter Lie algebras is Koszul dual to a curved homotopy cooperad $\MRBL^{\ac}$. Via the cobar construction we obtain the dg operad $\MRBLinfty$ of homotopy modified Rota-Baxter Lie algebras and show that it is a cofibrant resolution of $\MRBL$. We prove that $\MRBL$ admits a minimal model if and only if $\sqrt{-\kappa}\in \bfk$, in which case uncurving, that is, completing the square for the inhomogeneous relation, identifies $\MRBLinfty$ with the minimal model $\RBLinfty$ of the Rota-Baxter Lie operad; in general the curvature persists as the obstruction. We construct the controlling $L_\infty$-algebra $\frakC_{\MRL}(V)$, whose Maurer-Cartan elements are precisely homotopy modified Rota-Baxter Lie structures, and show that its degree-zero part is a curved dg Lie algebra whose curvature is a desuspension of the constant term $\kappa[-,-]$ and whose Maurer-Cartan equation is the operator form of the modified classical Yang-Baxter equation. Maurer-Cartan twisting then yields cohomology theories for modified Rota-Baxter operators and for modified Rota-Baxter Lie algebras, the latter being computed by the mapping cone of an explicit chain map built out of curvature-power insertions. We also treat the associative analogue and construct a morphism from the dg operad of homotopy modified Rota-Baxter associative algebras to that of homotopy modified Rota-Baxter Lie algebras.
\end{abstract}

\maketitle

\tableofcontents

\section{Introduction}
The role of curvature in Koszul duality was first understood by Positselski at the level of algebras. Classical quadratic duality relates a quadratic algebra to its dual coalgebra, and the classical bar-cobar adjunction requires the algebra to be augmented, or equivalently, its defining relations to be homogeneous quadratic. In \cite{Pos93}, Positselski discovered that a nonhomogeneous quadratic algebra, whose defining relations are allowed to contain linear and constant terms, is Koszul dual to a curved differential graded coalgebra: the coalgebra carries a distinguished curvature element which records precisely the constant term of the relations, and its differential squares to the commutator with the curvature rather than to zero. This discovery was fully developed in \cite{Pos11} into a Koszul duality between curved dg algebras and curved dg coalgebras, with the comodule-contramodule correspondence at its heart. The lesson of Positselski's work is that curvature is not a pathology to be eliminated: it is the inevitable and structural companion of inhomogeneity, at once the price and the feature of dropping the homogeneity assumption.

At the level of operads, Koszul duality was initiated by Ginzburg and Kapranov \cite{GK94} and systematically developed in the monograph \cite{LV12} of Loday and Vallette; it has become a standard machine for encoding algebraic structures and controlling their deformations: from a quadratic operad one produces a Koszul dual (co)operad, cofibrant resolutions and homotopy versions of the structure, together with a Maurer-Cartan type equation governing its deformations. The classical theory retains the same homogeneity hypothesis: the defining relations are quadratic, without linear or constant terms, so that the Koszul dual object is an ordinary (co)algebra. Many fundamental structures of mathematical physics, however, are defined by inhomogeneous relations in which a constant, degree-zero term appears. Building on Positselski's insight and on the theory of curved $A_\infty$- and $L_\infty$-algebras \cite{Get09, Pos11} and curved twisting morphisms \cite{LS12}, Hirsh and Milles \cite{HM12} developed a curved Koszul duality theory for (co)operads: the Koszul dual of an inhomogeneous quadratic object is no longer a plain (co)algebra but a curved one, endowed with a distinguished degree-zero element, the curvature, which measures the failure of the structure maps to square to zero, and the associated Maurer-Cartan equation acquires a constant term. The purpose of the present paper is to explain that the modified Yang-Baxter equation is a prototypical source of such a curved phenomenon, and to develop the deformation theory and the homotopy theory of modified Rota-Baxter Lie algebras from this viewpoint: freezing the underlying Lie bracket turns the defining relation of a modified Rota-Baxter operator into an inhomogeneous quadratic equation, the operad of modified Rota-Baxter Lie algebras is Koszul dual to a curved homotopy cooperad, and the curvature governs every aspect of the theory---the Maurer-Cartan description of the structures, their cohomology, and the very existence of a minimal model.

Let us begin by recalling how these operators appeared.
In 1983, Semenov-Tian-Shansky \cite{STS83} considered an operator version of the classical $r$-matrix which plays an
important role in studying solutions of Lax equations \cite{RSTS79, STS03}.
The setup can be stated as follows:
let $\frakg$ be a Lie algebra. A linear operator $R\in \End(\frakg)$ is  a classical
$r$-matrix if the bracket on  $\frakg$, given by
$$[X, Y]_R = [RX, Y] +[X, RY],\ \forall  X, Y\in \frakg,$$
is a Lie bracket, i.e., satisfies the Jacobi identity.  In this case, the pair $(\frakg, R) $ is called a double Lie algebra.
Two important classes of linear maps $R$ satisfying this condition were singled out by Semenov-Tian-Shansky.

The first class consists of Rota-Baxter operators (or operators satisfying the classical Yang-Baxter equation).
\begin{defn}\label{def:RB on Lie algebra} Let $\frakg$ be a Lie algebra. A linear operator $T\in \End(\frakg)$ is a Rota-Baxter operator  of weight $\lambda\in  \bfk$ if
$$[TX, TY]= T([TX, Y] +[X, TY]) +\lambda\,T([X, Y]),\ \forall  X, Y\in \frakg.$$
\end{defn}
Obviously Rota-Baxter operators of weight zero would make $(\frakg, T) $ into a double Lie algebra.
 Rota-Baxter operators  have received  much attention and have abundant subsequent developments; for a  comprehensive account, see \cite{Guo12}.

The second class consists of the so-called modified Rota-Baxter operators (or operators satisfying  the modified Yang-Baxter equation).
\begin{defn}\label{def:MRB on Lie algebra}
Let $\frakg$ be a Lie algebra. A linear operator  $R\in \End(\frakg)$ is a modified Rota-Baxter operator  of weight $\kappa\in \bfk$ if
$$
[RX,RY]= R([RX, Y] +[ X, RY]) +\kappa [X, Y],\ \forall  X, Y\in \frakg.
$$
\end{defn}
Modified Rota-Baxter operators make $(\frakg, R) $ into a double Lie algebra.

Although similar in appearance, these two classes of operators differ by a fundamental algebraic feature, which is the starting point of this paper. Regard the Lie bracket $\ell=[-,-]$ as frozen and view the defining relations as equations in the operator alone. The Rota-Baxter relation
$$
\ell\circ(T\otimes T)=T\circ\ell\circ(\Id\otimes T+T\otimes\Id)+\lambda\,T\circ\ell
$$
is homogeneous in $T$: every term contains the operator, in degrees one and two. In contrast, the modified Rota-Baxter relation, that is, the operator form of the modified classical Yang-Baxter equation (=MCYBE),
\begin{align}\label{eq:MCYBE operator form}
	\ell\circ(R\otimes R)=R\circ\ell\circ(\Id\otimes R+R\otimes\Id)+\kappa\,\ell,
\end{align}
contains an additional constant term $\kappa\,\ell$, of degree zero in $R$. By the general principle of curved Koszul duality \cite{HM12} recalled above, degree-zero terms in defining relations give rise to curvature: the algebraic object controlling such a structure carries a nontrivial $0$-ary (curvature) operation, and its Maurer-Cartan equation acquires a constant term. The purpose of the present paper is to show that the deformation theory and the homotopy theory of modified Rota-Baxter Lie algebras are governed by precisely such a curved phenomenon attached to the MCYBE, and to work out its cohomological and operadic consequences. In particular, we will show that the deformations of a modified Rota-Baxter operator are controlled by a curved dg Lie algebra whose curvature is (a desuspension of) the constant term $\kappa\,\ell$ and whose Maurer-Cartan equation is nothing but the MCYBE \eqref{eq:MCYBE operator form} itself (Proposition \ref{prop:MRBO as MC element}), and that the curvature is the only obstruction for the operad of modified Rota-Baxter Lie algebras to admit a minimal model (Theorem \ref{thm:minimal model of MRBL}).

The relation between the two classes of operators already hints at this phenomenon. In fact,  Rota-Baxter operators  and modified Rota-Baxter operators are closely related; see (\cite{EF02}, \cite{JS24}, \cite[Lemma 2.2]{ZGG19a}).  More precisely, for a Rota-Baxter operator $T$ of weight $\lambda$,  $\lambda \Id+2T$ is a modified Rota-Baxter operator of weight $-\lambda^2$, and conversely, for a modified Rota-Baxter operator $R$ of weight $\kappa$, if $\lambda= \sqrt{-\kappa}$ exists in $\bfk$, $-\frac{1}{2}(\lambda\,\Id +R)$  is a  Rota-Baxter operator of weight  $\lambda$. From the viewpoint adopted in this paper, the substitution $R\mapsto-\frac12(\lambda\,\Id+R)$ is nothing but completing the square for the inhomogeneous quadratic equation \eqref{eq:MCYBE operator form}: it eliminates the constant term $\kappa\,\ell$, that is, it kills the curvature, exactly when $-\kappa$ admits a square root in $\bfk$. The condition that $\sqrt{-\kappa}$ exists in $\bfk$ will reappear throughout this paper as the dividing line between the curved and the uncurved situations.

Compared with much research on Rota-Baxter operators, papers on modified Rota-Baxter operators are not so many, but the latter appear in a variety of contexts.
When studying Poisson-Lie groups and complete integrability,  Kosmann-Schwarzbach and Magri \cite{KSM88} realized that  the quasitriangular potentials with preassigned  invertible  ad-invariant symmetric part  are nothing but modified Rota-Baxter operators (of weight $-1$).
 Bordemann \cite{Bor90} considered   generalized   Lax equations in integrable Hamiltonian systems, where
r-matrices are   considered as left invariant torsion-free covariant
derivatives on a Lie group and the  modified Rota-Baxter operator, called solutions of the modified classical Yang-Baxter equation in that paper,
implies that the Lie group is an affine locally symmetric space.
In order to generalise the method of Adler and van Moerbeke \cite{AM94} on  the higher order Poisson
structures of the KdV hierarchy,
Ikeda used suitable solutions of
the MCYBE for applying   to  the
Lax operator of the KP hierarchy; see \cite{Ike96, Ike99}.
  Furthermore, modified Rota-Baxter operators are intimately related to particular factorization problems in the corresponding
Lie algebras and Lie groups. This factorization problem was considered by Reshetikhin
and Semenov-Tian-Shansky in the framework of the enveloping algebra of a Lie algebra
with a modified Rota-Baxter operator  to study quantum integrable systems \cite{RSTS88}. Bai, Guo and  Ni  \cite{BGN10} showed that any modified Rota-Baxter operator induces a post-Lie algebra, and a factorization theorem for group-like elements
of the completion of the Lie enveloping algebra of a post-Lie algebra was established by
Ebrahimi-Fard, Mencattini, and Munthe-Kaas in  \cite{EFM18, EFMMK17}.  Moreover, modified Rota-Baxter operators
are also useful for the construction of flat metrics and Frobenius manifolds  \cite{Sza15}, compatible Poisson structures \cite{Li99}, and supersymmetric Gel'fand-Dikii brackets \cite{Yun93}.

Ebrahimi-Fard \cite{EF02}  initiated the algebraic study of these operators by introducing analogous operators on associative algebras.
\begin{defn}[{Ebrahimi-Fard \cite{EF02}}] \label{def:MRBO on associartive algebra}
    Let $(A,\mu)$ be an associative algebra over a field $\bfk$ and $\kappa\in \bfk$. A $\bfk$-linear operator $R:A\to A $ is said to be a \textbf{modified Rota-Baxter operator} of weight $\kappa$ if it satisfies
    $$
	R(a)R(b)=R(aR(b))+R(R(a) b)+\kappa\,ab,
    $$
    for any $a,b\in A$, or in terms of maps
\begin{align}\label{eq:modified Rota-Baxter operator}
	\mu\circ(R\otimes R)=R\circ\mu\circ(\Id\otimes R)+R\circ\mu\circ(R\otimes \Id)+\kappa~\mu.
\end{align}

In this case, $(A, \mu, R)$ is called a \textbf{modified Rota-Baxter algebra of weight $\kappa$}.
\end{defn}
Guo and his coauthors \cite{ZGG19a, ZGG19b}  constructed free  (commutative) modified Rota-Baxter algebras and studied their Hopf algebra structure. Note that the defining relation \eqref{eq:modified Rota-Baxter operator} again contains a constant term $\kappa\,\mu$, so the curved phenomenon described above is also expected on the associative side; this will be confirmed in Section \ref{subsec: modified Rota-Baxter associative algebras and modified Rota-Baxter Lie algebras}.

Deformation theory and cohomology theory of  modified Rota-Baxter algebras have been studied only recently.  Jiang and Sheng \cite{JS24} studied several kinds of deformations of modified Rota-Baxter operators on Lie algebras   via lower degree  cohomology groups.  Because of the conditional equivalence of modified Rota-Baxter operators and Rota-Baxter operators recalled above, a cohomology theory of modified Rota-Baxter operators could be deduced, provided that $\sqrt{-\kappa}$ exists in $\bfk$, from that of   Rota-Baxter operators introduced in \cite{LST21, TBGS19, WZ24}; see also \cite{Das20, Das22} for the associative case. One of the goals of this paper is to develop a thorough deformation theory of  modified Rota-Baxter operators which works for an arbitrary weight $\kappa$, without assuming the existence of $\sqrt{-\kappa}$, and to compare it with that of    Rota-Baxter operators
as developed in \cite{LST21, TBGS19, WZ24}. Our approach is operadic.

By a general philosophy, the deformation theory of any given mathematical object can be described by a certain differential graded  (=dg) Lie algebra or more generally an $L_\infty$-algebra associated to the mathematical object. Therefore it is an important question to construct explicitly this dg Lie algebra
or $L_\infty$-algebra governing deformation theory of this mathematical object. Another important question about algebraic structures is to study their homotopy versions, just like $A_\infty$-algebras for usual associative algebras. The nicest result would be providing a minimal model of the operad governing an algebraic structure. When this operad is Koszul, there exists a general theory, the so-called Koszul duality for operads \cite{GJ94, GK94, LV12}, which defines a homotopy version of this algebraic structure via the cobar construction of the Koszul dual cooperad, which, in this case, is a minimal model. However, when the operad is not Koszul, for instance, the operad of Rota-Baxter algebras \cite{WZ24} and of modified Rota-Baxter algebras, and  that of  differential algebra with nonzero weight \cite{CGWZ24, GLSZ22},  essential difficulties arise and few examples of minimal models have been worked out. These two questions, say, describing controlling $L_\infty$-algebras and constructing homotopy versions, are closely related. In fact, given a cofibrant resolution, in particular, a minimal model, of
the operad in question, one can form the deformation complex of the algebraic structure and construct its $L_\infty$-structure; see \cite{DP16, Mar96, MV09a, MV09b, WZ24} for more explanation on this method.

 Wang and Zhou developed an ad hoc method in \cite{WZ24} to deal with the above two questions. Surprisingly, this method works well for many individual non-Koszul algebra structures. The idea of this method is as follows. Given an algebraic structure on a space $V$ realised as an algebra over an operad, by considering the formal deformations of this algebraic structure, we first construct the deformation complex and find an $L_\infty$-structure on the underlying graded space of this complex such that the Maurer-Cartan elements are in bijection with the algebraic structures on $V$. When $V$ is graded, we define a homotopy version of this algebraic structure as Maurer-Cartan elements in the $L_\infty$-algebra constructed above. Finally under suitable conditions, we could show that the operad governing the homotopy version is a minimal model of the original operad. Using their method, Wang and Zhou successfully found a minimal model of the operad governing Rota-Baxter algebra structures in \cite{WZ24}. Reasoning in the reverse direction, once the minimal model is established, the $L_\infty$-structure controlling deformations as well as the underlying deformation complex could be obtained theoretically following \cite{DP16, Mar96, MV09a, MV09b}, as has been done in \cite{WZ24}.

In the present paper,  we develop the deformation theory and the homotopy theory of modified Rota-Baxter Lie algebras of an arbitrary weight $\kappa$ from the operadic viewpoint, with the curved phenomenon of the MCYBE as the organizing principle. Our main results are summarized as follows.

First, we construct explicitly a symmetric homotopy cooperad $\MRBL^\ac$, called the Koszul dual homotopy cooperad of the operad $\MRBL$ of modified Rota-Baxter Lie algebras of weight $\kappa$ (Definition \ref{def:Koszul dual homotopy cooperad of MRBA}). The curved phenomenon manifests itself at this level in a particularly transparent way: the decomposition maps $\Delta_T$ take nontrivial values $(-\kappa)^{\frac{n}{2}}$ on corollas of even arity $n$, that is, exactly where a tree of weight one contributes a degree-zero term; all higher decompositions are built out of the homogeneous part of the MCYBE. We then define the symmetric dg operad $\MRBLinfty$ of homotopy modified Rota-Baxter Lie algebras as the cobar construction of $\MRBL^\ac$ (Definition \ref{def:operad of homotopy MRBA}) and prove that it is a cofibrant resolution of $\MRBL$ for every weight $\kappa$ (Theorem \ref{thm:cofibrant resolution of MRBL}). The proof uses a weight filtration whose associated graded operad is the dg operad of homotopy Rota-Baxter Lie algebras of weight $0$ \cite{CWZ26}, that is, the curvature-free shadow of $\MRBLinfty$.

Second, we exhibit an $L_\infty$-algebra structure on the graded space $\frakC_{\MRL}(V)=\frakC_{\Lie}(V)\oplus\frakC_{\MRO}(V)$ (Theorem \ref{thm:L-infinity on C_MRL}). Again the curved phenomenon is visible: the unary operation $l_1$ sends a Lie-type cochain $sh$ of even arity $2k$ to $(-\kappa)^k$ times an operator-type cochain, so that curvature powers $(-\kappa)^k$ mediate between the Lie part and the operator part of the deformation complex. Maurer-Cartan elements in this $L_\infty$-algebra are precisely homotopy modified Rota-Baxter Lie algebras (Definition \ref{def:homotopy Rota-Baxter Lie} and Proposition \ref{prop:MC element<=>MRBL}); when $V$ is concentrated in degree $0$, they are exactly modified Rota-Baxter Lie algebras of weight $\kappa$ on $V$.

Third, we develop the cohomology theory. Given a modified Rota-Baxter Lie algebra $(\frakg,\ell,R)$ of weight $\kappa$ and a module $(M,R_M)$ over it, we introduce the cochain complex $\rmC^\bullet_{\MRO}(\frakg,M)$ of the modified Rota-Baxter operator $R$ (Definition \ref{def:cohomology of modified Rota-Baxter Lie operator}), and construct a chain map $\Psi^\bullet:\rmC^\bullet_{\Lie}(\frakg,M)\to \rmC^\bullet_{\MRO}(\frakg,M)$ (Proposition \ref{prop:chain map}), which is a curvature-power series $\sum_k(-\kappa)^k(\text{insertions of }R)$. The cochain complex $\rmC^\bullet_{\MRL}(\frakg,M)$ of the modified Rota-Baxter Lie algebra is then defined as the negative shift of the mapping cone of $\Psi^\bullet$ (Definition \ref{def:cohomology of modified Rota-Baxter Lie algebra}). Twisting the $L_\infty$-algebra $\frakC_{\MRL}(\frakg)$ by the Maurer-Cartan element corresponding to $(\frakg,\ell,R)$ produces a new $L_\infty$-algebra whose underlying complex is exactly the suspension of $\rmC^\bullet_{\MRL}(\frakg)$ (Theorem \ref{thm:twisted L_infty=sC_MRBL as complex}).

Fourth, and this is the curved phenomenon in its purest form, we show that once a Lie algebra $(\frakg,\ell)$ is fixed, the graded space $\frakC_{\MRO}(\frakg)$ underlying the cochain complex of the would-be modified Rota-Baxter operator carries a curved dg Lie algebra structure whose curvature is $\overline{l_0}=-\kappa\,s^{-1}\nu$, where $\nu$ is the suspension of the bracket $\ell$ (Proposition \ref{prop:MRBO as MC element}). The Maurer-Cartan equation in this curved dg Lie algebra,
$$
\overline{l_0}-\frac12\,\overline{l_2}(\tau\otimes\tau)=0,
$$
is exactly the MCYBE \eqref{eq:MCYBE operator form}: Maurer-Cartan elements correspond bijectively to modified Rota-Baxter operators of weight $\kappa$ on $(\frakg,\ell)$, and twisting by such a Maurer-Cartan element produces the cochain complex $\rmC^\bullet_{\MRO}(\frakg)$ of the operator. This should be compared with the case of Rota-Baxter operators, where the homogeneity of the defining relation leads to an honest (uncurved) dg Lie algebra \cite{LST21, TBGS19, WZ24}.

Fifth, we prove the uncurving theorem. If $\lambda=\sqrt{-\kappa}$ exists in $\bfk$, the assignment
$$
f(T_1)=-\frac{1}{2}(\lambda\,\Id+R_1),\qquad f(\ell_n)=(-2)^{n-1}\ell_n\quad(n\geqslant 2),\qquad f(T_n)=-\frac{1}{2}R_n\quad (n\geqslant 2),
$$
induces an isomorphism of symmetric dg operads $f:\RBLinfty\to \MRBLinfty$ (Theorem \ref{thm:RBLinfty iso MRBLinfty}), where $\RBLinfty$ is the dg operad of homotopy Rota-Baxter Lie algebras \cite{CWZ26, WZ24}. In other words, completing the square at the level of operad generators removes the curvature. Conversely, the curvature is a genuine operadic obstruction: the operad $\MRBL$ admits a minimal model if and only if $\sqrt{-\kappa}$ exists in $\bfk$ (Theorem \ref{thm:minimal model of MRBL}); when this is the case, the minimal model is exactly $\MRBLinfty$, which is isomorphic to the minimal model of the Rota-Baxter operad established in \cite{CWZ26, WZ24}.

Finally, all the above results have associative analogues, presented in Section \ref{subsec: modified Rota-Baxter associative algebras and modified Rota-Baxter Lie algebras}: the dg operad $\MRBinfty$ of homotopy modified Rota-Baxter algebras is a cofibrant resolution of the operad $\MRBA$; when $\lambda=\sqrt{-\kappa}$ exists in $\bfk$, it is isomorphic to the minimal model $\RBinfty$ of the Rota-Baxter operad of weight $\lambda$ introduced in \cite{WZ24}; and the operad $\MRBA$ admits a minimal model if and only if $\sqrt{-\kappa}$ exists in $\bfk$ (Theorem \ref{thm:minimal model for MRBA}). Moreover, anti-symmetrization yields a morphism of symmetric dg operads from $\MRBLinfty$ to the regular symmetric operad of $\MRBinfty$ (Proposition \ref{prop:from MRBAinfty to MRBLinfty}), so every homotopy modified Rota-Baxter associative algebra induces a homotopy modified Rota-Baxter Lie algebra on the same underlying space.

Let us take an algebraic analogue to explain the operadic difference between  modified Rota-Baxter algebras and   Rota-Baxter algebras, which underlies the uncurving theorem.
Let $V$ be a vector space. The tensor algebra $T(V)=\bfk\oplus V\oplus V^{\otimes 2}\oplus \dots$ is the free algebra generated by $V$.
Pick a nonzero element $v_0\in V$ and choose  a splitting $V=V_1\oplus \bfk v_0$. Put $V'=V_1\oplus \bfk (v_0+ \lambda)$ with $\lambda\neq 0\in \bfk$.
Then  of course $T(V)=T(V')$, so they are different presentations of the same  $\bfk$-algebra, but  as augmented $\bfk$-algebras, different presentations have different augmentation maps!
Similarly, the operads $\MRBLinfty$ and $\RBLinfty$ become isomorphic as soon as $\sqrt{-\kappa}$ exists in $\bfk$ (Theorem \ref{thm:RBLinfty iso MRBLinfty}), yet the augmentation-compatible minimality condition remembers the curvature: the operad $\MRBL$ admits a minimal model only in the uncurved case (Theorem \ref{thm:minimal model of MRBL}).

The paper is organized as follows. In Section 2, we collect preliminaries on symmetric homotopy (co)operads, shuffle brace operations, cobar constructions and minimal models. In Section \ref{sec: the operad of modified Rota-Baxter Lie algebras}, we construct the Koszul dual homotopy cooperad $\MRBL^\ac$ and the dg operad $\MRBLinfty$ of homotopy modified Rota-Baxter Lie algebras, and prove that $\MRBLinfty$ is a cofibrant resolution of $\MRBL$ (Theorem \ref{thm:cofibrant resolution of MRBL}); we also establish the uncurving isomorphism $\RBLinfty\cong\MRBLinfty$ (Theorem \ref{thm:RBLinfty iso MRBLinfty}) and the characterization of the existence of a minimal model (Theorem \ref{thm:minimal model of MRBL}). In Section \ref{sec: from minimal model to the controlling L_infty algebras}, we describe the controlling $L_\infty$-algebra $\frakC_{\MRL}(V)$ (Theorem \ref{thm:L-infinity on C_MRL}), define homotopy modified Rota-Baxter Lie algebras as its Maurer-Cartan elements (Proposition \ref{prop:MC element<=>MRBL}), develop the cohomology theories of modified Rota-Baxter operators and of modified Rota-Baxter Lie algebras (Definitions \ref{def:cohomology of modified Rota-Baxter Lie operator} and \ref{def:cohomology of modified Rota-Baxter Lie algebra}), and establish the curved dg Lie algebra governing the MCYBE (Proposition \ref{prop:MRBO as MC element}). In Section \ref{subsec: modified Rota-Baxter associative algebras and modified Rota-Baxter Lie algebras}, we deal with the associative analogues and the passage from homotopy modified Rota-Baxter associative algebras to homotopy modified Rota-Baxter Lie algebras.

\section{Preliminaries}
\subsection{Notations}\ 

Throughout this paper, let $\bfk$ be a field of characteristic zero. All vector spaces are defined over $\bfk$, all tensor products and Hom-spaces are taken over $\bfk$, unless otherwise stated. 

A graded space $V=\bigoplus_{i\in\mathbb Z}V_i$ consists of a family of vector spaces $V_i$. Each element $v\in V_i$ is called homogeneous of degree $i$, written $|v|=i$. For a graded space $V$, the \textbf{suspension} of $V$ is defined to be the graded space $sV$ with $(sV)_{i}:=sV_{i-1}\cong V_{i-1}$. That is, $s$ can be viewed as a homogeneous map of degree 1. Similarly, the desuspension of $V$ is denoted by $s^{-1}V$ with $|s^{-1}|=-1$. In some literature, the suspension and desuspension of $V$ are denoted by $V[1]$ and $V[-1]$, respectively.

For a group (ring, algebra, etc.)~$A$, we denote the left $A$-module action by $a\cdot m$ and the right $A$-module action by $m\cdot a$, for $a\in A$ and $m\in M$. 

We will employ the Koszul sign rule to determine signs. More precisely, for a graded space $V$, the graded symmetric algebra $S(V)$ is defined to be the quotient of the graded tensor algebra $T(V)$ by the two-sided ideal $I$ generated by $x\otimes y-(-1)^{|x||y|}y\otimes x$ for all homogeneous elements $x,y\in V$. For $x_1\otimes\dots\otimes x_n\in V^{\otimes n}\subset T(V)$, its image in $S(V)$ is denoted by $x_1\odot\dots\odot x_n$. Let $\sigma\in\mathbb S_n$ be a permutation. Then the Koszul sign is given by 
$$
x_1\odot\dots\odot x_n=\varepsilon(\sigma;x_1,\dots,x_n)x_{\sigma(1)}\odot\dots\odot x_{\sigma(n)},
$$
and
$$
\chi(\sigma;x_1,\dots,x_n)=\sgn(\sigma)\varepsilon(\sigma;x_1,\dots,x_n).
$$

For a permutation $\sigma\in\mathbb S_n$, we will use the window notation, one-line notation, or write $\sigma$ as a composition of transpositions interchangeably. For example, 
\begin{align*}
    \sigma=\begin{pmatrix}
        1&2&3&4\\
        2&1&4&3
    \end{pmatrix}
    =(2,1,4,3)=2143=(1\,2)(3\,4).
\end{align*}

Let $(i_1,\dots,i_r)$ be a partition of $n$, that is, $i_1+\dots+i_r=n$ with $i_1,\dots,i_r\geqslant 1$. Then the set of \textbf{$(i_1,\dots,i_r)$-shuffles}, written $\Sh(i_1,\dots,i_r)$, is defined to be 
$$
\{\sigma\in\mathbb S_n\mid \sigma(1)<\dots<\sigma(i_1),\sigma(i_1+1)<\dots<\sigma(i_1+i_2),\dots,\sigma(i_1+\dots+i_{r-1}+1)<\dots<\sigma(n)\}.
$$

Let $\sigma\in\mathbb S_n$ and $m=m_1+\dots+m_n$. For each $i=1,\dots,n$, denote 
$b_i=(\sum_{j=1}^{i-1}m_j+1,\,\sum_{j=1}^{i-1}m_j+2,\,\dots,\,\sum_{j=1}^{i}m_j)$.
The \textbf{block permutation} $\sigma\langle m_1,\dots,m_n\rangle\in\mathbb S_m$ is then defined as
\begin{align*}
    \sigma\langle m_1,\dots,m_n\rangle=\begin{pmatrix}
        b_1&b_2&\cdots&b_n\\
        b_{\sigma(1)}&b_{\sigma(2)}&\cdots&b_{\sigma(n)}
    \end{pmatrix}
    =\begin{pmatrix}
        b_1&b_2&\cdots&b_n\\
        b_{\sigma^{-1}(1)}&b_{\sigma^{-1}(2)}&\cdots&b_{\sigma^{-1}(n)}
    \end{pmatrix}^{-1}.
\end{align*}

\subsection{Symmetric homotopy (co)operads}\label{sec: symmetric homotopy (co)operads}\ 

In this subsection, we collect some basics on symmetric homotopy (co)operads and explain how to obtain $L_\infty$-structures from homotopy operads, in particular, from convolution homotopy operads. 

Recall that a \textbf{graded $\mathbb S$-module} $\calP=\{\calP(n)\}_{n\geqslant 1}$ consists of a collection of graded spaces such that each $\calP(n)$ is a right $\bfk[\mathbb S_n]$-module. The \textbf{suspension} of $\calP$, denoted by $s\calP$, is defined to be the graded $\mathbb S$-module $\{s\calP(n)\}_{n\geqslant 1}$. Similarly one have the \textbf{desuspension} $s^{-1}\calP$ of the graded $\mathbb S$-module $\calP$.

To give a clear account of operad theory, we need to resort to the language of trees. We consider only reduced planar rooted trees and will simply refer to them as trees from now on. For a tree $T$, let $\omega(T)$ denote its \textbf{weight} (number of internal vertices) and $\alpha(T)$ its \textbf{arity} (number of leaves). We will refer to internal vertices simply as vertices unless otherwise stated. For each vertex $v$, the arity $\alpha(v)$ is the number of children of $v$. Let $\mathfrak{T}$ be the set of all trees with weight $\geqslant 1$ and arity $\geqslant 1$. For integers $n,m\geqslant 1$, define 
$$
\frakT^{(n)}:=\{T\in\frakT\mid \omega(T)=n\},\quad \frakT(m):=\{T\in\frakT\mid \alpha(T)=m\},\quad \frakT^{n}(m):=\frakT^{(n)}\cap \frakT(m).
$$ 
Since the trees are planar, the inputs of each vertex are totally ordered from left to right. This order induces a total order on the set of all vertices of any given $T\in\frakT$, which we call the \textbf{planar order} (specifically, the order obtained by traversing the outer boundary of the tree clockwise). More formally,  for any two vertices $v$ and $v'$ with root paths $r=v_0\rightarrow v_1\rightarrow\dots\rightarrow v_k=v$ and $r=v'_0\rightarrow v'_1\rightarrow\dots\rightarrow v'_l=v'$, we set $v<v'$ if and only if there is some $i$ such that $v_j=v'_j$ for all $j<i$ and $v_i<v'_i$. 

\begin{exam}
    For the tree
    \begin{align*}
        \begin{tikzpicture}[scale=0.8,descr/.style={fill=white}]
            \tikzstyle{every node}=[thick,minimum size=3pt, inner sep=1pt]
            \node(T)at(-1.7,0.5)[label=left:{$T=$}]{};
            \node(dot)at(1.7,0.4)[label=right:{,}]{};
            \node(r)at(0,-0.5)[label=below:{\tiny$r$}]{};
            \node(v1)at(0,0)[fill=black,circle,label=left:{\tiny$v_1$}]{};
            \node(v2)at(-1,0.5)[fill=black,circle,label=left:{\tiny$v_2$}]{};
            \node(v3)at(1,0.5)[fill=black,circle,label=left:{\tiny$v_3$}]{};
            \node(v4)at(0.5,1)[fill=black,circle,label=left:{\tiny$v_4$}]{};
            \node(v2-1)at(-1.5,1)[label=above:{\tiny$l_1$}]{};
            \node(v2-2)at(-1,1)[label=above:{\tiny$l_2$}]{};
            \node(v2-3)at(-0.5,1)[label=above:{\tiny$l_3$}]{};
            \node(v3-1)at(1.5,1)[label=above:{\tiny$l_6$}]{};
            \node(v4-1)at(0,1.5)[label=above:{\tiny$l_4$}]{};
            \node(v4-2)at(1,1.5)[label=above:{\tiny$l_5$}]{};
            \draw(r)--(v1);\draw(v1)--(v2);\draw(v1)--(v3);
            \draw(v2)--(v2-1);\draw(v2)--(v2-2);\draw(v2)--(v2-3);
            \draw(v3)--(v3-1);\draw(v3)--(v4);
            \draw(v4)--(v4-1);\draw(v4)--(v4-2);
        \end{tikzpicture}
    \end{align*}
    we have $T\in\frakT^{(4)}(6)$. The set of all vertices of $T$ (including the root and leaves), in planar order, is $\{r<v_1<v_2<l_1<l_2<l_3<v_3<v_4<l_4<l_5<l_6\}$.
\end{exam}

A tree $T$ is called a \textbf{labelled tree} if there is a bijective \textbf{labelling map} $\Phi$ from $\{1,2,\dots, \alpha(T)\}$ to the set of the leaves of $T$. Let  $\frakLT$ be the set of all labelled trees. 
For a tree $T\in\frakLT$, each vertex is assigned the minimum label among its descendant leaves. A tree $T$ is called \textbf{trivially labelled} if its leaf labels increase according to the planar order, and a \textbf{shuffle tree} if the labels of the children of each vertex are increasing with respect to the planar order. The set of all shuffle trees is denoted by $\frakST$. We define 
$$
\frakLT^{(n)}:=\{T\in\frakLT\mid \omega(T)=n\},\quad \frakLT(m):=\{T\in\frakLT\mid \alpha(T)=m\},\quad \frakLT^{(n)}(m):=\frakLT^{(n)}\cap\frakLT(m),
$$
and
$$
\frakST^{(n)}:=\frakLT^{(n)}\cap\frakST,\quad \frakST(m):=\frakLT(m)\cap\frakST,\quad \frakST^{(n)}(m):=\frakST^{(n)}\cap\frakST(m).
$$
Unless specified otherwise, all trees considered hereafter are labelled trees. 

There is a right $\mathbb S_n$-action on $\frakLT(n)$. For $T\in\frakLT(n)$ and $\sigma\in\mathbb S_n$, the tree $T\cdot\sigma$ is obtained from $T$ by replacing the labelling map $\Phi$ with $\Phi\circ\sigma$, or equivalently, by replacing each label $i$ with $\sigma^{-1}(i)$.

Let $T_1, T_2\in\frakLT$. We say $T_1$ and $T_2$ are \textbf{isomorphic} if there exists a bijection $\theta$ between their vertex sets such that
\begin{enumerate}
    \item $\theta$ maps leaves to leaves, internal vertices to internal vertices, and the root to the root;
    \item for each vertex $v$ of $T_1$, $\theta$ maps the children of $v$ to the children of $\theta(v)$;
    \item for each leaf $l$ of $T_1$, the label of $l$ is equal to the label of $\theta(l)$. 
\end{enumerate}
Informally, $T_1$ and $T_2$ are isomorphic if $T_2$ can be obtained by rotating $T_1$. 
For an isomorphism $\theta: T_1\rightarrow T_2$ of trees, there is an associated family of permutations $(\tau; \sigma_1,\dots,\sigma_n)$. Let $\{v_1<\dots<v_n\}$ and $\{v'_1<\dots<v'_n\}$ denote the sets of internal vertices of $T_1$ and $T_2$, respectively, under the planar order. The permutation $\tau\in\mathbb S_n$ is defined by setting  $v'_i=\theta(v_{\tau(i)})$ for each $i=1,\dots,n$. Moreover, for each vertex $v_i$ of $T_1$, let $\{w_1<\dots<w_{\alpha(v_i)}\}$ be the children of $v_i$ under the planar order, and let $\{w'_1<\dots<w'_{\alpha(v_i)}\}$ be the children of $\theta(v_i)$. The permutation $\sigma_i$ is then determined by  $w'_j=\theta(w_{\sigma_i(j)})$ for each $j=1,\dots,\alpha(v_i)$.  Note that there is a natural bijection between the isomorphism classes of trees and the set of shuffle trees.

A trivially labelled tree $T'$ is called a subtree of $T$, denoted $T'\subset T$, if $T'$ is a \textbf{divisor} of $T$ as planar trees. Define the \textbf{quotient tree} $T/T'$ to be the tree obtained by replacing $T'$ in $T$ with a corolla (i.e., a tree of weight $1$) of the same arity. The pair $(T, T')$ naturally induces a permutation $\sigma=\sigma(T, T')$ as follows.
Suppose $\omega(T)=n$ and $\omega(T')=j$. Let $\{v_1 < \dots < v_n\}$ be the set of internal vertices of $T$ under the planar order, and $v'$ be the $i$-th vertex of $T/T'$ corresponding to the corolla replacing $T'$. Define $\sigma \in \mathbb S_{n}$ to be the unique permutation such that, in the sequence
$$
(v_{\sigma(1)}, \dots, v_{\sigma(i-1)}, v_{\sigma(i)}, \dots, v_{\sigma(i+j-1)}, v_{\sigma(i+j)}, \dots, v_{\sigma(n)}),
$$
the set 
$\{v_{\sigma(i)} < \dots < v_{\sigma(i+j-1)}\}$ is precisely the set of internal vertices of $T'$ under the planar order, 
and $\{v_{\sigma(1)} < \dots < v_{\sigma(i-1)} < v' < v_{\sigma(i+j)} < \dots < v_{\sigma(n)}\}$ is the set of internal vertices of $T/T'$.

Let $\calP=\{\calP(n)\}_{n\geqslant 1}$ be a graded $\mathbb{S}$-module and $T\in \frakLT^{(n)}$ be a tree whose internal vertices are $\{v_1< \dots < v_n\}$. Define the graded space of tree tensors as
$$
\calP^{\otimes T} : = \calP(\alpha(v_1)) \otimes \calP(\alpha(v_2)) \otimes \dots \otimes \calP(\alpha(v_n)),
$$
or equivalently, an element of $\calP^{\otimes T}$ is a linear combination of trees with each vertex $v_i$ decorated by an element of $\calP(\alpha(v_i))$. Let $B$ be a $\bfk$-basis of $\calP$.  An element $x\in\calP^{\otimes T}$ is called a \textbf{tree monomial} if each vertex of $x$ is decorated by an element of $B$.
Note that for $T\in \frakT(n)$ and $\sigma \in \mathbb S_n$, it is clear that $ \calP^{\otimes T}\cong\calP^{\otimes T \cdot \sigma}$ as graded spaces.

\begin{defn} \label{def:sym homotopy operads}
	A \textbf{symmetric homotopy operad} structure on a graded $\mathbb S$-module $\calP=\{\calP(n)\}_{n\geqslant 1}$ consists of a family of operations 
    $$
    \{m_T: \calP^{\otimes T}\rightarrow \calP(\alpha(T))\}_{T\in \frakLT}
    $$ 
    with degree $|m_T|=\omega(T)-2$, such that the following conditions hold:
    \begin{enumerate}
        \item For any $T\in \frakLT^{(n)}(m)$, $\sigma\in \mathbb S_{m}$, and  $x_1\otimes\dots \otimes x_n \in \calP^{\otimes T} \cong \calP^{\otimes T\cdot \sigma}$, we have
        $$
        m_{T \cdot \sigma}(x_1 \otimes x_2  \otimes \dots \otimes x_n )=m_T(x_1\otimes x_2 \otimes  \dots \otimes x_n) \cdot \sigma.
        $$
        \item Let $\theta: T_1\rightarrow T_2$ be an isomorphism of trees in $\frakLT^{(n)}$, and let $x_1\otimes \dots \otimes x_n \in \calP^{\otimes T_1}$. Then 
        $$
        m_{T_1}(x_1 \otimes \dots \otimes x_n ) = \chi(\tau; x_1,\dots, x_n) m_{T_2}(x_{\tau(1)}\cdot\sigma_{\tau(1)} \otimes \dots \otimes x_{\tau(n)}\cdot\sigma_{\tau(n)}),
        $$
        where $(\tau;\sigma_1,\dots,\sigma_n)$ is the family of permutations induced by $\theta$.
        \item For any $T\in \frakLT$, the relation
        $$
        \sum_{T'\subset{T}}(-1)^{i-1+jk}\sgn(\sigma(T,T'))\ m_{T/T'}\circ(\Id^{\otimes {i-1}}\otimes m_{T'}\otimes \Id^{\otimes k})\circ r_{\sigma(T,T')}=0
        $$
        holds,  where $i$ is the serial number of the vertex corresponding to $T'$ in $T/T'$, $j=\omega(T')$, $k=\omega(T)-i-j+1$, and $r_{\sigma(T,T')}$ denotes the right action of $\sigma:=\sigma(T,T')$, i.e., 
        $$
        r_\sigma(x_1\otimes \dots\otimes x_n)=\varepsilon(\sigma; x_1,\dots, x_{n})x_{\sigma(1)}\otimes \dots  \otimes x_{\sigma(n)}.
        $$   
    \end{enumerate}
\end{defn}

A \textbf{strict morphism} of homotopy operads is a morphism of graded $\mathbb S$-module compatible with all operations $\{m_T\}_{T\in \frakLT}$.

Let $\calI$ be the graded $\mathbb S$-module defined by $\calI(1)=\bfk$ and $\calI(n)=0$ for $n\ne1$. Then $\calI$ is equipped with a symmetric homotopy operad structure in the natural way: namely, $m_T: \calI(1)\otimes \calI(1)\to \calI(1)$ is the identity when $T$ is the tree with two internal vertices and a unique leaf, and $m_T=0$ otherwise.

A symmetric homotopy operad $\calP$ is called \textbf{strictly unital} if there exists a strict morphism of symmetric homotopy operads $\eta: \calI\rightarrow \calP$ such that, for each $n\geqslant 1$, the compositions  
$$
\calP(n)\cong \calP(n)\otimes \calI(1)\xrightarrow{\Id\otimes \eta}\calP(n)\otimes \calP(1)\xrightarrow{m_{T_{1, i}}}\calP(n)
$$
and
$$
\calP(n)\cong \calI(1)\otimes \calP(n)\xrightarrow{\eta\otimes \Id}\calP(1)\otimes \calP(n)\xrightarrow{m_{T_2}} \calP(n)
$$
are the identity maps on $\calP(n)$. Here $T_{1,i}\in\frakLT^{(2)}(n)$ is the trivially labelled tree whose second vertex has arity $1$ and attaches to the $i$-th child of the first vertex, for $1\leqslant i\leqslant n$; and $T_2\in\frakLT^{(2)}(n)$ is the trivially labelled tree whose first vertex has arity $1$, as shown in the figure below. 

\begin{align*}
        \begin{tikzpicture}[scale=0.8,descr/.style={fill=white}]
			\tikzstyle{every node}=[thick,minimum size=3pt, inner sep=1pt]
            \node(r)at(0,-0.5){};
            \node(v1)at(0,0)[fill=black, circle,label=left:{\tiny$v_1$}]{};
            \node(v2)at(0,0.5)[fill=black, circle,label=left:{\tiny$v_2$}]{};
            \node(v1-1)at(-0.8,0.5)[label=above:{\tiny$1$},label=left:{$T_{1,i}=\ \ $}]{};
            \node(v1-2)at(0.8,0.5)[label=above:{\tiny$n$}]{};
            \node(v2-1)at(0,1)[label=above:{\tiny$i$}]{};
            \node(dot)at(0.8,0.3)[label=right:{\ \ ,}]{};
            \draw(r)--(v1);\draw(v1)--(v2);
            \draw(v1)--(v1-1);\draw(v1)--(v1-2);
            \draw(v2)--(v2-1);
            \draw[dotted](-0.4,0.3)--(0.4,0.3);
		\end{tikzpicture}\ \qquad \ 
        \begin{tikzpicture}[scale=0.8,descr/.style={fill=white}]
			\tikzstyle{every node}=[thick,minimum size=3pt, inner sep=1pt]
            \node(r)at(0,-0.5){};
            \node(v1)at(0,0)[fill=black, circle,label=left:{\tiny$v_1$}]{};
            \node(v2)at(0,0.5)[fill=black, circle,label=left:{\tiny$v_2$}]{};
            \node(v2-1)at(-0.8,1)[label=above:{\tiny$1$}]{};
            \node(v2-2)at(0.8,1)[label=above:{\tiny$n$}]{};
            \node(T2)at(-0.8,0.5)[label=left:{$T_{2}= $}]{};
            \node(dot)at(0.8,0.3)[label=right:{\ \ .}]{};
            \draw(r)--(v1);\draw(v1)--(v2);
            \draw(v2)--(v2-1);\draw(v2)--(v2-2);
            \draw[dotted](-0.4,0.8)--(0.4,0.8);
		\end{tikzpicture}
\end{align*}
A symmetric homotopy operad $\calP$ is called \textbf{augmented} if there exists a strict morphism of symmetric homotopy operads $\varepsilon: \calP\rightarrow \calI$ such that $\varepsilon \circ \eta=\Id_{\calI}$.

If a symmetric homotopy operad $\calP$ satisfies $m_T=0$ for all $T\in \frakLT$ with $\omega(T)\geqslant 3$, then $\calP$ is precisely a nonunital symmetric dg operad in the sense of Markl \cite{Mar08}, where $\{m_T\mid T\in\frakST^{(1)}\}$ and $\{m_T\mid T\in\frakST^{(2)}\}$ give its differentials and partial compositions, respectively.

There is a natural $L_\infty$-algebra associated with any symmetric homotopy operad $\calP=\{\calP(n)\}_{n\geqslant 1}$.
Let $\calP^{\prod}:= \prod_{n=1}^\infty\calP(n)$. For each $n\geqslant 1$, define operations 
$$
m_n:=\sum\limits_{T\in \frakST^{(n)}}m_T: (\calP^{\prod})^{\otimes n}\to \calP^{\prod}
$$ 
and let $l_n$ be the anti-symmetrization of $m_n$, given by 
$$
l_n(x_1\otimes \dots \otimes x_n)=\sum\limits_{\sigma\in \mathbb S_n}\chi(\sigma;x_1,\dots, x_n)m_n(x_{\sigma(1)}\otimes\dots \otimes x_{\sigma(n)}).
$$

\begin{prop}[\cite{MV09a, Van02}]\label{prop:homotopy operad->L_infty}
	Let $\calP$ be a symmetric homotopy operad. Then $(\calP^{\prod}, \{l_n\}_{n\geqslant 1})$ forms an $L_\infty$-algebra.
\end{prop}

Let $\calP(n)^{\mathbb S_n}\subset \calP(n)$ denote the invariant subspace under the right $\mathbb S_n$-action, and define $\calP_{\mathbb S}^{\prod}:=\prod_{n=1}^\infty\calP(n)^{\mathbb S_n}\subset \calP^{\prod}$. By restricting the operations $\{l_n\}_{n\geqslant 1}$ from $\calP^{\prod}$ to $\calP_{\mathbb S}^{\prod}$, we obtain the following:
\begin{prop}\label{prop:Linfty on subspace of sym homotopy operad}
    Let $\calP$ be a symmetric homotopy operad. Then $(\calP_{\mathbb S}^{\prod}, \{l_n\}_{n\geqslant 1})$ is an $L_\infty$-algebra. In particular, if $\calP$ is a symmetric dg operad, then $\calP_{\mathbb S}^{\prod}$ reduces to a dg Lie algebra.
\end{prop}

\begin{defn}
    Given a symmetric (dg) operad $\calP$, for each tree $T\in\frakLT$, the \textbf{composition along $T$ in $\calP$}
\begin{align*}
    m_\calP^T:\calP^{\otimes T}\longrightarrow \calP(\alpha(T))
\end{align*}
is defined inductively as follows:
\begin{enumerate}
    \item For the trivially labelled tree $T\in\frakLT^{(1)}(m)$ with $m\geqslant 1$, let $\sigma\in\mathbb S_m$ and $x\in\calP(m)$. We define $m_\calP^{T\cdot\sigma}(x)=x\cdot\sigma$;
    \item For $T\in\frakLT^{(2)}$, we define $m_\calP^T=m_T$;
    \item For $T\in\frakLT^{(n)}$ with $n\geqslant 3$, let $\{v_1<\dots<v_n\}$ be the set of internal vertices of $T$. Let $T'$ denote the subtree whose set of internal vertices is $\{v_1<\dots<v_{n-1}\}$. We then define $m_\calP^T=m_{T/T'}\circ(m_\calP^{T'}\otimes\Id)$, where $m_\calP^{T'}$ is given by induction.
\end{enumerate}
\end{defn}

\begin{defn}
Let $\mathcal P$ be a (nonunital) symmetric operad. For $f\in\mathcal P(m)$ and $g_j\in\mathcal P(r_j)$, $j=1,\dots,n$, with $1\leqslant n\leqslant m$, the \textbf{shuffle brace operation} of $(f; g_1,\dots,g_n)$ is defined as
\begin{align}\label{eq:shuffle brace operation}
f\{g_1,\dots,g_n\}=\sum_{T\cdot\sigma}m_{\mathcal{P}}^T(f\otimes g_1\otimes\dots\otimes g_n)\cdot\sigma,
\end{align}
where the sum is taken over all shuffle trees $T\cdot\sigma$ of the form
\begin{align*}
        \begin{tikzpicture}[scale=0.8,descr/.style={fill=white}]
			\tikzstyle{every node}=[thick,minimum size=3pt, inner sep=1pt]
            \node(r)at(0,-0.5){};
            \node(v1)at(0,0)[fill=black, circle,label=left:{\tiny$v_1$}]{};
            \node(v2)at(-1,1)[fill=black, circle,label=left:{\tiny$v_2$}]{};
            \node(v3)at(1,1)[fill=black, circle,label=right:{\tiny$v_{n+1}$}]{};
            \node(v1-1)at(-2,0.8){};\node(v1-2)at(0,1){};\node(v1-3)at(2,0.8){};
            \node(v2-1)at(-1.5,1.8){};\node(v2-2)at(-0.5,1.8){};
            \node(v3-1)at(0.5,1.8){};\node(v3-2)at(1.5,1.8){};
            \node(sigma)at(2,1)[minimum size=0pt, label=right:{$\cdot\sigma$}]{};
            \draw(r)--(v1);
            \draw(v1)--(v1-1);\draw(v1)--(v1-2);\draw(v1)--(v1-3);
            \draw(v2)--(v2-1);\draw(v2)--(v2-2);
            \draw(v3)--(v3-1);\draw(v3)--(v3-2);
            \draw[dotted](-1,0.5)--(1,0.5);
            \draw[dotted](-1.2,1.4)--(-0.8,1.4);
            \draw[dotted](1.2,1.4)--(0.8,1.4);
            \draw[dotted](-0.5,1.4)--(0.5,1.4);
            \path[-,font=\scriptsize] 
            (v1) edge node[descr]{{\tiny$i_1$}} (v2)
            edge node[descr]{{\tiny$i_n$}} (v3);
		\end{tikzpicture}
\end{align*}
Here, $T$ is a trivially labelled tree with $\alpha(v_1)=m$, $\alpha(v_{j+1})=r_j$ for $j=1,\dots n$, and $1\leqslant i_1<\dots< i_n\leqslant m$. Furthermore, for $f\in\mathcal P(m)$ and $g\in\mathcal P(n)$, we define a bracket operation
$$
[f,g]:=f\{g\}-(-1)^{|f||g|}g\{f\}\in \mathcal P(m+n-1).
$$
\end{defn}

\begin{remark}\label{rmk: brace operation and NR bracket}
	\begin{enumerate}
	    \item If $\sigma$ is the identity permutation throughout the summation in Equation \eqref{eq:shuffle brace operation}, then the shuffle brace operation reduces to the classical \textbf{brace operation}.
        \item The operation $l_2$ in the dg Lie algebra $\calP^{\prod}$ coincides exactly with the bracket operation defined above.
        \item Let $\mathcal P=\End_{sV}$ be the endomorphism symmetric operad. Then the bracket operation on $(\End_{sV}^{\prod})_{\mathbb{S}}=\prod_{n\geqslant 1}\Hom((sV)^{\odot n}, sV)$ is precisely the \textbf{Richardson-Nijenhuis bracket}, which endows $(\End_{sV}^{\prod})_{\mathbb{S}}$ with a Lie algebra structure. 
	\end{enumerate}
\end{remark}

\begin{lemma}\label{lem:shuffle brace operation on End_sV}
Let $\mathcal P=(\End_{sV})_{\mathbb S}$. For $f\in\Hom((sV)^{\odot m},sV)$, $g_i\in\Hom((sV)^{\odot r_i},sV)$ with $i=1,\dots,n$ and $1\leqslant n\leqslant m$, we have
\begin{align*}
    f\{g_1,\dots,g_n\}=\sum_{\substack{\sigma\in\Sh(r_1,\dots,r_n,m-n)\\ \sigma(1)<\sigma(r_1+1)<\dots<\sigma(r_1+\dots+r_{n-1}+1)}}f(g_1\otimes \dots \otimes g_n\otimes\Id^{\otimes m-n})r_\sigma.
\end{align*}
\end{lemma}

Dualizing the definition of symmetric homotopy operads, one obtains the notion of symmetric homotopy cooperads.

\begin{defn}
    Let $\calC=\{\calC(n)\}_{n\geqslant 1}$ be a graded $\mathbb S$-module. A \textbf{symmetric homotopy cooperad} structure on $\calC$ consists of a family of operations $\{\Delta_T: \calC(\alpha(T))\rightarrow \calC^{\otimes T }\}_{T\in\frakLT}$ with degree $|\Delta_T|=\omega(T)-2$, such that for any $c\in \calC$, $\Delta_T(c)=0$ for all but finitely many $T\in\frakLT$. Furthermore, this family of operations $\{\Delta_T\}_{T\in\frakLT}$ is required to satisfy the following conditions:
    \begin{enumerate}
        \item For any $T\in\frakLT(n)$ and $\sigma\in\mathbb S_n$, we have $\Delta_T(c)\cdot\sigma=\Delta_{T\cdot\sigma}(c\cdot\sigma)$.
        \item Let $\theta:T_1\rightarrow T_2$ be an isomorphism of trees in $\frakLT^{(n)}(m)$, and let $c\in\calC(m)$. Suppose that $\Delta_{T_1}(c)=x_1\otimes\dots\otimes x_n$. Then
        $$
        \Delta_{T_2}(c)=\chi(\tau;x_1,\dots,x_n)x_{\tau(1)}\cdot\sigma_{\tau(1)}\otimes\dots\otimes x_{\tau(n)}\cdot\sigma_{\tau(n)},
        $$
        where $(\tau;\sigma_1,\dots,\sigma_n)$ is the family of permutations induced by $\theta$.
        \item For any $T\in \frakLT$, the relation 
        $$
        \sum_{T'\subset T}\sgn\big(\sigma(T,T')^{-1}\big)(-1)^{i-1+jk} r_{\sigma(T,T')^{-1}}\circ (\Id^{\otimes i-1}\otimes \Delta_{T'}\otimes \Id^{\otimes k})\circ  \Delta_{T/T'}=0
        $$
        holds, where the indices $i,j,k$ are defined as in Definition \ref{def:sym homotopy operads}.
    \end{enumerate}
\end{defn}

The graded $\mathbb S$-module $\calI$ carries a natural symmetric homotopy cooperad structure, where $\Delta_T: \calI(1)\to  \calI(1)\otimes \calI(1)$ is given by the identity map when $T$ is the unique tree with two internal vertices and one leaf, and $\Delta_T=0$ otherwise.
A symmetric homotopy cooperad $\calC$ is called \textbf{strictly counital} if there exists a strict morphism of symmetric homotopy cooperad $\varepsilon: \calC\rightarrow \calI$ such that the compositions
$$
\calC(n)\xrightarrow{\Delta_{T_{1, i}}}\calC(n)\otimes \calC(1)\xrightarrow{\Id\otimes \varepsilon}\calC(n)\otimes \calI(1)\cong \calC(n)
$$ 
and 
$$
\calC(n)\xrightarrow{\Delta_{T_2}}\calC(1)\otimes \calC(n)\xrightarrow{\varepsilon\otimes \Id}\calI(1)\otimes \calC(n)\cong \calC(n)
$$ 
are the identity maps on $\calC(n)$, where $T_{1,i}$ and $T_2$ are the trees defined previously. Moreover, for any $T\in\frakLT^{(n)}$ with $n\geqslant 3$, the composition $(\Id^{\otimes i-1}\otimes \varepsilon \otimes\Id^{\otimes n-i})\circ\Delta_T$ is required to vanish for all $1\leqslant i\leqslant n$.

A symmetric homotopy cooperad $\calC$ is called \textbf{coaugmented} if there exists a strict morphism of symmetric homotopy cooperads $\eta:\calI\rightarrow \calC$ such that $\varepsilon\circ \eta=\Id_{\calI}$. For a coaugmented symmetric homotopy cooperad $\calC$, the graded $\mathbb S$-module $\overline{\calC}=\operatorname{ker}(\varepsilon)$, endowed with the operations $\{\overline{\Delta}_T\}_{T\in\frakLT}$ obtained by restricting $\Delta_T$ to $\overline{\calC}$, naturally inherits a symmetric homotopy cooperad structure. 

A symmetric homotopy cooperad $\calC = \{\calC(n)\}_{n\geqslant 1}$ for which the operations $\{\Delta_T\}$ vanish for all trees with $\omega(T) \geqslant 3$ reduces precisely to a noncounital symmetric dg cooperad in the sense of Markl \cite{Mar08}.

For a symmetric (dg) cooperad $\calE$ and a tree $T\in\frakLT$, one can define the \textbf{cocomposition along $T$}, denoted by  $\Delta^{T}_\calE:\calE(\alpha(T))\to \calE^{\otimes T}$, in a manner dual to the composition $m^T_\calP$ along $T$ for a symmetric (dg) operad $\calP$.

\begin{prop-def}[\cite{MV09a}]
    Let $\calC$ be a symmetric homotopy cooperad and $\calE$ be a symmetric dg cooperad. Then the graded $\mathbb S$-module $\calC\otimes \calE$, defined by $(\calC\otimes\calE)(n) := \calC(n)\otimes \calE(n)$ for $n\geqslant 1$, carries a natural symmetric homotopy cooperad structure given as follows:
	\begin{enumerate}
		\item For any $c\in\calC(n)$, $e\in\calE(n)$, and $\sigma\in\mathbb S_n$, the right $\mathbb S_n$-action on $(\calC\otimes\calE)(n)$ is defined by 
        $$
        (c\otimes e)\cdot\sigma:=(c\cdot\sigma)\otimes (e\cdot\sigma).
        $$
        \item For any tree $T\in \frakLT^{(1)}(n)$, the operation $\Delta_T^H$ on $c\otimes e \in \calC(n)\otimes \calE(n)$ is defined by 
        $$
        \Delta_T^H(c\otimes e):=\Delta_T^\calC(c)\otimes e+(-1)^{|c|}c\otimes \Delta^{\calE}_T(e).
        $$ 
		\item For any tree $T\in \frakLT^{(n)}(m)$ with $n\geqslant 2$, and for any $c\in\calC(m), e\in\calE(m)$, the operation $\Delta_T^H$ is defined by 
        $$
        \Delta_T^H(c\otimes e):=(-1)^{\sum\limits_{k=1}^{n-1}\sum\limits_{j=k+1}^n|e_k||c_j|}(c_1\otimes e_1)\otimes \dots \otimes (c_n\otimes e_n)\in (\calC\otimes \calE )^{\otimes T},
        $$ 
        where $c_1\otimes \dots\otimes c_n=\Delta_T^\calC(c)\in \calC^{\otimes T}$  and $e_1\otimes \dots \otimes e_n=\Delta^T_\calE(e)\in \calE^{\otimes T}$, with $\Delta^T_\calE$ denoting the cocomposition along $T$ in $\calE$.
	\end{enumerate}
	This new symmetric homotopy cooperad structure is called the \textbf{Hadamard product} of $\calC$ and $\calE$, and is denoted by $\calC\otimes_{\rmH}\calE$.
\end{prop-def}

Define $\calS=\mathrm{End}_{\bfk s}^c$ to be the symmetric graded cooperad whose underlying graded $\mathbb S$-module is given by $\calS(n)=\Hom\big((\bfk s)^{\otimes n},\bfk s\big)\cong\bfk \delta_n$ for $n\geqslant 1$, where $\delta_n$ is the map that sends $s^{\otimes n}$ to $s$. The $\mathbb S$-module structure of $\calS$ is given by 
$$
\delta_n\cdot\sigma:=\sgn(\sigma)\delta_n,
$$ 
for $n\geqslant 1$ and $\sigma\in\mathbb S_n$. The cooperad structure is defined by
$$
\Delta_T(\delta_n):=(-1)^{(j-1)(i-1)}\sgn(\sigma)(\delta_{n-j+1}\otimes \delta_j)\cdot\sigma\in \calS^{\otimes T}
$$ 
for any tree $T=\overline T\cdot\sigma\in\frakLT^{(2)}$ of the form
\begin{align*}
        \begin{tikzpicture}[scale=0.8,descr/.style={fill=white}]
			\tikzstyle{every node}=[thick,minimum size=3pt, inner sep=1pt]
            \node(r)at(0,-0.5){};
            \node(v1)at(0,0)[fill=black, circle,label=left:{\tiny$v_1$}]{};
            \node(v2)at(0,1)[fill=black, circle,label=left:{\tiny$v_2$}]{};
            \node(v1-1)at(-1,1){};\node(v1-2)at(1,1){};
            \node(v2-1)at(-0.5,1.6){};\node(v2-2)at(0.5,1.6){};
            \node(sigma)at(0.9,0.8)[minimum size=0pt, label=right:{$\cdot\sigma$}]{};
            \draw(r)--(v1);
            \draw(v1)--(v1-1);\draw(v1)--(v1-2);
            \draw(v2)--(v2-1);\draw(v2)--(v2-2);
            \draw[dotted](-0.5,0.5)--(0.5,0.5);
            \draw[dotted](-0.2,1.3)--(0.2,1.3);
            \path[-,font=\scriptsize] 
            (v1) edge node[descr]{{\tiny$i$}} (v2);
		\end{tikzpicture}
\end{align*}
where $\overline T$ is the trivially labelled tree with $\alpha(v_1)=n-j+1, \alpha(v_2)=j$, and $i$ denotes the incoming edge index of $v_2$ at $v_1$.

We also define $\calS^{-1}$ to be the graded symmetric cooperad whose underlying graded $\mathbb S$-module is given by $\calS^{-1}(n)=\Hom\big((\bfk s^{-1})^{\otimes n},s^{-1}\big)\cong\bfk\varepsilon_n$ for $n\geqslant 1$, where $\varepsilon_n$ is the map that sends $(s^{-1})^{\otimes n}$ to $s^{-1}$. The $\mathbb S$-module structure of $\calS^{-1}$ is given by 
$$
\varepsilon_n\cdot\sigma:=\sgn(\sigma)\varepsilon_n,
$$ 
for $n\geqslant 1$ and $\sigma\in\mathbb S_n$. The cooperad structure is defined by 
$$
\Delta_T(\varepsilon_n)=(-1)^{(j-1)(n-i-j+1)}\sgn(\sigma)(\varepsilon_{n-j+1}\otimes \varepsilon_j)\cdot\sigma\in (\calS^{-1})^{\otimes T},
$$  
where $T$ is the same tree as pictured above.
It is easy to see that $\calS\otimes_{\rmH}\calS^{-1}\cong \calS^{-1}\otimes_{\rmH}\calS=:\mathbf{Com}^\vee$. Notice that for any symmetric homotopy cooperad $\calC$, we have $\calC\otimes_\rmH \mathbf{Com}^\vee\cong\calC\cong \mathbf{Com}^\vee\otimes_\rmH \calC.$

\begin{defn}
    Let $\calC$ be a symmetric homotopy cooperad. The \textbf{operadic suspension} (resp. \textbf{desuspension}) of $\calC$ is the symmetric homotopy cooperad defined by $\calC\otimes _{\rmH} \calS$ (resp. $\calC\otimes_{\rmH}\calS^{-1}$), and is denoted by $\mathscr{S}\calC$ (resp. $\mathscr{S}^{-1}\calC$).
\end{defn}

\begin{defn}
	Let $\calC=\{\calC(n)\}_{n\geqslant 1}$ be a coaugmented symmetric homotopy cooperad. The \textbf{cobar construction} of $\calC$, denoted by $\Omega\calC$, is the free graded symmetric operad generated by the graded $\mathbb S$-module $s^{-1}\overline{\calC}$, endowed with the differential $\partial$ induced by the lifting of the linear map $\partial: s^{-1}\overline{\calC}\to \Omega\calC$ given, for $f\in \overline{\calC}(n)$, by
	$$
    \partial(s^{-1}f)=-\sum_{T\in \frakST(n)} (s^{-1})^{\otimes\omega(T)} \circ \overline\Delta_T(f).
    $$
\end{defn}

This provides an alternative definition for symmetric homotopy operads. In fact, a graded $\mathbb S$-module $\overline{\calC}=\{\overline{\calC}(n)\}_{n\geqslant 1}$ carries a symmetric homotopy cooperad structure if and only if the free graded symmetric operad generated by $s^{-1}\overline{\calC}$ (also called the cobar construction of $\calC=\overline{C}\oplus \calI$) can be  endowed with a differential making it a symmetric dg operad.

Given a symmetric homotopy cooperad and a symmetric dg operad, one can construct a new symmetric homotopy operad, called the \textbf{convolution homotopy symmetric operad}. 
\begin{prop-def}[\cite{MV09a, Van02}]\label{prop:Hom(C,P)-homotopy operad}
	Let $\calC$ be a symmetric homotopy cooperad and $\calP$ be a symmetric dg operad. Then the graded $\mathbb S$-module $\mathbf{Hom}(\calC,\calP):=\{\Hom(\calC(n), \calP(n))\}_{n\geqslant 1}$ has a natural symmetric homotopy operad structure defined as follows:
	\begin{enumerate}
		\item For any $f\in\mathbf{\Hom}(\calC,\calP)(n)$, $\sigma\in\mathbb S_n$, and $x\in\calC(n)$, the right $\mathbb S_n$-action on $\mathbf{\Hom}(\calC,\calP)(n)$ is given by
        $$
        (f\cdot\sigma)(x):=f(x\cdot\sigma^{-1})\cdot\sigma.
        $$
        \item For any $T\in \frakLT^{(1)}(n)$, $f\in\mathbf{\Hom}(\calC,\calP)(n)$, and $c\in\calC(n)$, the operation $m_T$ is given by
        $$
        m_T(f)(c):=m_T^\calP\circ f(c)-(-1)^{|f|}f\circ \Delta_T^\calC(c).
        $$
		\item For any $T\in \frakLT^{(n)}$ with $n\geqslant 2$, and for any $f_1\otimes\dots\otimes f_n\in\mathbf{\Hom}(\calC,\calP)^{\otimes T}$,  the operation $m_T$ is defined by
        $$
        m_T(f_1\otimes \dots \otimes f_n)=(-1)^{\frac{n(n-1)}{2}+1+n(\sum_{i=1}^n |f_i|)}m_{\calP}^T\circ(f_1\otimes \dots\otimes f_n)\circ \Delta_T^\calC,
        $$  
        where $m_\calP^T$ denotes the composition along $T$ in $\calP$.
	\end{enumerate}
\end{prop-def}

\begin{prop}[\cite{MV09a, Van02}]\label{prop:Linfinity give MC}
	Let $\calC$ be a coaugmented symmetric homotopy cooperad and $\calP$ be a unital symmetric dg operad. Then there is a natural bijection:
	$$
    \Hom_{udgOp}(\Omega\calC, \calP)\cong \calm\calC\left(\mathbf{Hom}(\overline{\calC},\calP)_{\mathbb S}^{\prod}\right),
    $$
	where the left-hand side is the set of morphisms of unital symmetric dg operads from $\Omega \calC$ to $\calP$ and the right-hand side is the set of Maurer-Cartan elements in the $L_\infty$-algebra $\mathbf{Hom}(\overline{\calC},\calP)_{\mathbb S}^{\prod}$.
\end{prop}

At the end of this section, we recall the notions of minimal models and Koszul dual symmetric homotopy cooperads of symmetric operads. We then explain how these concepts are related to deformation complexes and the resulting $L_\infty$-algebra structures that arise on them.

Recall that a symmetric dg operad is called \textbf{quasi-free} if its underlying graded symmetric operad is free.
\begin{defn} \label{def:minimal model} 
    A \textbf{minimal model} for a symmetric operad $\mathcal{P}$ is a quasi-free symmetric dg operad $(\mathcal{F}(M),\partial)$ together with a surjective quasi-isomorphism of symmetric operads $(\mathcal{F}(M), \partial)\overset{\sim}{\twoheadrightarrow}\mathcal{P}$, such that the symmetric dg operad $(\mathcal{F}(M), \partial)$ satisfies the following minimality conditions:
	\begin{enumerate}
		\item \label{it:min1} The differential $\partial$ is decomposable, i.e., $\partial$ maps $M$ into $\mathcal{F}(M)^{\geqslant 2}$, the subspace of $\mathcal{F}(M)$ consisting of elements of tree weight $\geqslant 2$; 
		\item \label{it:min2} The generating $\mathbb S$-module $M$ admits a decomposition $M=\bigoplus_{i\geqslant 1}M_{(i)}$ such that $\partial(M_{(k+1)})\subset \mathcal{F}\left(\bigoplus_{i=1}^kM_{(i)}\right)$ for any $k\geqslant 1$. 
\end{enumerate}
\end{defn}
If only the surjective quasi-isomorphism condition is imposed, then $(\mathcal F(M),\partial)$ is said to be a \textbf{model} of $\mathcal P$; in the terminology of model categories, it is exactly a \textbf{cofibrant resolution} of $\mathcal P$.
\begin{thm}[\cite{DV13}]\label{thm:uniqueness of minimal model}
    If a symmetric operad $\mathcal{P}$ admits a minimal model,  then it is unique up to isomorphism.
\end{thm}

For a symmetric operad $\calP$, suppose that its minimal model $\calP_\infty $ exists. Since $\calP_\infty$ is a quasi-free symmetric dg operad, it can be realized as the cobar construction $\Omega \calC$ of a coaugmented symmetric homotopy cooperad $\calC$. We call $\calC$ the \textbf{Koszul dual symmetric homotopy cooperad} of $\calP$, and denote it by $\calP^\ac$.

Let $V$ be a chain complex, and let $\End_V$ denote the symmetric dg endomorphism operad of $V$.
The \textbf{deformation complex} of $\calP$ on $V$ is defined as the underlying complex of the $L_{\infty}$-algebra $\mathbf{Hom}(\overline{\calP^\ac}, \End_V)^{\prod}_{\mathbb S}$.
A \textbf{homotopy $\calP$-structure} on the space $V$ is defined to be a morphism in $\Hom_{udgOp}(\calP_\infty, \End_V)$.
By Proposition \ref{prop:Linfinity give MC}, there is a bijection between the set of homotopy $\calP$-structures on $V$ and the set of Maurer-Cartan elements in the $L_\infty$-algebra $\mathbf{Hom}(\overline{\calP^\ac}, \End_V)^{\prod}_{\mathbb S}$.
\begin{remark}\label{rmk: sym (co)operads to nonsym (co)operads}
    If we forget all $\mathbb S_n$-actions and the labels of the leaves of the trees, the theory of symmetric homotopy (co)operads reduces to that of non-symmetric homotopy (co)operads.
\end{remark}

\section{The “minimal model'' of the operad governing
modified Rota-Baxter Lie algebras}\label{sec: the operad of modified Rota-Baxter Lie algebras}
In this section, we will explicitly construct a cofibrant resolution of the operad of modified Rota--Baxter Lie algebras. Moreover, we will give conditions under which this cofibrant resolution is minimal.

\subsection{The  minimal model  of the operad governing
  Rota-Baxter Lie algebras} \label{Subsect: The  minimal model  of the operad governing
  Rota-Baxter Lie algebra}

We first recall the construction of the minimal model of the operad of Rota--Baxter Lie algebras following \cite{CWZ26}.
\begin{defn}\label{Def: Rota-Baxter Lie algebra}
		Let $(A, \ell=[,])$ be a Lie algebra over a field $\bfk$ and
		$\lambda\in \bfk$. A linear
		operator $T: A\rightarrow A$ is said to be a \textbf{Rota-Baxter operator of
		weight $\lambda$} if it satisfies
		\begin{eqnarray}\label{Eq: Rota-Baxter relation}
			[T(a), T(b)]=T\big([ a, T(b)] + [ T(a), b]+\lambda\  [a,
			b]\big)\end{eqnarray}	
		for any $a,b \in A$, or in terms of maps
		\begin{eqnarray}\label{Eq: Rota-Baxter relation in terms of maps}
			\ell\circ (T \ot T)=T\circ \ell \circ (\Id\ot T +T \ot \Id)+\lambda\ T\circ \ell.\end{eqnarray} In this case,  $(A,\ell,T)$ is called a Rota-Baxter Lie
		algebra of weight $\lambda$. Denote by $\rmRBLA$ the category of Rota-Baxter Lie algebras of weight $\lambda$ with obvious morphisms.
	\end{defn}

%
%
%

By the definition of Rota-Baxter Lie algebras, we can see that the  operad for Rota-Baxter Lie algebras of weight $\lambda$, denoted by $\RBLA$,  is the symmetric free operad generated by a unary operator $T$ and a binary operator $\ell$ with  $\ell(12)=-\ell$ modulo the operadic relation generated by
\begin{equation}\label{Eq: RBLA relation 1}
\begin{tikzpicture}[scale=0.5,descr/.style={fill=white},baseline=(current bounding box.center)]
\tikzstyle{every node}=[thick,minimum size=3pt, inner sep=1pt]
\node(r) at (0,-0.7)[minimum size=0pt,circle]{};
\node(v0) at (0,0)[fill=black, circle,label=left:{\tiny $\ell$}]{};
\node(v1-1) at (-1,1)[fill=black, circle,label=left:{\tiny $\ell$}]{};
\node(v1-2) at(1,1)[label=mid:{\tiny $ 3$}]{};
\node(v2-1) at (-2,2)[label=mid:{\tiny $ 1$}]{};
\node(v2-2) at (0,2)[label=mid:{\tiny $ 2$}]{};
\node(s1) at (2,0.5)[label=mid:{ $ +$}]{};
\node(r') at (5,-0.7)[minimum size=0pt,circle]{};
\node(v0') at (5,0)[fill=black, circle,label=left:{\tiny $\ell$}]{};
\node(v1-1') at (4,1)[fill=black, circle,label=left:{\tiny $\ell$}]{};
\node(v1-2') at(6,1)[label=mid:{\tiny $ 1$}]{};
\node(v2-1') at (3,2)[label=mid:{\tiny $ 2$}]{};
\node(v2-2') at (5,2)[label=mid:{\tiny $ 3$}]{};
\draw(r) -- (v0);
\draw(v0)--(v1-1);
\draw(v0)--(v1-2);
\draw(v1-1)--(v2-1);
\draw(v1-1)--(v2-2);
\draw(r') -- (v0');
\draw(v0')--(v1-1');
\draw(v0')--(v1-2');
\draw(v1-1')--(v2-1');
\draw(v1-1')--(v2-2');
\node(s2) at (7,0.5)[label=mid:{ $ +$}]{};
\node(r'') at (10,-0.7)[minimum size=0pt,circle]{};
\node(v0'') at (10,0)[fill=black, circle,label=left:{\tiny $\ell$}]{};
\node(v1-1'') at (9,1)[fill=black, circle,label=left:{\tiny $\ell$}]{};
\node(v1-2'') at(11,1)[label=mid:{\tiny $ 2$}]{};
\node(v2-1'') at (8,2)[label=mid:{\tiny $ 3$}]{};
\node(v2-2'') at (10,2)[label=mid:{\tiny $ 1$}]{};
\draw(r'') -- (v0'');
\draw(v0'')--(v1-1'');
\draw(v0'')--(v1-2'');
\draw(v1-1'')--(v2-1'');
\draw(v1-1'')--(v2-2'');
		\end{tikzpicture}\end{equation}
and
\begin{equation}\label{Eq: RBLA relation 2}
\begin{tikzpicture}[scale=0.5,descr/.style={fill=white},baseline=(current bounding box.center)]
\tikzstyle{every node}=[thick,minimum size=3pt, inner sep=1pt]
\node(r) at (0,-0.7)[minimum size=0pt,circle]{};
\node(v0) at (0,0)[fill=black, circle,label=left:{\tiny $\ell$}]{};
\node(v1-1) at (-1,1)[fill=black, circle,label=left:{\tiny $T$}]{};
\node(v1-2) at (1,1)[fill=black, circle,label=left:{\tiny $T$}]{};
\node(v2-1) at (-1,2)[label=mid:{\tiny $ 1$}]{};
\node(v2-2) at (1,2)[label=mid:{\tiny $ 2$}]{};
\draw(r) -- (v0);
\draw(v0) -- (v1-1);
\draw(v0) -- (v1-2);
\draw(v1-1)--(v2-1);
\draw(v1-2)--(v2-2);
\node(s1) at (2,0.5)[label=mid:{\tiny $ -$}]{};
\node(r') at (4,-0.7)[minimum size=0pt,circle]{};
\node(v0') at (4,0)[fill=black, circle,label=left:{\tiny $T$}]{};
\node(v1') at (4,1)[fill=black, circle,label=left:{\tiny $\ell$}]{};
\node(v2-1') at (3,2)[fill=black, circle,label=left:{\tiny $T$}]{};
\node(v2-2') at (5,2)[label=mid:{\tiny $ 2$}]{};
\node(v3') at (3,3)[label=mid:{\tiny $ 1$}]{};
\draw(r') -- (v0');
\draw(v0') -- (v1');
\draw(v1')--(v2-1');
\draw(v1')--(v2-2');
\draw(v2-1')--(v3');
\node(s2) at (6,0.5)[label=mid:{\tiny $ -$}]{};
\node(r'') at (8,-0.7)[minimum size=0pt,circle]{};
\node(v0'') at (8,0)[fill=black, circle,label=left:{\tiny $T$}]{};
\node(v1'') at (8,1)[fill=black, circle,label=left:{\tiny $\ell$}]{};
\node(v2-2'') at (7,2)[label=mid:{\tiny $ 1$}]{};
\node(v2-1'') at (9,2)[fill=black, circle,label=left:{\tiny $T$}]{};
\node(v3'') at (9,3)[label=mid:{\tiny $ 2$}]{};
\draw(r'') -- (v0'');
\draw(v0'') -- (v1'');
\draw(v1'')--(v2-1'');
\draw(v1'')--(v2-2'');
\draw(v2-1'')--(v3'');
\node(s3) at (10,0.5)[label=mid:{\tiny $ -$ \large$\lambda$}]{};
\node(r''') at (12,-0.7)[minimum size=0pt,circle]{};
\node(v0''') at (12,0)[fill=black, circle,label=left:{\tiny $T$}]{};
\node(v1''') at (12,1)[fill=black, circle,label=left:{\tiny $\ell$}]{};
\node(v2-2''') at (11,2)[label=mid:{\tiny $ 1$}]{};
\node(v3''') at (13,2)[label=mid:{\tiny $ 2$}]{};
\draw(r''') -- (v0''');
\draw(v0''') -- (v1''');
\draw(v1''')--(v3''');
\draw(v1''')--(v2-2''');
\node(stop) at (13.5,0) {$.$};
\end{tikzpicture}
\end{equation}

Following  \cite{CWZ26}, the dg operad $\RBLA_\infty$ of homotopy Rota-Baxter Lie algebras of weight $\lambda$  
 is the free operad generated by the graded $\mathbb{S}$-module $s^{-1}\overline{\RBLA^\ac}$ endowed with the differential induced from the homotopy cooperad structure.
More precisely,
$$s^{-1}\overline{\RBLA^\ac}(1)=\bfk s^{-1}o_1 \ \  \text{and} \ \  s^{-1}\overline{\RBLA^\ac}(n)=\bfk s^{-1}e_n\oplus \bfk s^{-1}o_n, n\geqslant2.$$
We denote
$\ell_n = s^{-1} e_n, n\geqslant 2 \ \ \text{and}  \ \ T_n = s^{-1}o_n, n\geqslant 1.$
Then $|\ell_n|=n-2, |T_n|=n-1,$ and $\ell_n \cdot \sigma = \sgn(\sigma) \ell_n, T_n \cdot \sigma = \sgn(\sigma)T_n$ for any  $\sigma \in \mathbb S_n.$
We describe the elements of the dg operad $\RBLA_\infty$ using shuffle trees.
The generator $\ell_n (n\geqslant 2)$ is represented by a corolla with $n$ leaves and a black vertex, while the generator $T_n (n\geqslant 1)$ is represented by a corolla with $n$ leaves and a white vertex:
\begin{align*}
	\begin{tikzpicture}[scale=0.8]
		\tikzstyle{every node}=[thick,minimum size=4pt, inner sep=1pt]
		\node(r)at(0,-0.5){};
		\node(v1)at(0,0)[circle, fill=black, label=right:$\ell_n$]{};
		\node(v1-1)at(-0.8,0.8)[label=above:{\small$1$}]{};
		\node(v1-2)at(0,0.8){};
		\node(v1-3)at(0.8,0.8)[label=above:{\small$n$}]{};
		\node(dot)at(0.8,0)[label=right:{,}]{};
		\draw(r)--(v1);
		\draw(v1)--(v1-1);
		\draw(v1)--(v1-2);
		\draw(v1)--(v1-3);
		\draw [dotted] (-0.4,0.4)--(0.4,0.4);
	\end{tikzpicture}
	\hspace{1cm}
	\begin{tikzpicture}[scale=0.8]
		\tikzstyle{every node}=[thick,minimum size=4pt, inner sep=1pt]
		\node(r)at(0,-0.5){};
		\node(v1)at(0,0)[circle, draw, label=right:$T_n$]{};
		\node(v1-1)at(-0.8,0.8)[label=above:{\small$1$}]{};
		\node(v1-2)at(0,0.8){};
		\node(v1-3)at(0.8,0.8)[label=above:{\small$n$}]{};
		\node(dot)at(0.8,0)[label=right:{.}]{};
		\draw(r)--(v1);
		\draw(v1)--(v1-1);
		\draw(v1)--(v1-2);
		\draw(v1)--(v1-3);
		\draw [dotted] (-0.4,0.4)--(0.4,0.4);
	\end{tikzpicture}
\end{align*}
The action of differential operator $\partial$ on generators can be expressed by shuffle trees as follows:
\begin{align}\label{Eq: partial l_n}
	\begin{tikzpicture}[scale=0.8]
		\tikzstyle{every node}=[thick,minimum size=4pt, inner sep=1pt]
		\node(r)at(0,-0.5){};
		\node(v1)at(0,0)[circle, fill=black, label=right:$\ell_n$]{};
		\node(v1-1)at(-0.8,0.8)[label=above:{\small$1$}]{};
		\node(v1-2)at(0,0.8){};
		\node(v1-3)at(0.8,0.8)[label=above:{\small$n$}]{};
		\node(partial)at(-1,0.4){$\partial$};
		\draw(r)--(v1);
		\draw(v1)--(v1-1);
		\draw(v1)--(v1-2);
		\draw(v1)--(v1-3);
		\draw [dotted] (-0.4,0.4)--(0.4,0.4);
	\end{tikzpicture}
	\begin{tikzpicture}[scale=0.9,descr/.style={fill=white}]
		\tikzstyle{every node}=[thick,minimum size=4pt, inner sep=1pt]
		\node(r)at(0,-0.5){};
		\node(v1) at (0,0)[fill=black, circle,label=right:{\small$\ell_{n-j+1}$}]{};
		\node(v1-1) at (-0.8,0.8){};
		\node(v2) at(0,0.8)[fill=black,circle,label=right:{\small$\ell_j$}]{};
		\node(v1-2) at(0.8,0.8){};
		\node(sigma)at(0.8,0.4)[minimum size=0pt, label=right:{$\cdot\sigma$}]{};
		\node(coefficient)at(-0.8,0.4)[label=left:{$=\,\sum\limits_{j=2}^{n-1} \sum\limits_{i=1}^{n-j+1}\sum\limits_\sigma(-1)^{i+j(n-i)} \sgn(\sigma)$}]{};
		\node(dot)at(1.5,0.3)[label=right:{,}]{};
		\node(v2-1)at (-0.5,1.3){};
		\node(v2-2) at(0.5,1.3){};
		\draw(r)--(v1);
		\draw(v1)--(v1-1);
		\draw(v1)--(v1-2);
		\draw(v2)--(v2-1);
		\draw(v2)--(v2-2);
		\draw[dotted](-0.4,0.4)--(0.4,0.4);
		\draw[dotted](-0.2,1)--(0.2,1);
		\path[-,font=\scriptsize]
		(v1) edge node[descr]{{\tiny$i$}} (v2);
	\end{tikzpicture}
\end{align}

\begin{align}\label{Eq: partial T_n}
	&\begin{tikzpicture}[scale=0.8]
		\tikzstyle{every node}=[thick,minimum size=4pt, inner sep=1pt]
		\node(modify the height)at(0,-1){};
		\node(r)at(0,-0.5){};
		\node(v1)at(0,0)[circle, draw, label=right:$T_n$]{};
		\node(v1-1)at(-0.8,0.8)[label=above:{\small$1$}]{};
		\node(v1-2)at(0,0.8){};
		\node(v1-3)at(0.8,0.8)[label=above:{\small$n$}]{};
		\node(partial)at(-1,0.4){$\partial$};
		\draw(r)--(v1);
		\draw(v1)--(v1-1);
		\draw(v1)--(v1-2);
		\draw(v1)--(v1-3);
		\draw [dotted] (-0.4,0.4)--(0.4,0.4);
	\end{tikzpicture}
	\begin{tikzpicture}[scale=0.9,descr/.style={fill=white}]
		\tikzstyle{every node}=[thick,minimum size=4pt, inner sep=1pt]
		\node(r)at(0,-0.5){};
		\node(v1) at (0,0)[fill=black, circle, label=right:{\ \,\small$\ell_p$}]{};
		\node(v2) at (-1.4,1) [circle, draw, label=right:{\small$T_{r_1}$}]{};
		\node(v3) at (0,1) [circle, draw, label=right:{\small$T_{r_i}$}]{};
		\node(v4) at(1.4,1)[circle, draw, label=right:{\small$T_{r_p}$}]{};
		\node(v2-1) at(-1.9,1.5){};
		\node(v2-2) at(-0.9,1.5){};
		\node(v3-1) at(-0.5,1.5){};
		\node(v3-2) at(0.5,1.5){};
		\node(v4-1) at(0.9,1.5){};
		\node(v4-2) at(1.9,1.5){};
		\node(coefficient)at(-1.8,0.4)[label=left:{$=\ \ \sum\limits_{p=2}^n\sum\limits_{\substack{r_1+\dots+r_p=n\\r_1,\dots,r_p\geqslant 1}}\sum\limits_\sigma(-1)^{\widetilde\alpha} \sgn(\sigma)$}]{};
		\node(sigma) at(1.8,0.6)[label=right:{$\cdot\sigma$}]{};
		\draw(r)--(v1);
		\path[-,font=\scriptsize]
		(v1) edge node[descr]{{\tiny$1$}} (v2)
		edge node[descr]{{\tiny$i$}} (v3)
		edge node[descr]{{\tiny$p$}} (v4);
		\draw(v2)--(v2-1);
		\draw(v2)--(v2-2);	
		\draw(v3)--(v3-1);
		\draw(v3)--(v3-2);	
		\draw(v4)--(v4-1);
		\draw(v4)--(v4-2);
		\draw[dotted](-0.6,0.5)--(0.6,0.5);
		\draw[dotted](-1.6,1.2)--(-1.2,1.2);
		\draw[dotted](-0.2,1.2)--(0.2,1.2);
		\draw[dotted](1.2,1.2)--(1.6,1.2);
	\end{tikzpicture}\\
	&\hspace{2.6cm}
	\begin{tikzpicture}[scale=0.9,descr/.style={fill=white}]
		\tikzstyle{every node}=[thick,minimum size=4pt, inner sep=1pt]
		\node(r)at(0,-0.5){};
		\node(v1) at (0,0)[circle,draw,label=right:{\small $\ \ T_{r_1}$}]{};
		\node(v1-1) at (-1.5,0.6){};
		\node(v1-2) at(1.5,0.6){};
		\node(v2) at(0,0.8)[circle,fill=black,label=right:{\small $\ \,\ell_p$}]{};
		\node(v2-1) at(-1.5,1.4){};
		\node(v2-2) at (0,1.6){};
		\node(v2-3) at(1.5,1.4){};
		\node(v3) at (-0.8, 1.8)[circle,draw,label=right:{\small $T_{r_2}$}]{};
		\node(v3-1) at (-1.3,2.3){};
		\node(v3-2) at (-0.3,2.3){};
		\node(v4) at(0.8,1.8)[circle,draw,label=right:{\small $T_{r_q}$}]{};
		\node(v4-1) at (0.3,2.3){};
		\node(v4-2) at(1.3,2.3){};
		\node(coefficient)at(-1.5,0.6)[label=left:{$+\sum\limits_{\substack{2\leqslant p\leqslant n \\ 1\leqslant q\leqslant p}}\sum\limits_{ \substack{ r_1+\dots+r_q+p-q=n\\r_1, \dots, r_q\geqslant 1\\1\leqslant i\leqslant r_1\\1\leqslant k_1<\dots< k_{q-1}\leqslant p }}\sum\limits_\sigma(-1)^{\beta}\lambda^{p-q} \sgn(\sigma)$}]{};
		\node(sigma) at(1.5,0.8)[minimum size=0pt, label=right:{$\cdot\sigma$}]{};
		\node(dot) at(2,0.6)[label=right:{,}]{};
		\draw(r)--(v1);
		\draw(v1)--(v1-1);
		\draw(v1)--(v1-2);
		\path[-,font=\scriptsize]
		(v1) edge node[descr]{{\tiny$i$}} (v2);
		\draw(v2)--(v2-1);
		\draw(v2)--(v2-2);
		\draw(v2)--(v2-3);
		\path[-,font=\scriptsize]
		(v2) edge node[descr]{{\tiny$k_1$}} (v3)
		edge node[descr]{{\tiny$k_{q-1}$}} (v4);
		\draw(v3)--(v3-1);
		\draw(v3)--(v3-2);
		\draw(v4)--(v4-1);
		\draw(v4)--(v4-2);
		\draw[dotted](-0.7,0.4)--(0.7,0.4);
		\draw[dotted](-0.9,1.3)--(-0.5,1.3);\draw[dotted](-0.2,1.3)--(0.1,1.3);\draw[dotted](0.6,1.3)--(0.9,1.3);
		\draw[dotted](-1,2)--(-0.6,2);
		\draw[dotted](1,2)--(0.6,2);
	\end{tikzpicture}\notag
\end{align}
where all  $\sum_\sigma$ denote the summations over permutations  $\sigma \in \mathbb S_n$ that make the tree monomials into shuffle tree monomials, and the signs are given by
\begin{align}\label{Eq: sign   alpha'}
 	\widetilde\alpha&=1+\sum_{j=1}^p(p-j)(r_j-1),\\
 	\label{Eq: sign   beta'}\beta &= 1+i+\left(p+\sum\limits_{j=2}^q(r_j-1)\right)\big(r_1-i\big)+\sum\limits_{j=2}^q(r_j-1)(p-k_{j-1}).	
\end{align}

\begin{remark}
It should be noted that the graded $\mathbb{S}$-module spanned by the shuffle trees in $\RBLA_\infty$ that only have black vertices is a symmetric dg suboperad of $\RBLA_\infty$, and this suboperad is exactly the $L_\infty$ operad.
\end{remark}

The following theorem is the main result of \cite{CWZ26}:  
\begin{thm}\label{Thm: Minimal model of RBL}
	The dg operad $\RBLA_\infty$ is the minimal model of the operad $\RBLA$.
\end{thm}

\subsection{A homotopy cooperad}
\begin{defn}
	Let $(L, \ell=[-,-])$ be a Lie algebra over a field $\bfk$, and let $\kappa\in\bfk$. A linear operator $R:L\to L$ is called a \textbf{modified Rota-Baxter operator of weight $\kappa$} if it satisfies
	\begin{align*}
		[R(a),R(b)]=R\big([a,R(b)]+[R(a),b]\big)+\kappa\,[a, b]
	\end{align*}
    for all $a,b\in L$, or equivalently
    \begin{align*}
    	\ell\circ(R\otimes R)=R\circ\ell\circ(\Id\otimes R+R\otimes\Id)+\kappa\,\ell.
    \end{align*}
In this case, $(L,\ell,R)$ is called a \textbf{modified Rota-Baxter Lie algebra of weight $\kappa$}.
\end{defn}

The symmetric operad for modified Rota-Baxter Lie algebras of weight $\kappa$, denoted by $\MRBL$, is generated by a unary linear operator $R$ and a binary linear operator $\ell$ satisfying $\ell\cdot 12=\ell\cdot 21=-\ell$, modulo the operadic relations
$$
(\ell\circ_1\ell)\cdot 123+(\ell\circ_1\ell)\cdot 312+(\ell\circ_1\ell)\cdot231
$$
and
$$
(\ell\circ_1 R)\circ_2 R -(R\circ_1\ell)\circ_1 R-(R\circ_1\ell)\circ_2 R-\kappa\,\ell.
$$
Here the partial composition $\circ_i$ is defined, for an $n$-ary operation $f$, by 
$$
f\circ_i g:=f(\Id^{\otimes i-1}\otimes g\otimes\Id^{\otimes n-i}).
$$

Now we construct a symmetric homotopy cooperad, denoted by $\MRBL^\ac$, which can be regarded as the Koszul dual of $\MRBL$. We will prove that the cobar construction of $\MRBL^\ac$ is a cofibrant resolution of $\MRBL$, and in fact is the minimal model under a mild condition. This justifies the name ``Koszul dual" for this symmetric homotopy cooperad.

Define a graded $\mathbb S$-module $\mathscr{S}(\MRBL^\ac)$ by 
$$
\mathscr{S}(\MRBL^\ac)(n):=\bfk\,u_n\oplus \bfk\,v_n\quad (n\geqslant 1),\qquad |u_n|=0,\quad |v_n|=1,
$$ 
with trivial $\mathbb S_n$-action. We then equip $\mathscr{S}(\MRBL^\ac)$ with a coaugmented symmetric homotopy cooperad structure using the language of planar labelled trees. Note that every labelled tree of arity $n\geqslant 1$ can be written uniquely as $T=\overline T\cdot\sigma$, where $\overline T$ is a trivially labelled tree and $\sigma\in\mathbb S_n$ records the labelling of $T$. Now consider labelled trees of arity $n$ in the following list:

\begin{enumerate}
	\item[(I)] Trees of weight one: these trees are just corollas, and their arity $n$ is required to be even. These trees can be pictured as 
	\begin{align*}
		\begin{tikzpicture}[scale=0.9,descr/.style={fill=white}]
			\tikzstyle{every node}=[thick,minimum size=3pt, inner sep=1pt]
            \node(r)at(0,-0.5){};
			\node(v1)at(0,0)[fill=black,circle,label=right:{\tiny$n$}]{};
			\node(v1-1)at(-0.8,0.5){};
			\node(v1-2)at(0.8,0.5){};
			\node(sigma) at (0.8,0.1)[minimum size=0pt,label=right:{$\cdot\sigma$}]{};
            \node(dot)at(1.5,0)[label=right:{.}]{};
            \draw(r)--(v1);
			\draw(v1)--(v1-1);
			\draw(v1)--(v1-2);
			\draw[dotted](-0.4,0.3)--(0.4,0.3);
		\end{tikzpicture}
	\end{align*}
	
	\item[(II)] Trees of weight two: in these trees, the second vertex has arity $j$ and is attached to the $i$-th leaf of the first vertex. These trees can be pictured as
	\begin{align*}
		\begin{tikzpicture}[scale=0.9,descr/.style={fill=white}]
			\tikzstyle{every node}=[thick,minimum size=3pt, inner sep=1pt]
            \node(r)at(0,-0.5){};
			\node(v1) at (0,0)[fill=black, circle,label=right:{\tiny$n-j+1$}]{};
			\node(v1-1) at (-0.8,0.5){};
			\node(v2) at(0,0.8)[fill=black,circle,label=right:{\tiny$j$}]{};
			\node(v1-2) at(0.8,0.5)[minimum size=0pt, label=right:{$\cdot\sigma$}]{};
            \node(dot)at(1.5,0.3)[label=right:{,}]{};
			\node(v2-1)at (-0.5,1.3){};
			\node(v2-2) at(0.5,1.3){};
            \draw(r)--(v1);
			\draw(v1)--(v1-1);
			\draw(v1)--(v1-2);
			\draw(v2)--(v2-1);
			\draw(v2)--(v2-2);
			\draw[dotted](-0.4,0.4)--(0.4,0.4);
			\draw[dotted](-0.2,1.1)--(0.2,1.1);
			\path[-,font=\scriptsize]
			(v1) edge node[descr]{{\tiny$i$}} (v2);
		\end{tikzpicture}
	\end{align*}
    where $1\leqslant j\leqslant n$ and $1\leqslant i\leqslant n-j+1$.
	
	\item[(III)] Trees of weight $q+1\geqslant 3$ of ``height" two: in these trees, the first vertex has arity $p$. There are $q$ vertices of arities $r_1,\dots, r_q$, respectively, in the second level. The vertex of arity $r_j$ is attached to the $i_j$-th leaf of the first vertex, for $1\leqslant j\leqslant q$. Moreover, the integers $p$ and $q$ are required to satisfy $2\mid(p-q)$. These trees can be pictured as
	\begin{eqnarray*}
		\begin{tikzpicture}[scale=0.9,descr/.style={fill=white}]
			\tikzstyle{every node}=[thick,minimum size=3pt, inner sep=1pt]
            \node(r)at(0,-0.5){};
			\node(v1) at (0,0)[fill=black, circle, draw, label=right:{\tiny$p$}]{};
			\node(v1-1) at(-2,1){};
			\node(v2) at (-0.8,1) [fill=black, circle, draw, label=right:{\tiny$r_1$}]{};
			\node(v1-2) at (0,1){};
			\node(v3) at(0.8,1)[fill=black, circle, draw, label=right:{\tiny$r_q$}]{};
			\node(v1-3) at(2,1){};
            \node(sigma) at(2,0.8)[label=right:{$\cdot\sigma$}]{};
            \node(dot) at(2.5,0.6)[label=right:{,}]{};
			\node(v2-1) at(-1.3,1.5){};
			\node(v2-2) at (-0.3,1.5){};
			\node(v3-1) at (0.3,1.5){};
			\node(v3-2) at(1.3,1.5){};
            \draw(r)--(v1);
			\draw(v1)--(v1-1);
			\draw(v1)--(v1-2);
			\draw(v1)--(v1-3);
			\draw(v2)--(v2-1);
			\draw(v2)--(v2-2);	
			\draw(v3)--(v3-1);
			\draw(v3)--(v3-2);
			\draw[dotted](-1,0.5)--(-0.6,0.5);
			\draw[dotted](1,0.5)--(0.6,0.5);
			\draw[dotted](-0.3,0.5)--(0.3,0.5);
			\draw[dotted](-0.6,1.2)--(-1,1.2);
			\draw[dotted](0.6,1.2)--(1,1.2);
			\path[-,font=\scriptsize]
			(v1) edge node[descr]{{\tiny$i_1$}} (v2)
			edge node[descr]{{\tiny$i_q$}} (v3);
		\end{tikzpicture}
	\end{eqnarray*}
	where $2\leqslant q\leqslant p$, $2\mid(p-q)$, $1\leqslant i_1<\dots< i_q\leqslant p$, $r_1+\dots+r_q+p-q=n$, and $r_j\geqslant 1$ for each $1\leqslant j\leqslant q$. 
	
	\item[(IV)] Trees of weight $q+1\geqslant 3$ of ``height" three: in these trees, each of the first two levels have exactly one vertex. The first vertex has arity $r_1$. The second vertex has arity $p$ and is attached to the $i$-th leaf of the first vertex. There are $q-1$ vertices with arities $r_2,\dots,r_q$, respectively, in the third level. And the vertex having arity $r_j$ is connected with the $k_{j-1}$-th leaf of the second vertex for $2\leqslant j\leqslant q$. Moreover, the integers $p$ and $q$ are required to satisfy $2\mid(p-q)$. These trees can be pictured as:
	\begin{eqnarray*}
		\begin{tikzpicture}[scale=0.9,descr/.style={fill=white}]
			\tikzstyle{every node}=[thick,minimum size=3pt, inner sep=1pt]
            \node(r)at(0,-0.5){};
			\node(v1) at (0,0)[circle,fill=black,label=right:{\tiny $\ r_1$}]{};
			\node(v1-1) at (-1.6,0.6){};
			\node(v1-2) at(1.6,0.6){};
			\node(v2) at(0,0.8)[circle,fill=black,label=right:{\tiny $\ p$}]{};
			\node(v2-1) at(-1.6,1.4){};
			\node(v2-2) at (0,1.6){};
			\node(v2-3) at(1.6,1.4){};
			\node(v3) at (-0.8, 1.8)[circle,fill=black,label=right:{\tiny $r_2$}]{};
			\node(v3-1) at (-1.3,2.3){};
			\node(v3-2) at (-0.3,2.3){};
			\node(v4) at(0.8,1.8)[circle,fill=black,label=right:{\tiny $r_q$}]{};
			\node(v4-1) at (0.3,2.3){};
			\node(v4-2) at(1.3,2.3){};
			\node(sigma) at(1.5,0.8)[minimum size=0pt, label=right:{$\cdot\sigma$}]{};
            \node(dot) at(2,0.6)[label=right:{,}]{};
            \draw(r)--(v1);
			\draw(v1)--(v1-1);
			\draw(v1)--(v1-2);
			\path[-,font=\scriptsize]
			(v1) edge node[descr]{{\tiny$i$}} (v2);
			\draw(v2)--(v2-1);
			\draw(v2)--(v2-2);
			\draw(v2)--(v2-3);
			\path[-,font=\scriptsize]
			(v2) edge node[descr]{{\tiny$k_1$}} (v3)
			edge node[descr]{{\tiny$k_{q-1}$}} (v4);
			\draw(v3)--(v3-1);
			\draw(v3)--(v3-2);
			\draw(v4)--(v4-1);
			\draw(v4)--(v4-2);
			\draw[dotted](-0.7,0.4)--(0.7,0.4);
			\draw[dotted](-0.9,1.3)--(-0.5,1.3);\draw[dotted](-0.2,1.3)--(0.1,1.3);\draw[dotted](0.6,1.3)--(0.9,1.3);
			\draw[dotted](-1,2)--(-0.6,2);
			\draw[dotted](1,2)--(0.6,2);
		\end{tikzpicture}
	\end{eqnarray*}
where $2\leqslant q\leqslant p$, $2\mid(p-q)$, $1\leqslant k_1<\dots<k_{q-1}\leqslant p$, $1\leqslant i\leqslant r_1$, $r_1+\dots+r_q+p-q=n$ and $r_j\geqslant 1$ for all $1\leqslant j\leqslant q$.
\end{enumerate}

\begin{remark}
	Note that setting $q=0$ in trees of types $\mathrm{(III)}$ and $\mathrm{(IV)}$ reduces them to type $\mathrm{(I)}$, while setting $q=1$ reduces them to type $\mathrm{(II)}$. This also clarifies that the weight $\leqslant 2$ cases in the homotopy cooperad structure below are special cases of higher weights.
\end{remark}
Define a family of operations $\{\Delta_T: \mathscr{S}(\MRBL^\ac)\rightarrow \mathscr{S}({\MRBL^\ac})^{\ot T}\}_{T\in \frakLT}$ as follows:
\begin{enumerate}
	\item For a tree $T$ of type (I), define 
	\begin{align*}
		\begin{tikzpicture}[scale=0.9,descr/.style={fill=white}]
			\tikzstyle{every node}=[thick,minimum size=5pt, inner sep=1pt]
			\node(Delta) at(-0.8,0.2)[minimum size=0pt, label=left:{$\Delta_T(v_n)=(-\kappa)^{\frac{n}{2}}$}]{};
            \node(r)at(0,-0.8){};
			\node(v1) at (0,0)[draw,rectangle]{{\small $u_n$}};
			\node(v1-1) at (-0.8,0.8){};
			\node(v1-2) at (0.8,0.8){};
			\node(sigma) at(0.6,0.2)[minimum size=0pt, label=right:{$\cdot\sigma$}]{};
            \node(dot)at(1.1,0)[label=right:{.}]{};
            \draw(r)--(v1);
			\draw(v1)--(v1-1);
			\draw(v1)--(v1-2);
			\draw[dotted](-0.4,0.4)--(0.4,0.4);
		\end{tikzpicture}
	\end{align*}
	
	\item For a tree $T$ of type (II), define
	\begin{align*}
		\begin{tikzpicture}[scale=0.9,descr/.style={fill=white}]
			\tikzstyle{every node}=[thick,minimum size=5pt, inner sep=1pt]
			\node(Delta) at(-1.2,0.6)[minimum size=0pt, label=left:{$\Delta_T(u_n)=$}]{};
            \node(r)at(0,-0.8){};
			\node(v1) at (0,0)[draw,rectangle]{{\small $u_{n-j+1}$}};
			\node(v1-1) at (-1,0.8){};
			\node(v1-2) at(1,0.8){};
			\node(v2) at(0,1)[draw,rectangle]{\small$u_j$};
			\node(v2-1)at (-0.8,1.8){};
			\node(v2-2) at(0.8,1.8){};
            \node(sigma)at(1,0.6)[minimum size=0pt, label=right:{$\cdot\sigma$}]{};
            \node(dot)at(1.5,0.4)[label=right:{.}]{};
            \draw(r)--(v1);
			\draw(v1)--(v1-1);
			\draw(v1)--(v1-2);
			\draw(v2)--(v2-1);
			\draw(v2)--(v2-2);
			\draw[dotted](-0.4,1.4)--(0.4,1.4);
			\draw[dotted](-0.5,0.5)--(-0.1,0.5);
			\draw[dotted](0.1,0.5)--(0.5,0.5);
			\path[-,font=\scriptsize]
			(v1) edge node[descr]{{\tiny$i$}} (v2);
		\end{tikzpicture}
	\end{align*}
	If $2\nmid (j-1)$ and $2\mid(n-j)$, define 
    \begin{align*}
		\begin{tikzpicture}[scale=0.9,descr/.style={fill=white}]
			\tikzstyle{every node}=[thick,minimum size=5pt, inner sep=1pt]
			\node(Delta) at(-1.2,0.6)[minimum size=0pt, label=left:{$\Delta_T(v_n)=(-\kappa)^{\frac{n-j}{2}}$}]{};
            \node(r)at(0,-0.8){};
			\node(v1) at (0,0)[draw,rectangle]{{\small $u_{n-j+1}$}};
			\node(v1-1) at (-1,0.8){};
			\node(v1-2) at(1,0.8){};
			\node(v2) at(0,1)[draw,rectangle]{\small$v_j$};
			\node(v2-1)at (-0.8,1.8){};
			\node(v2-2) at(0.8,1.8){};
            \node(sigma)at(1,0.6)[minimum size=0pt, label=right:{$\cdot\sigma$}]{};
            \node(dot)at(1.5,0.4)[label=right:{.}]{};
            \draw(r)--(v1);
			\draw(v1)--(v1-1);
			\draw(v1)--(v1-2);
			\draw(v2)--(v2-1);
			\draw(v2)--(v2-2);
			\draw[dotted](-0.4,1.4)--(0.4,1.4);
			\draw[dotted](-0.5,0.5)--(-0.1,0.5);
			\draw[dotted](0.1,0.5)--(0.5,0.5);
			\path[-,font=\scriptsize]
			(v1) edge node[descr]{{\tiny$i$}} (v2);
		\end{tikzpicture}
	\end{align*}
If $2\mid (j-1)$ and $2\nmid(n-j)$, define
	\begin{align*}
		\begin{tikzpicture}[scale=0.9,descr/.style={fill=white}]
			\tikzstyle{every node}=[thick,minimum size=5pt, inner sep=1pt]
			\node(Delta) at(-1.2,0.6)[minimum size=0pt, label=left:{$\Delta_T(v_n)=(-\kappa)^{\frac{j-1}{2}}$}]{};
            \node(r)at(0,-0.8){};
			\node(v1) at (0,0)[draw,rectangle]{{\small $v_{n-j+1}$}};
			\node(v1-1) at (-1,0.8){};
			\node(v1-2) at(1,0.8){};
			\node(v2) at(0,1)[draw,rectangle]{\small$u_j$};
			\node(v2-1)at (-0.8,1.8){};
			\node(v2-2) at(0.8,1.8){};
            \node(sigma)at(1,0.6)[minimum size=0pt, label=right:{$\cdot\sigma$}]{};
            \node(dot)at(1.5,0.4)[label=right:{.}]{};
            \draw(r)--(v1);
			\draw(v1)--(v1-1);
			\draw(v1)--(v1-2);
			\draw(v2)--(v2-1);
			\draw(v2)--(v2-2);
			\draw[dotted](-0.4,1.4)--(0.4,1.4);
			\draw[dotted](-0.5,0.5)--(-0.1,0.5);
			\draw[dotted](0.1,0.5)--(0.5,0.5);
			\path[-,font=\scriptsize]
			(v1) edge node[descr]{{\tiny$i$}} (v2);
		\end{tikzpicture}
	\end{align*}
 If $2\mid (j-1)$ and $2\mid(n-j)$, define 
	\begin{align*}
	    \begin{tikzpicture}[scale=0.9,descr/.style={fill=white}]
			\tikzstyle{every node}=[thick,minimum size=5pt, inner sep=1pt]
			\node(Delta) at(-1.2,0.6)[minimum size=0pt, label=left:{$\Delta_T(v_n)=(-\kappa)^{\frac{n-j}{2}}$}]{};
            \node(r)at(0,-0.8){};
			\node(v1) at (0,0)[draw,rectangle]{{\small $u_{n-j+1}$}};
			\node(v1-1) at (-1,0.8){};
			\node(v1-2) at(1,0.8){};
			\node(v2) at(0,1)[draw,rectangle]{\small$v_j$};
			\node(v2-1)at (-0.8,1.8){};
			\node(v2-2) at(0.8,1.8){};
            \node(sigma)at(1,0.6)[minimum size=0pt, label=right:{$\cdot\sigma$}]{};
            \draw(r)--(v1);
			\draw(v1)--(v1-1);
			\draw(v1)--(v1-2);
			\draw(v2)--(v2-1);
			\draw(v2)--(v2-2);
			\draw[dotted](-0.4,1.4)--(0.4,1.4);
			\draw[dotted](-0.5,0.5)--(-0.1,0.5);
			\draw[dotted](0.1,0.5)--(0.5,0.5);
			\path[-,font=\scriptsize]
			(v1) edge node[descr]{{\tiny$i$}} (v2);
		\end{tikzpicture}
        \begin{tikzpicture}[scale=0.9,descr/.style={fill=white}]
			\tikzstyle{every node}=[thick,minimum size=5pt, inner sep=1pt]
			\node(Delta) at(-1.2,0.6)[minimum size=0pt, label=left:{$+\,(-\kappa)^{\frac{j-1}{2}}$}]{};
            \node(r)at(0,-0.8){};
			\node(v1) at (0,0)[draw,rectangle]{{\small $v_{n-j+1}$}};
			\node(v1-1) at (-1,0.8){};
			\node(v1-2) at(1,0.8){};
			\node(v2) at(0,1)[draw,rectangle]{\small$u_j$};
			\node(v2-1)at (-0.8,1.8){};
			\node(v2-2) at(0.8,1.8){};
            \node(sigma)at(1,0.6)[minimum size=0pt, label=right:{$\cdot\sigma$}]{};
            \node(dot)at(1.5,0.4)[label=right:{.}]{};
            \draw(r)--(v1);
			\draw(v1)--(v1-1);
			\draw(v1)--(v1-2);
			\draw(v2)--(v2-1);
			\draw(v2)--(v2-2);
			\draw[dotted](-0.4,1.4)--(0.4,1.4);
			\draw[dotted](-0.5,0.5)--(-0.1,0.5);
			\draw[dotted](0.1,0.5)--(0.5,0.5);
			\path[-,font=\scriptsize]
			(v1) edge node[descr]{{\tiny$i$}} (v2);
		\end{tikzpicture}
	\end{align*}
	
	\item For a tree $T$ of type (III), define
	\begin{align*}
		\begin{tikzpicture}[scale=0.9,descr/.style={fill=white}]
		\tikzstyle{every node}=[thick,minimum size=5pt, inner sep=1pt]
		\node(partial) at (-1.6,0.6)[minimum size=0pt, label=left:{$\Delta_T(v_n)=(-1)^{\frac{q(q-1)}{2}}(-\kappa)^{\frac{p-q}{2}}$}]{};
        \node(r)at(0,-0.8){};
		\node(v1) at (0,0)[rectangle, draw]{\small $u_p$};
		\node(v2) at(-0.8,1)[rectangle, draw]{\small$v_{r_1}$};
		\node(v3) at(0.8, 1)[rectangle, draw]{\small$v_{r_q}$};
		\node(v1-1) at (-1.5,0.8){};
		\node(v1-2) at (0,1){};
		\node(v1-3)at (1.5,0.8){};
		\node(v2-1) at (-1.3,1.8){};
		\node(v2-2) at (-0.3,1.8){};
		\node(v3-1) at (1.3,1.8){};
		\node(v3-2) at (0.3,1.8){};
        \node(sigma)at(1.5,0.6)[minimum size=0pt, label=right:{$\cdot\sigma$}]{};
        \node(dot)at(2,0.4)[label=right:{.}]{};
		\draw[dotted](-0.7,0.5)--(-0.4,0.5);
		\draw[dotted](-0.2,0.5)--(0.2,0.5);
		\draw[dotted](0.4,0.5)--(0.7,0.5);
		\draw[dotted](-1,1.4)--(-0.6,1.4);
		\draw[dotted](1,1.4)--(0.6,1.4);
        \draw(r)--(v1);
		\draw(v1)--(v1-1);
		\draw(v1)--(v1-2);
		\draw(v1)--(v1-3);
		\draw(v2)--(v2-1);
		\draw(v2)--(v2-2);
		\draw(v3)--(v3-1);
		\draw(v3)--(v3-2);
		\path[-,font=\scriptsize]
		(v1) edge node[descr]{{\tiny$i_1$}} (v2)
		edge node[descr]{{\tiny $i_q$}}(v3);
	\end{tikzpicture}
	\end{align*}
	\item For a tree $T$ of type (IV), define
	\begin{align*}
		\begin{tikzpicture}[scale=0.9,descr/.style={fill=white}]
			\tikzstyle{every node}=[minimum size=4pt, inner sep=1pt]
			\node(Delta) at (-1.8,1)[minimum size=0pt, label=left:{$\Delta_T(v_n)=(-1)^\frac{q(q-1)}{2}(-\kappa)^{\frac{p-q}{2}}$}]{};
            \node(r)at(0,-0.8){};
			\node(v1) at (0,0)[rectangle,draw]{\small $v_{r_1}$};
			\node(v1-1) at (-1.5,0.8){};
			\node(v1-2) at(1.5,0.8){};
			\node(sigma) at(1.6,1)[minimum size=0pt, label=right:{$\cdot\sigma$}]{};
            \node(dot)at(2.1,0.8)[label=right:{.}]{};
			\node(v2) at(0,1)[rectangle,draw]{\small $u_p$};
			\node(v2-1) at(-1.5,1.8){};
			\node(v2-2) at (0,2){};
			\node(v2-3) at(1.5,1.8){};
			\node(v3) at (-0.8, 2.2)[rectangle,draw]{\small$v_{r_2}$};
			\node(v3-1) at (-1.3,3){};
			\node(v3-2) at (-0.3,3){};
			\node(v4) at(0.8,2.2)[rectangle,draw]{\small $v_{r_q}$};
			\node(v4-1) at (0.3,3){};
			\node(v4-2) at(1.3,3){};
            \draw(r)--(v1);
			\draw(v1)--(v1-1);
			\draw(v1)--(v1-2);
			\path[-,font=\scriptsize]
			(v1) edge node[descr]{{\tiny$i$}} (v2);
			\draw(v2)--(v2-1);
			\draw(v2)--(v2-2);
			\draw(v2)--(v2-3);
			\path[-,font=\scriptsize]
			(v2) edge node[descr]{{\tiny$k_1$}} (v3)
			edge node[descr]{{\tiny$k_{q-1}$}} (v4);
			\draw(v3)--(v3-1);
			\draw(v3)--(v3-2);
			\draw(v4)--(v4-1);
			\draw(v4)--(v4-2);
			\draw[dotted](-0.7,0.5)--(0.7,0.5);
			\draw[dotted](-1,1.6)--(-0.6,1.6);\draw[dotted](-0.3,1.6)--(0.1,1.6);\draw[dotted](0.6,1.6)--(1,1.6);
			\draw[dotted](-1,2.6)--(-0.6,2.6);
			\draw[dotted](1,2.6)--(0.6,2.6);
		\end{tikzpicture}
	\end{align*}
	\item All other components of $\Delta_T$, for $T\in \frakLT$, are zero.
\end{enumerate}

\begin{prop}\label{prop:symmetric homotopy cooperad}
The graded $\mathbb S$-module $\mathscr{S}(\MRBL^\ac)$, together with the family of operations $\{\Delta_T\}_{T\in \frakLT}$ defined above, forms a coaugmented symmetric homotopy cooperad.
\end{prop}
\begin{proof}
	It is straightforward to verify that $\eta:\bfk\cong\bfk\,u_1\hookrightarrow \mathscr{S}(\MRBL^\ac)$ and $\epsilon:\mathscr{S}(\MRBL^\ac)\twoheadrightarrow \bfk\,u_1\cong \bfk$ are compatible with the operations $\{\Delta_T\}_{T\in \frakLT}$, and that $\epsilon\circ\eta=\Id$. It remains to show that the induced differential $\partial$ on $\Omega\big(\mathscr{S}(\MRBL^\ac)\big)$ satisfies $\partial^2=0$. By definition, $\Omega\big(\mathscr{S}(\MRBL^\ac)\big)$ is the free symmetric graded operad generated by 
    $$
    x_n:=s^{-1}u_n\quad (n\geqslant 2),\qquad y_n:=s^{-1}v_n\quad (n\geqslant 1),
    $$
    so that $|x_n|=-1$ and $|y_n|=0$. The action of $\partial$ on the generators is given as follows.
	\begin{align*}

\end{align*}
where each summation $\sum_\sigma$ is taken over all permutations $\sigma\in\mathbb S_n$ such that the resulting tree monomials are shuffle tree monomials. Then we have
\begin{align*}
	&%
\end{align*}
Note that in the last equation, each tree monomial appears twice with opposite signs, so the summation vanishes.
\end{proof}

\begin{defn}\label{def:Koszul dual homotopy cooperad of MRBA}
	The \textbf{Koszul dual homotopy cooperad of $\MRBL$}, denoted by $\MRBL^\ac$, is defined to be the symmetric homotopy cooperad $\mathscr{S}(\MRBL^\ac)\otimes_{\mathrm{H}}\mathcal{S}^{-1}$.
\end{defn}
Explicitly, the underlying graded $\mathbb S$-module of $\MRBL^\ac$ is
$$
\MRBL^\ac(n)=\bfk\,e_n\oplus \bfk\,o_n \quad (n\geqslant 1),
$$
with $e_n:=u_n\ot \varepsilon_n$ and $o_n:=v_n\ot \varepsilon_n$. Thus, for $\sigma\in\mathbb S_n$, we have 
$$
|e_n|=n-1,\quad e_n\cdot\sigma=\sgn(\sigma)e_n,\quad \text{and}\quad|o_n|=n,\quad o_n\cdot\sigma=\sgn(\sigma)o_n.
$$
The homotopy cooperad structure $\{\Delta_T\}_{T\in \frakLT}$ is given as follows:
\begin{enumerate}
	\item For a tree $T$ of type (I), we have
\begin{align*}
	\begin{tikzpicture}[scale=0.9,descr/.style={fill=white}]
			\tikzstyle{every node}=[thick,minimum size=5pt, inner sep=1pt]
			\node(Delta) at(-0.8,0.2)[minimum size=0pt, label=left:{$\Delta_T(o_n)=(-\kappa)^{\frac{n}{2}}\sgn(\sigma)$}]{};
            \node(r)at(0,-0.8){};
			\node(v1) at (0,0)[draw,rectangle]{{\small $e_n$}};
			\node(v1-1) at (-0.8,0.8){};
			\node(v1-2) at (0.8,0.8){};
			\node(sigma) at(0.6,0.2)[minimum size=0pt, label=right:{$\cdot\sigma$}]{};
            \node(dot)at(1.1,0)[label=right:{.}]{};
            \draw(r)--(v1);
			\draw(v1)--(v1-1);
			\draw(v1)--(v1-2);
			\draw[dotted](-0.4,0.4)--(0.4,0.4);
	\end{tikzpicture}
\end{align*}
	\item For a tree $T$ of type (II), we have
	\begin{align*}
		\begin{tikzpicture}[scale=0.9,descr/.style={fill=white}]
			\tikzstyle{every node}=[thick,minimum size=5pt, inner sep=1pt]
			\node(Delta) at(-1.2,0.6)[minimum size=0pt, label=left:{$\Delta_T(e_n)=(-1)^{(j-1)(n-i+1)}\sgn(\sigma)$}]{};
            \node(r)at(0,-0.8){};
			\node(v1) at (0,0)[draw,rectangle]{{\small $e_{n-j+1}$}};
			\node(v1-1) at (-1,0.8){};
			\node(v1-2) at(1,0.8){};
			\node(v2) at(0,1)[draw,rectangle]{\small$e_j$};
			\node(v2-1)at (-0.8,1.8){};
			\node(v2-2) at(0.8,1.8){};
            \node(sigma)at(1,0.6)[minimum size=0pt, label=right:{$\cdot\sigma$}]{};
            \node(dot)at(1.5,0.4)[label=right:{.}]{};
            \draw(r)--(v1);
			\draw(v1)--(v1-1);
			\draw(v1)--(v1-2);
			\draw(v2)--(v2-1);
			\draw(v2)--(v2-2);
			\draw[dotted](-0.4,1.4)--(0.4,1.4);
			\draw[dotted](-0.5,0.5)--(-0.1,0.5);
			\draw[dotted](0.1,0.5)--(0.5,0.5);
			\path[-,font=\scriptsize]
			(v1) edge node[descr]{{\tiny$i$}} (v2);
		\end{tikzpicture}
	\end{align*}
If $2\nmid(j-1)$ and $2\mid(n-j)$, then 
\begin{align*}
	\begin{tikzpicture}[scale=0.9,descr/.style={fill=white}]
			\tikzstyle{every node}=[thick,minimum size=5pt, inner sep=1pt]
			\node(Delta) at(-1.2,0.6)[minimum size=0pt, label=left:{$\Delta_T(o_n)=(-1)^{(i-1)+j(n-i)}(-\kappa)^{\frac{n-j}{2}}\sgn(\sigma)$}]{};
            \node(r)at(0,-0.8){};
			\node(v1) at (0,0)[draw,rectangle]{{\small $o_{n-j+1}$}};
			\node(v1-1) at (-1,0.8){};
			\node(v1-2) at(1,0.8){};
			\node(v2) at(0,1)[draw,rectangle]{\small$e_j$};
			\node(v2-1)at (-0.8,1.8){};
			\node(v2-2) at(0.8,1.8){};
            \node(sigma)at(1,0.6)[minimum size=0pt, label=right:{$\cdot\sigma$}]{};
            \node(dot)at(1.5,0.4)[label=right:{.}]{};
            \draw(r)--(v1);
			\draw(v1)--(v1-1);
			\draw(v1)--(v1-2);
			\draw(v2)--(v2-1);
			\draw(v2)--(v2-2);
			\draw[dotted](-0.4,1.4)--(0.4,1.4);
			\draw[dotted](-0.5,0.5)--(-0.1,0.5);
			\draw[dotted](0.1,0.5)--(0.5,0.5);
			\path[-,font=\scriptsize]
			(v1) edge node[descr]{{\tiny$i$}} (v2);
		\end{tikzpicture}
\end{align*}
If $2\mid(j-1)$ and $2\nmid(n-j)$, then
\begin{align*}
	\begin{tikzpicture}[scale=0.9,descr/.style={fill=white}]
			\tikzstyle{every node}=[thick,minimum size=5pt, inner sep=1pt]
			\node(Delta) at(-1.2,0.6)[minimum size=0pt, label=left:{$\Delta_T(o_n)=(-1)^{(j-1)(n-i+1)}(-\kappa)^{\frac{j-1}{2}}\sgn(\sigma)$}]{};
            \node(r)at(0,-0.8){};
			\node(v1) at (0,0)[draw,rectangle]{{\small $o_{n-j+1}$}};
			\node(v1-1) at (-1,0.8){};
			\node(v1-2) at(1,0.8){};
			\node(v2) at(0,1)[draw,rectangle]{\small$e_j$};
			\node(v2-1)at (-0.8,1.8){};
			\node(v2-2) at(0.8,1.8){};
            \node(sigma)at(1,0.6)[minimum size=0pt, label=right:{$\cdot\sigma$}]{};
            \node(dot)at(1.5,0.4)[label=right:{.}]{};
            \draw(r)--(v1);
			\draw(v1)--(v1-1);
			\draw(v1)--(v1-2);
			\draw(v2)--(v2-1);
			\draw(v2)--(v2-2);
			\draw[dotted](-0.4,1.4)--(0.4,1.4);
			\draw[dotted](-0.5,0.5)--(-0.1,0.5);
			\draw[dotted](0.1,0.5)--(0.5,0.5);
			\path[-,font=\scriptsize]
			(v1) edge node[descr]{{\tiny$i$}} (v2);
		\end{tikzpicture}
\end{align*}
If $2\mid(j-1)$ and $2\mid (n-j)$, then $\Delta_T(o_n)$ equals
\begin{align*}
    \begin{tikzpicture}[scale=0.9,descr/.style={fill=white}]
			\tikzstyle{every node}=[thick,minimum size=5pt, inner sep=1pt]
			\node(Delta) at(-1.2,0.6)[minimum size=0pt, label=left:{$(-1)^{(j-1)(n-i+1)}(-\kappa)^{\frac{j-1}{2}}\sgn(\sigma)$}]{};
            \node(r)at(0,-0.8){};
			\node(v1) at (0,0)[draw,rectangle]{{\small $o_{n-j+1}$}};
			\node(v1-1) at (-1,0.8){};
			\node(v1-2) at(1,0.8){};
			\node(v2) at(0,1)[draw,rectangle]{\small$e_j$};
			\node(v2-1)at (-0.8,1.8){};
			\node(v2-2) at(0.8,1.8){};
            \node(sigma)at(1,0.6)[minimum size=0pt, label=right:{$\cdot\sigma$}]{};
            \draw(r)--(v1);
			\draw(v1)--(v1-1);
			\draw(v1)--(v1-2);
			\draw(v2)--(v2-1);
			\draw(v2)--(v2-2);
			\draw[dotted](-0.4,1.4)--(0.4,1.4);
			\draw[dotted](-0.5,0.5)--(-0.1,0.5);
			\draw[dotted](0.1,0.5)--(0.5,0.5);
			\path[-,font=\scriptsize]
			(v1) edge node[descr]{{\tiny$i$}} (v2);
		\end{tikzpicture}
	    \begin{tikzpicture}[scale=0.9,descr/.style={fill=white}]
			\tikzstyle{every node}=[thick,minimum size=5pt, inner sep=1pt]
			\node(Delta) at(-1.2,0.6)[minimum size=0pt, label=left:{$ +\  (-1)^{i-1+j(n-i)}(-\kappa)^{\frac{n-j}{2}}\sgn(\sigma)$}]{};
            \node(r)at(0,-0.8){};
			\node(v1) at (0,0)[draw,rectangle]{{\small $e_{n-j+1}$}};
			\node(v1-1) at (-1,0.8){};
			\node(v1-2) at(1,0.8){};
			\node(v2) at(0,1)[draw,rectangle]{\small$o_j$};
			\node(v2-1)at (-0.8,1.8){};
			\node(v2-2) at(0.8,1.8){};
            \node(sigma)at(1,0.6)[minimum size=0pt, label=right:{$\cdot\sigma$}]{};
            \node(dot)at(1.5,0.4)[label=right:{.}]{};
            \draw(r)--(v1);
			\draw(v1)--(v1-1);
			\draw(v1)--(v1-2);
			\draw(v2)--(v2-1);
			\draw(v2)--(v2-2);
			\draw[dotted](-0.4,1.4)--(0.4,1.4);
			\draw[dotted](-0.5,0.5)--(-0.1,0.5);
			\draw[dotted](0.1,0.5)--(0.5,0.5);
			\path[-,font=\scriptsize]
			(v1) edge node[descr]{{\tiny$i$}} (v2);
		\end{tikzpicture}
\end{align*}
	
	\item For a tree $T$ of type (III), we have
	\begin{align*}
		\begin{tikzpicture}[scale=0.9,descr/.style={fill=white}]
			\tikzstyle{every node}=[thick,minimum size=5pt, inner sep=1pt]
			\node(Delta) at (-2,-0.2)[minimum size=0pt, label=left:{$\Delta_T(o_n)=(-1)^{\frac{q(q-1)}{2}+\sum\limits_{j=1}^q(i_j+j)(r_j-1)}(-\kappa)^{\frac{p-q}{2}}\sgn(\sigma)$}]{};
            \node(r)at(0,-1.8){};
			\node(v1) at (0,-1)[rectangle, draw]{\small $e_p$};
			\node(v1-1) at (-1.9,0){};
			\node(v1-2) at (0,0){};
			\node(v1-3)at (1.9,0){};
			\node(v2) at(-0.7,0)[rectangle, draw]{\small$o_{r_1}$};
			\node(v2-1) at (-1.4,0.8){};
			\node(v2-2) at (0,0.8){};
			\node(v3) at(0.7, 0)[rectangle, draw]{\small$o_{r_q}$};
			\node(v3-1) at (1.4,0.8){};
			\node(v3-2) at (0,0.8){};
			\node(sigma)at(1.9,-0.2)[minimum size=0pt, label=right:{$\cdot\sigma$}]{};
            \node(dot)at(2.4,-0.4)[label=right:{.}]{};
			\draw[dotted](-1,-0.5)--(-0.6,-0.5);
			\draw[dotted](-0.2,-0.5)--(0.2,-0.5);
			\draw[dotted](0.6,-0.5)--(1,-0.5);
			\draw[dotted](-1,0.4)--(-0.4,0.4);
			\draw[dotted](1,0.4)--(0.4,0.4);
            \draw(r)--(v1);
			\draw(v1)--(v1-1);
			\draw(v1)--(v1-2);
			\draw(v1)--(v1-3);
			\draw(v2)--(v2-1);
			\draw(v2)--(v2-2);
			\draw(v3)--(v3-1);
			\draw(v3)--(v3-2);
			\path[-,font=\scriptsize]
			(v1) edge node[descr]{{\tiny$i_1$}} (v2)
			edge node[descr]{{\tiny $i_q$}}(v3);
		\end{tikzpicture}
	\end{align*}
	\item For a tree $T$ of type (IV), we have
	\begin{align*}
		\begin{tikzpicture}[scale=0.9,descr/.style={fill=white}]
			\tikzstyle{every node}=[minimum size=4pt, inner sep=1pt]
			\node(Delta) at (-1.8,1)[minimum size=0pt, label=left:{$\Delta_T(o_n)=(-1)^\gamma(-\kappa)^{\frac{p-q}{2}}\sgn(\sigma)$}]{};
            \node(r)at(0,-0.8){};
			\node(v1) at (0,0)[rectangle,draw]{\small $o_{r_1}$};
			\node(v1-1) at (-1.5,0.8){};
			\node(v1-2) at(1.5,0.8){};
			\node(sigma) at(1.6,1)[minimum size=0pt, label=right:{$\cdot\sigma$}]{};
            \node(dot)at(2.1,0.8)[label=right:{,}]{};
			\node(v2) at(0,1)[rectangle,draw]{\small $e_p$};
			\node(v2-1) at(-1.5,1.8){};
			\node(v2-2) at (0,2){};
			\node(v2-3) at(1.5,1.8){};
			\node(v3) at (-0.8, 2.2)[rectangle,draw]{\small$o_{r_2}$};
			\node(v3-1) at (-1.3,3){};
			\node(v3-2) at (-0.3,3){};
			\node(v4) at(0.8,2.2)[rectangle,draw]{\small $o_{r_q}$};
			\node(v4-1) at (0.3,3){};
			\node(v4-2) at(1.3,3){};
            \draw(r)--(v1);
			\draw(v1)--(v1-1);
			\draw(v1)--(v1-2);
			\path[-,font=\scriptsize]
			(v1) edge node[descr]{{\tiny$i$}} (v2);
			\draw(v2)--(v2-1);
			\draw(v2)--(v2-2);
			\draw(v2)--(v2-3);
			\path[-,font=\scriptsize]
			(v2) edge node[descr]{{\tiny$k_1$}} (v3)
			edge node[descr]{{\tiny$k_{q-1}$}} (v4);
			\draw(v3)--(v3-1);
			\draw(v3)--(v3-2);
			\draw(v4)--(v4-1);
			\draw(v4)--(v4-2);
			\draw[dotted](-0.7,0.5)--(0.7,0.5);
			\draw[dotted](-1,1.6)--(-0.6,1.6);\draw[dotted](-0.3,1.6)--(0.1,1.6);\draw[dotted](0.6,1.6)--(1,1.6);
			\draw[dotted](-1,2.6)--(-0.6,2.6);
			\draw[dotted](1,2.6)--(0.6,2.6);
		\end{tikzpicture}
	\end{align*}
	where 
	\begin{align*}
		\gamma
        =\frac{q(q-1)}{2}+(n-r_1)(r_1-i)+r_1(q-1)+\sum_{j=2}^{q}(j+k_{j-1})(r_j-1).
	\end{align*}
	\item All other components of $\Delta_T$, for $T\in \frakLT$, are zero.
\end{enumerate}

\subsection{A cofibrant resolution}
We will show that the cobar construction of the symmetric homotopy cooperad $\MRBL^\ac$ is a cofibrant resolution of the operad for modified Rota-Baxter Lie algebras.

\begin{defn}\label{def:operad of homotopy MRBA}
	The \textbf{symmetric dg operad of homotopy modified Rota-Baxter Lie algebras of weight $\kappa$}, denoted by $\MRBL_\infty$, is defined to be the cobar construction $\Omega( \MRBL^\ac)$ of the symmetric homotopy cooperad $\MRBL^\ac$.
\end{defn}
By definition, the dg operad $\MRBL_\infty$ is the free symmetric dg operad generated by the graded $\mathbb S$-module $s^{-1}\overline{\MRBL^\ac}$, endowed with the differential induced by its symmetric homotopy cooperad structure. More precisely,
$$
s^{-1}\overline{\MRBL^\ac}(1)=\bfk\,s^{-1}o_1,\qquad s^{-1}\overline{\MRBL^\ac}(n)=\bfk\,s^{-1}e_n\oplus \bfk\,s^{-1}o_n, \quad n\geqslant 2.
$$
Denote 
$$
\ell_n:=s^{-1}e_n \quad (n\geqslant 2),\qquad R_n:=s^{-1}o_n\quad(n\geqslant 1).
$$
Then $|\ell_n|=n-2$, $|R_n|=n-1$, and for any $\sigma\in\mathbb S_n$, $\ell_n\cdot\sigma=\sgn(\sigma)\ell_n$,  $R_n\cdot\sigma=\sgn(\sigma)R_n$.

Let us display the elements of the symmetric dg operad $\MRBL_\infty$ by trees.
The corolla with $n$ leaves and a black vertex represents the generator $\ell_n$ for $n\geqslant 2$, while the generators $R_n$ for $n\geqslant 1$ are represented by the corolla with $n$ leaves and a white vertex:
\begin{align*}
	\begin{tikzpicture}[scale=0.8]
		\tikzstyle{every node}=[thick,minimum size=4pt, inner sep=1pt]
        \node(r)at(0,-0.5){};
		\node(v1)at(0,0)[circle, fill=black, label=right:$\ell_n$]{};
		\node(v1-1)at(-0.8,0.8)[label=above:{\small$1$}]{};
		\node(v1-2)at(0,0.8){};
		\node(v1-3)at(0.8,0.8)[label=above:{\small$n$}]{};
        \node(dot)at(0.8,0)[label=right:{,}]{};
        \draw(r)--(v1);
		\draw(v1)--(v1-1);
		\draw(v1)--(v1-2);
		\draw(v1)--(v1-3);
		\draw [dotted] (-0.4,0.4)--(0.4,0.4);
	\end{tikzpicture}
    \hspace{1cm}
	\begin{tikzpicture}[scale=0.8]
		\tikzstyle{every node}=[thick,minimum size=4pt, inner sep=1pt]
        \node(r)at(0,-0.5){};
		\node(v1)at(0,0)[circle, draw, label=right:$R_n$]{};
		\node(v1-1)at(-0.8,0.8)[label=above:{\small$1$}]{};
		\node(v1-2)at(0,0.8){};
		\node(v1-3)at(0.8,0.8)[label=above:{\small$n$}]{};
        \node(dot)at(0.8,0)[label=right:{.}]{};
        \draw(r)--(v1);
		\draw(v1)--(v1-1);
		\draw(v1)--(v1-2);
		\draw(v1)--(v1-3);
		\draw [dotted] (-0.4,0.4)--(0.4,0.4);
	\end{tikzpicture}
\end{align*}
The action of the differential on the generators is given by shuffle trees as follows.
\begin{align}\label{eq:differential of l_n in MRBLinfty}
	\begin{tikzpicture}[scale=0.8]
		\tikzstyle{every node}=[thick,minimum size=4pt, inner sep=1pt]
        \node(r)at(0,-0.5){};
		\node(v1)at(0,0)[circle, fill=black, label=right:$\ell_n$]{};
		\node(v1-1)at(-0.8,0.8)[label=above:{\small$1$}]{};
		\node(v1-2)at(0,0.8){};
		\node(v1-3)at(0.8,0.8)[label=above:{\small$n$}]{};
        \node(partial)at(-1,0.4){$\partial$};
        \draw(r)--(v1);
		\draw(v1)--(v1-1);
		\draw(v1)--(v1-2);
		\draw(v1)--(v1-3);
		\draw [dotted] (-0.4,0.4)--(0.4,0.4);
	\end{tikzpicture}
    \begin{tikzpicture}[scale=0.9,descr/.style={fill=white}]
			\tikzstyle{every node}=[thick,minimum size=4pt, inner sep=1pt]
            \node(r)at(0,-0.5){};
			\node(v1) at (0,0)[fill=black, circle,label=right:{\small$\ell_{n-j+1}$}]{};
			\node(v1-1) at (-0.8,0.8){};
			\node(v2) at(0,0.8)[fill=black,circle,label=right:{\small$\ell_j$}]{};
			\node(v1-2) at(0.8,0.8){};
            \node(sigma)at(0.8,0.4)[minimum size=0pt, label=right:{$\cdot\sigma$}]{};
            \node(coefficient)at(-0.8,0.4)[label=left:{$=\,\sum\limits_{j=2}^{n-1} \sum\limits_{i=1}^{n-j+1}(-1)^{i+j(n-i)}\sum\limits_\sigma \sgn(\sigma)$}]{};
            \node(dot)at(1.5,0.3)[label=right:{,}]{};
			\node(v2-1)at (-0.5,1.3){};
			\node(v2-2) at(0.5,1.3){};
            \draw(r)--(v1);
			\draw(v1)--(v1-1);
			\draw(v1)--(v1-2);
			\draw(v2)--(v2-1);
			\draw(v2)--(v2-2);
			\draw[dotted](-0.4,0.4)--(0.4,0.4);
			\draw[dotted](-0.2,1)--(0.2,1);
			\path[-,font=\scriptsize]
			(v1) edge node[descr]{{\tiny$i$}} (v2);
		\end{tikzpicture}
\end{align}

\begin{align}\label{eq:differential of R_n in MRBLinfty}
	&\begin{tikzpicture}[scale=0.8]
		\tikzstyle{every node}=[thick,minimum size=4pt, inner sep=1pt]
        \node(modify the height)at(0,-1){};
        \node(r)at(0,-0.5){};
		\node(v1)at(0,0)[circle, draw, label=right:$R_n$]{};
		\node(v1-1)at(-0.8,0.8)[label=above:{\small$1$}]{};
		\node(v1-2)at(0,0.8){};
		\node(v1-3)at(0.8,0.8)[label=above:{\small$n$}]{};
        \node(partial)at(-1,0.4){$\partial$};
        \draw(r)--(v1);
		\draw(v1)--(v1-1);
		\draw(v1)--(v1-2);
		\draw(v1)--(v1-3);
		\draw [dotted] (-0.4,0.4)--(0.4,0.4);
	\end{tikzpicture}
    \begin{tikzpicture}[scale=0.9,descr/.style={fill=white}]
			\tikzstyle{every node}=[thick,minimum size=4pt, inner sep=1pt]
            \node(r)at(0,-0.5){};
			\node(v1) at (0,0)[fill=black, circle, label=right:{\ \,\small$\ell_p$}]{};
			\node(v1-1) at(-2,1){};
			\node(v2) at (-0.8,1) [circle, draw, label=right:{\small$R_{r_1}$}]{};
			\node(v1-2) at (0,1){};
			\node(v3) at(0.8,1)[circle, draw, label=right:{\small$R_{r_q}$}]{};
			\node(v1-3) at(2,1){};
            \node(coefficient)at(-2,0.4)[label=left:{$=\,\sum\limits_{ \substack{2\leqslant p\leqslant n\\0\leqslant q\leqslant p\\2\mid(p-q)}}\sum\limits_{ \substack{r_1+\dots+r_q+p-q=n\\ 1\leqslant i_1<\dots<i_q\leqslant p\\r_1,\dots,r_q\geqslant 1}}(-1)^{\alpha}(-\kappa)^{\frac{p-q}{2}}\sum\limits_\sigma \sgn(\sigma)$}]{};
            \node(sigma) at(2,0.8)[label=right:{$\cdot\sigma$}]{};
			\node(v2-1) at(-1.3,1.5){};
			\node(v2-2) at (-0.3,1.5){};
			\node(v3-1) at (0.3,1.5){};
			\node(v3-2) at(1.3,1.5){};
            \draw(r)--(v1);
			\draw(v1)--(v1-1);
			\draw(v1)--(v1-2);
			\draw(v1)--(v1-3);
			\draw(v2)--(v2-1);
			\draw(v2)--(v2-2);	
			\draw(v3)--(v3-1);
			\draw(v3)--(v3-2);
			\draw[dotted](-1,0.5)--(-0.6,0.5);
			\draw[dotted](1,0.5)--(0.6,0.5);
			\draw[dotted](-0.3,0.5)--(0.3,0.5);
			\draw[dotted](-0.6,1.2)--(-1,1.2);
			\draw[dotted](0.6,1.2)--(1,1.2);
			\path[-,font=\scriptsize]
			(v1) edge node[descr]{{\tiny$i_1$}} (v2)
			edge node[descr]{{\tiny$i_q$}} (v3);
		\end{tikzpicture}\\
&\hspace{2.7cm}
	\begin{tikzpicture}[scale=0.9,descr/.style={fill=white}]
			\tikzstyle{every node}=[thick,minimum size=4pt, inner sep=1pt]
            \node(r)at(0,-0.5){};
			\node(v1) at (0,0)[circle,draw,label=right:{\small $\ \,R_{r_1}$}]{};
			\node(v1-1) at (-1.5,0.6){};
			\node(v1-2) at(1.5,0.6){};
			\node(v2) at(0,0.8)[circle,fill=black,label=right:{\small $\ \,\ell_p$}]{};
			\node(v2-1) at(-1.5,1.4){};
			\node(v2-2) at (0,1.6){};
			\node(v2-3) at(1.5,1.4){};
			\node(v3) at (-0.8, 1.8)[circle,draw,label=right:{\small $R_{r_2}$}]{};
			\node(v3-1) at (-1.3,2.3){};
			\node(v3-2) at (-0.3,2.3){};
			\node(v4) at(0.8,1.8)[circle,draw,label=right:{\small $R_{r_q}$}]{};
			\node(v4-1) at (0.3,2.3){};
			\node(v4-2) at(1.3,2.3){};
            \node(coefficient)at(-1.5,0.6)[label=left:{$+\sum\limits_{{ \substack{2\leqslant p\leqslant n \\ 1\leqslant q\leqslant p\\2\mid(p-q)
				}}}\sum\limits_{ \substack{ r_1+\dots+r_q+p-q=n\\r_1, \dots, r_q\geqslant 1\\1\leqslant i\leqslant r_1\\1\leqslant k_1<\dots< k_{q-1}\leqslant p }}(-1)^{\beta}(-\kappa)^{\frac{p-q}{2}}\sum\limits_\sigma \sgn(\sigma)$}]{};
			\node(sigma) at(1.5,0.8)[minimum size=0pt, label=right:{$\cdot\sigma$}]{};
            \node(dot) at(2,0.6)[label=right:{,}]{};
            \draw(r)--(v1);
			\draw(v1)--(v1-1);
			\draw(v1)--(v1-2);
			\path[-,font=\scriptsize]
			(v1) edge node[descr]{{\tiny$i$}} (v2);
			\draw(v2)--(v2-1);
			\draw(v2)--(v2-2);
			\draw(v2)--(v2-3);
			\path[-,font=\scriptsize]
			(v2) edge node[descr]{{\tiny$k_1$}} (v3)
			edge node[descr]{{\tiny$k_{q-1}$}} (v4);
			\draw(v3)--(v3-1);
			\draw(v3)--(v3-2);
			\draw(v4)--(v4-1);
			\draw(v4)--(v4-2);
			\draw[dotted](-0.7,0.4)--(0.7,0.4);
			\draw[dotted](-0.9,1.3)--(-0.5,1.3);\draw[dotted](-0.2,1.3)--(0.1,1.3);\draw[dotted](0.6,1.3)--(0.9,1.3);
			\draw[dotted](-1,2)--(-0.6,2);
			\draw[dotted](1,2)--(0.6,2);
		\end{tikzpicture}\notag
\end{align}
where each summation $\sum_\sigma$ is taken over all permutations $\sigma\in\mathbb S_n$ such that the resulting tree monomials are shuffle tree monomials, and  
\begin{align*}
	\alpha&=(q+1)(p+1)+np+\sum_{j=1}^qi_j(r_j-1),\\
	\beta &=1+i+\left(p+\sum_{j=2}^q(r_j-1)\right)(r_1-i)+\sum_{j=2}^q(r_j-1)(p-k_{j-1}).
\end{align*}

\begin{thm}\label{thm:cofibrant resolution of MRBL}
	The symmetric dg operad $\MRBL_\infty$ is a cofibrant resolution of the symmetric operad $\MRBL$.
\end{thm}
\begin{proof}
    Notice that there is a natural epimorphism of symmetric dg operads $\Phi:\MRBLinfty\twoheadrightarrow \MRBL$, and this epimorphism induces an isomorphism $\rmH_0(\MRBLinfty)\cong \MRBL$. 
    
    To prove that $\Phi$ is a quasi-isomorphism, it suffices to show that $\rmH_i(\MRBLinfty)=0$ for all $i> 0$. We will prove this by a spectral sequence argument.
    
    First, we introduce a new degree, denoted by $\omega$ and called the weight degree, on $\MRBLinfty$ as follows. On generators, define
	$$
    \omega(\ell_n)=n-1\quad(n\geqslant 2),\qquad \omega(R_n)=2n-1\quad(n\geqslant 1).
    $$
	For a tree monomial $T$ in $\MRBLinfty$, $\omega(T)$ is defined to be the sum of the weight degrees of its vertices, and we set $\omega(\Id)=0$. The weight degree induces a filtration on $\MRBLinfty$:
	$$
    0=\calF^0\subset \calF^1\subset \dots \subset \calF^n\subset \dots \subset \MRBLinfty.
    $$
	This filtration is compatible with the differential $\partial $ on $\MRBLinfty$; hence $\calF^\bullet$ is a filtration of complexes. Consider the spectral sequence associated with $\calF^\bullet$:
	$$
    E_{p,q}^0:=\calF^{p}_{p+q}/\calF^{p-1}_{p+q}.
    $$
	Since $\calF^\bullet$ is bounded below and exhaustive, the spectral sequence converges to $\rmH_\bullet(\MRBLinfty)$. Observe that there is an isomorphism of complexes 
    $$
    \bigoplus_{i=0}^\infty\calF^{i+1}/\calF^{i}\cong {}_0\mathfrak{RBL}_\infty,
    $$
	where ${}_0\mathfrak{RBL}_\infty$ is the dg operad of homotopy Rota-Baxter Lie algebras of weight $0$ defined in \cite{CWZ26}, recalled in Subsection~\ref{Subsect: The  minimal model  of the operad governing
  Rota-Baxter Lie algebra}. The dg operad ${}_0\mathfrak{RBL}_\infty$ has trivial homology at all positive degrees. Consequently,
	$$
    E_{p,q}^1=0,\quad \text{for } p\ne -q.
    $$
	Therefore $\rmH_i(\MRBLinfty)=0$ for all $i>0$, as required.
\end{proof}

\begin{thm}\label{thm:RBLinfty iso MRBLinfty}
	Assume that $\lambda=\sqrt{-\kappa}$ exists in $\bfk$. The assignment $f$, defined by 
	$$
    f(T_1)=-\frac{1}{2}(\lambda\,\Id+R_1),\qquad f(\ell_n)=(-2)^{n-1}\ell_n\quad(n\geqslant 2),\qquad f(T_n)=-\frac{1}{2}R_n\quad (n\geqslant 2),
    $$
	induces an isomorphism of symmetric dg operads $f:\RBLinfty\to \MRBLinfty$.
\end{thm}
The core of the proof is the following lemma. 
\begin{lemma}\label{lem:2mid(p-q)=0 sym version}
	For any $n\geqslant 2$ and $2\leqslant p\leqslant n$, we have
	\begin{align*}
		&\sum_{0\leqslant q\leqslant p-1}
        \sum_{\substack{r_1+\dots+r_q+p-q=n\\r_1, \dots, r_q\geqslant 1\\1\leqslant i_1<\dots< i_q\leqslant p}}
        \sum_\sigma\lambda^{p-q}\sgn(\sigma)
        f\Bigg( \ell_p\Big(\Id^{i_1-1}\otimes T_{r_1}\otimes\dots \otimes \Id^{i_q-i_{q-1}-1}\otimes T_{r_q}\otimes \Id^{p-i_q}\Big)r_{\sigma^{-1}}\Bigg)\\
		=&\sum_{\substack{0\leqslant q\leqslant p-1\\2\nmid(p-q)}}
        \sum_{\substack{r_1+\dots+r_q+p-q=n\\r_1, \dots, r_q\geqslant 1\\1\leqslant i_1<\dots< i_q\leqslant p}}
        \sum_\sigma\lambda^{p-q}\sgn(\sigma) 
        \ell_p\Big(\Id^{i_1-1}\otimes R_{r_1}\otimes\dots \otimes \Id^{i_q-i_{q-1}-1}\otimes R_{r_q}\otimes \Id^{p-i_q}\Big)r_{\sigma^{-1}}.
	\end{align*}
\end{lemma}
\begin{proof}
	By the definition of $f$, the expansion of the left-hand side consists of linear combinations of the form 
    $$
    \ell_p\Big(\Id^{i_1-1}\otimes R_{r_1}\otimes\dots \otimes \Id^{i_q-i_{q-1}-1}\otimes R_{r_q}\otimes \Id^{p-i_q}\Big)r_{\sigma^{-1}},
    $$
    where the unit $\Id$ may arise from $f(T_1)=-\frac{1}{2}(\lambda\,\Id+R_1)$. Hence all terms containing such an expression are 
		\begin{align*}
			&\sum_\sigma\sgn(\sigma)\lambda^{p-q}(-2)^{p-q-1}
            \sum_{t=0}^{p-q-1}\binom{p-q}{t}\left(-\frac{1}{2}\right)^t 
            \ell_p\Big(\Id^{i_1-1}\otimes R_{r_1}\otimes\dots \otimes \Id^{i_q-i_{q-1}-1}\otimes R_{r_q}\otimes \Id^{p-i_q}\Big)r_{\sigma^{-1}}\\
			&=\sum_\sigma\sgn(\sigma)\lambda^{p-q}(-2)^{p-q-1}\left( \left(\frac{1}{2}\right)^{p-q}-\left(-\frac{1}{2}\right)^{p-q}\right) 
            \ell_p\Big(\Id^{i_1-1}\otimes R_{r_1}\otimes\dots \otimes \Id^{i_q-i_{q-1}-1}\otimes R_{r_q}\otimes \Id^{p-i_q}\Big)r_{\sigma^{-1}}\\
			&=\begin{cases}
				\sum\limits_\sigma\sgn(\sigma)\lambda^{p-q} 
                \ell_p\Big(\Id^{i_1-1}\otimes R_{r_1}\otimes\dots \otimes \Id^{i_q-i_{q-1}-1}\otimes R_{r_q}\otimes \Id^{p-i_q}\Big)r_{\sigma^{-1}}, & 2\nmid(p-q),\\[6pt]
				0, & 2\mid(p-q).
			\end{cases}
		\end{align*}
\end{proof}

\noindent{\bf{Proof of Theorem \ref{thm:RBLinfty iso MRBLinfty}:}}
It is clear that $\{\ell_n\}_{n\geqslant 2}\cup \{R_n\}_{n\geqslant 2} \cup \{\lambda\,\Id+R_1\}$ is also a generating set of $\MRBLinfty$. Thus $f$ is a bijection between the generators of $\RBLinfty$ and $\MRBLinfty$, and hence induces a bijection of free symmetric operads.
One readily checks that $f$ is a morphism of $\mathbb{S}$-modules and that $f\partial(\ell_n)=\partial f(\ell_n)$. For any $n\geqslant 2$, rewriting the action of $\partial$ on $T_n$ from \eqref{Eq: partial T_n} in terms of its representation on the graded space $V$, and then we have
	\begin{align} \label{eq:f-partial}
		f\partial(T_n)
		&=\sum_{\substack{2\leqslant p\leqslant n}}\sum_{\substack{r_1+\dots+r_p=n\\r_1,\dots,r_p\geqslant 1}}\sum_\sigma (-1)^{\widetilde\alpha}\sgn(\sigma)
		f\Big( \ell_p\big( T_{r_1}\otimes\dots\otimes T_{r_p}\big)r_{\sigma^{-1}}\Big)\notag\\
		&\quad+\sum_{{\substack{2\leqslant p\leqslant n \\ 1\leqslant q\leqslant p}}}\sum_{\substack{ r_1+\dots+r_q+p-q=n\\r_1, \dots, r_q\geqslant 1\\1\leqslant i\leqslant r_1\\1\leqslant k_1<\dots< k_{q-1}\leqslant p }}\sum_\sigma(-1)^{\beta}\lambda^{p-q}\sgn(\sigma)\\
        &\qquad f\Bigg( T_{r_1}\Big( \Id^{i-1}\otimes \ell_p\big(\Id^{k_1-1}\otimes T_{r_2}\otimes\dots \otimes \Id^{k_{q-1}-k_{q-2}-1}\otimes T_{r_q}\otimes \Id^{p-k_{q-1}}\big)\otimes \Id^{r_1-i}\Big)r_{\sigma^{-1}}\Bigg)\notag.
	\end{align}
Moreover, the first term on the right-hand side equals
\begin{align}\label{eq:fpartialTn_1 sym version}
	\sum_{{ \substack{2\leqslant p\leqslant n \\ 0\leqslant q\leqslant p}}}\sum_{ \substack{ r_1+\dots+r_q+p-q=n\\r_1, \dots, r_q\geqslant 1\\1\leqslant i_1<\dots< i_{q}\leqslant p }}\sum_\sigma(-1)^{\widetilde\alpha'}\left(-\frac{1}{2}\right)\lambda^{p-q}\sgn(\sigma)
	\ell_p\left(\Id^{i_1-1}\otimes R_{r_1}\otimes\dots \otimes \Id^{i_{q}-i_{q-1}-1}\otimes R_{r_q}\otimes \Id^{p-i_{q}}\right)r_{\sigma^{-1}},
\end{align}
where 
$
\widetilde\alpha'=1+\sum_{j=1}^q(r_j-1)(p-i_j).
$
The second term on the right-hand side of \eqref{eq:f-partial} is
	\begin{align}
		&\sum_{ \substack{2\leqslant p\leqslant n \\ 1\leqslant q\leqslant p}}
        \sum_{\substack{ r_2+\dots+r_q+p-q=n-1\\r_2, \dots, r_q\geqslant 1\\1\leqslant k_1<\dots< k_{q-1}\leqslant p }}
        \sum_\sigma(-1)^{\beta'}
        \lambda^{p-q}\sgn(\sigma)\notag\\
        &\qquad f\Bigg( T_{1}\Big(\ell_p\big(\Id^{k_1-1}\otimes T_{r_2}\otimes\dots \otimes \Id^{k_{q-1}-k_{q-2}-1}\otimes T_{r_q}\otimes \Id^{p-k_{q-1}}\big)\Big)r_{\sigma^{-1}}\Bigg)\notag\\
		&\quad+\sum_{\substack{2\leqslant p\leqslant n \\ 1\leqslant q\leqslant p}}
        \sum_{\substack{ r_2+\dots+r_q+p-q=n-r_1\\r_1\geqslant 2,\ r_2, \dots, r_q\geqslant 1\\1\leqslant i\leqslant r_1\\1\leqslant k_1<\dots< k_{q-1}\leqslant p }}
        \sum_\sigma(-1)^{\beta}
        \lambda^{p-q}\sgn(\sigma)\notag\\
		&\qquad f\Bigg( T_{r_1}\Big( \Id^{i-1}\otimes \ell_p\big(\Id^{k_1-1}\otimes T_{r_2}\otimes\dots \otimes \Id^{k_{q-1}-k_{q-2}-1}\otimes T_{r_q}\otimes \Id^{p-k_{q-1}}\big)\otimes \Id^{r_1-i}\Big)r_{\sigma^{-1}}\Bigg)\notag\\
		&=\sum_{\substack{2\leqslant p\leqslant n \\ 1\leqslant q\leqslant p}}
        \sum_{\substack{ r_2+\dots+r_q+p-q=n-1\\r_2, \dots, r_q\geqslant 1\\1\leqslant k_1<\dots< k_{q-1}\leqslant p }}
        \sum_\sigma(-1)^{\beta'}\lambda^{p-q+1} \left(-\frac{1}{2}\right)\sgn(\sigma)\notag\\
		&\label{eq:fpartialTn_2 sym version}\qquad f\Big(\ell_p\big(\Id^{k_1-1}\otimes T_{r_2}\otimes\dots \otimes \Id^{k_{q-1}-k_{q-2}-1}\otimes T_{r_q}\otimes \Id^{p-k_{q-1}}\big)r_{\sigma^{-1}}\Big)\\
		&+\sum_{\substack{2\leqslant p\leqslant n \\ 1\leqslant q\leqslant p}}
        \sum_{\substack{ r_2+\dots+r_q+p-q=n-1\\r_2, \dots, r_q\geqslant 1\\1\leqslant k_1<\dots< k_{q-1}\leqslant p }}
        \sum_\sigma(-1)^{\beta'}\lambda^{p-q} \left(-\frac{1}{2}\right)\sgn(\sigma)\notag\\
		&\label{eq:fpartialTn_3 sym version}\qquad R_1\Bigg( f\Big(\ell_p\big(\Id^{k_1-1}\otimes T_{r_2}\otimes\dots \otimes \Id^{k_{q-1}-k_{q-2}-1}\otimes T_{r_q}\otimes \Id^{p-k_{q-1}}\big)\Big)r_{\sigma^{-1}}\Bigg) \\
		&+\sum_{\substack{2\leqslant p\leqslant n \\ 1\leqslant q\leqslant p}}
        \sum_{\substack{ r_2+\dots+r_q+p-q=n-r_1\\r_1\geqslant 2,\ r_2, \dots, r_q\geqslant 1\\1\leqslant i\leqslant r_1\\1\leqslant k_1<\dots< k_{q-1}\leqslant p }}
        \sum_\sigma(-1)^{\beta}\lambda^{p-q}\left(-\frac{1}{2}\right)\sgn(\sigma)\notag\\
		&\label{eq:fpartialTn_4 sym version}\qquad R_{r_1}\Bigg(f\Big( \Id^{i-1}\otimes \ell_p\big(\Id^{k_1-1}\otimes T_{r_2}\otimes\dots \otimes \Id^{k_{q-1}-k_{q-2}-1}\otimes T_{r_q}\otimes \Id^{p-k_{q-1}}\big)\otimes \Id^{r_1-i}\Big)r_{\sigma^{-1}}\Bigg),
	\end{align}
where $\beta'=2+\sum_{j=2}^q(r_j-1)(p-k_{j-1})$ is obtained from $\beta$ by taking $r_1=i=1$.

Substituting the indices in \eqref{eq:fpartialTn_2 sym version} and applying Lemma~ \ref{lem:2mid(p-q)=0 sym version}---which remains valid even when the coefficient $(-1)^{\beta'}$ is included---we see that it equals
\begin{align*}
    &\sum_{\substack{2\leqslant p\leqslant n \\ 0\leqslant q\leqslant p-1}}
    \sum_{\substack{ r_1+\dots+r_q+p-q=n\\r_1, \dots, r_q\geqslant 1\\1\leqslant i_1<\dots< i_{q}\leqslant p }}
    \sum_\sigma(-1)^{\beta''}
    \left(-\frac{1}{2}\right)\lambda^{p-q}\sgn(\sigma)
	f\left(\ell_p\left(\Id^{i_1-1}\otimes T_{r_1}\otimes\dots \otimes \Id^{i_{q}-i_{q-1}-1}\otimes T_{r_q}\otimes \Id^{p-i_{q}}\right)\right)\notag\\
	&=\sum_{\substack{2\leqslant p\leqslant n \\ 0\leqslant q\leqslant p-1\\ 2\nmid(p-q)}}
    \sum_{\substack{ r_1+\dots+r_q+p-q=n\\r_1, \dots, r_q\geqslant 1\\1\leqslant i_1<\dots< i_{q}\leqslant p }}
    \sum_\sigma(-1)^{\beta''}
    \left(-\frac{1}{2}\right)\lambda^{p-q}\sgn(\sigma)
	\ell_p\left(\Id^{i_1-1}\otimes R_{r_1}\otimes\dots \otimes \Id^{i_{q}-i_{q-1}-1}\otimes R_{r_q}\otimes \Id^{p-i_{q}}\right).
\end{align*}
Here $\beta''=2+\sum_{j=1}^q(r_j-1)(p-i_j)$ after the  index substitution.

Similarly, we have
\begin{align*}
	\eqref{eq:fpartialTn_3 sym version}&=\sum_{\substack{2\leqslant p\leqslant n \\ 0\leqslant q\leqslant p-1\\ 2\nmid(p-q)}}
    \sum_{\substack{ r_1+\dots+r_q+p-q=n\\r_1, \dots, r_q\geqslant 1\\1\leqslant i_1<\dots< i_{q}\leqslant p }}
    \sum_\sigma(-1)^{\beta'}\left(-\frac{1}{2}\right)\lambda^{p-q-1}\sgn(\sigma)\\
	&\qquad R_1\left( \ell_p\left(\Id^{i_1-1}\otimes R_{r_1}\otimes\dots \otimes \Id^{i_{q}-i_{q-1}-1}\otimes R_{r_q}\otimes \Id^{p-i_{q}}\right)\right)r_{\sigma^{-1}} \\
	&=\sum_{\substack{2\leqslant p\leqslant n \\ 1\leqslant q\leqslant p\\2\mid(p-q)}}
    \sum_{\substack{ r_2+\dots+r_q+p-q=n-r_1\\ r_1=1,\ r_2, \dots, r_q\geqslant 1\\1\leqslant k_1<\dots< k_{q-1}\leqslant p }}
    \sum_\sigma(-1)^{\beta}\left(-\frac{1}{2}\right)\lambda^{p-q}\sgn(\sigma)\\
	&\qquad R_1\left( \ell_p\left(\Id^{k_1-1}\otimes R_{r_2}\otimes\dots \otimes \Id^{k_{q-1}-k_{q-2}-1}\otimes R_{r_q}\otimes \Id^{p-k_{q-1}}\right)\right)r_{\sigma^{-1}},
\end{align*}
and
\begin{align*}
	\eqref{eq:fpartialTn_4 sym version}=&\sum_{\substack{2\leqslant p\leqslant n \\ 1\leqslant q\leqslant p\\ 2\mid(p-q)}}
    \sum_{\substack{ r_2+\dots+r_q+p-q=n-r_1\\r_1\geqslant 2,\ r_2, \dots, r_q\geqslant 1\\1\leqslant i\leqslant r_1\\1\leqslant k_1<\dots< k_{q-1}\leqslant p }}
    \sum_\sigma(-1)^{\beta}\lambda^{p-q}\left(-\frac{1}{2}\right)\sgn(\sigma)\\
	&\qquad R_{r_1}\left( \Id^{i-1}\otimes \ell_p\left(\Id^{k_1-1}\otimes R_{r_2}\otimes\dots \otimes \Id^{k_{q-1}-k_{q-2}-1}\otimes R_{r_q}\otimes \Id^{p-k_{q-1}}\right)\otimes \Id^{r_1-i}\right)r_{\sigma^{-1}}.
\end{align*}

Note that $\beta''=\widetilde\alpha'+1$. Thus
\begin{align*}
\eqref{eq:fpartialTn_1 sym version}+\eqref{eq:fpartialTn_2 sym version}&=\sum_{ \substack{2\leqslant p\leqslant n \\ 0\leqslant q\leqslant p\\ 2\mid(p-q)}}
\sum_{\substack{ r_1+\dots+r_q+p-q=n\\r_1, \dots, r_q\geqslant 1\\1\leqslant i_1<\dots< i_{q}\leqslant p }}
\sum_\sigma(-1)^{\widetilde\alpha'}\left(-\frac{1}{2}\right)\lambda^{p-q}\sgn(\sigma)\\
&\qquad \ell_p\left(\Id^{i_1-1}\otimes R_{r_1}\otimes\dots \otimes \Id^{i_{q}-i_{q-1}-1}\otimes R_{r_q}\otimes \Id^{p-i_{q}}\right)r_{\sigma^{-1}},
\end{align*}
and
\begin{align*}
	\eqref{eq:fpartialTn_3 sym version}+\eqref{eq:fpartialTn_4 sym version}=&\sum_{ \substack{2\leqslant p\leqslant n \\ 1\leqslant q\leqslant p\\ 2\mid(p-q)}}
    \sum_{\substack{ r_1+\dots+r_q+p-q=n-r_1\\r_1, \dots, r_q\geqslant 1\\1\leqslant i\leqslant r_1\\1\leqslant k_1<\dots< k_{q-1}\leqslant p }}
    \sum_\sigma(-1)^{\beta}\lambda^{p-q}\left(-\frac{1}{2}\right)\sgn(\sigma)\\
	&\qquad R_{r_1}\left( \Id^{i-1}\otimes \ell_p\left(\Id^{k_1-1}\otimes R_{r_2}\otimes\dots \otimes \Id^{k_{q-1}-k_{q-2}-1}\otimes R_{r_q}\otimes \Id^{p-k_{q-1}}\right)\otimes \Id^{r_1-i}\right)r_{\sigma^{-1}}.
\end{align*}
Therefore, $f\partial(T_n)=\eqref{eq:fpartialTn_1 sym version}+\eqref{eq:fpartialTn_2 sym version}+\eqref{eq:fpartialTn_3 sym version}+\eqref{eq:fpartialTn_4 sym version}=\partial f(T_n)$, since $\alpha\equiv \widetilde\alpha' \pmod 2$. \qed

\subsection{When does the minimal model exist?}
\begin{thm}
	\label{thm:minimal model of MRBL}
	The operad $\MRBL$ admits a minimal model if and only if $\sqrt{-\kappa}$ exists in the ground field $\bfk$.
\end{thm}
\begin{proof}
	If $\sqrt{-\kappa}$ exists in $\bfk$, let $\lambda=\sqrt{-\kappa}$. Then the modified Rota-Baxter Lie algebra of weight $\kappa$ is precisely a Rota-Baxter Lie algebra of weight $\lambda$. It then follows from Theorems \ref{thm:cofibrant resolution of MRBL} and \ref{thm:RBLinfty iso MRBLinfty} that $\MRBLinfty$ is the minimal model of $\MRBL$ up to isomorphism.
	
	Conversely, assume that $\MRBL$ admits a minimal model $(\calF(M), \partial)$. By the definition of a minimal model, there is an isomorphism $\varphi:\rmH_0(\calF(M))=\operatorname{ker}(\partial_0)/ \operatorname{im}(\partial_1)\cong \MRBL$. Consider the composition
	$$
	\psi:\operatorname{ker}(\partial_0)\overset{p}{\twoheadrightarrow} \rmH_0(\calF(M))\overset{\varphi}{\rightarrow} \MRBL,
	$$
	where $p$ is the canonical projection; thus $\psi$ is surjective. For any nonzero $a,b\in\bfk$, there exist $x,y\in\operatorname{ker}(\partial_0)$ such that $\psi(x)=a\,\Id+b\,R$ and $\psi(y)=\ell$. Then $R=\frac{1}{b}(\psi(x)-a\,\Id)$, and
	\begin{align*}
		\ell(R\otimes R)&=\frac{1}{b^2}\,\psi(y)\Big((\psi(x)-a\,\Id)\otimes(\psi(x)-a\,\Id)\Big)\\
		&=\frac{1}{b^2}\,\psi(y)\Big(\psi(x)\otimes \psi(x)\Big)-\frac{a}{b^2}\,\psi(y)\Big(\psi(x)\otimes \Id+\Id\otimes \psi(x)\Big)+\frac{a^2}{b^2}\,\psi(y),\\
		R\ell(R\otimes \Id+\Id\otimes R)+\kappa\,\ell&=\frac{1}{b^2}\,(\psi(x)-a\,\Id)\psi(y)\Big((\psi(x)-a\,\Id)\otimes \Id+\Id\otimes (\psi(x)-a\,\Id)\Big)+\kappa\,\psi(y)\\
		&=\frac{1}{b^2}\,\psi(x)\psi(y)\Big(\psi(x)\otimes \Id+\Id\otimes \psi(x)-2a\,\Id\otimes \Id\Big)\\
		&\quad -\frac{a}{b^2}\,\psi(y)\Big(\psi(x)\otimes \Id+\Id\otimes \psi(x)-2a\,\Id\otimes \Id\Big)+\kappa\,\psi(y)\\
		&=\frac{1}{b^2}\,\psi(x)\psi(y)\Big(\psi(x)\otimes \Id+\Id\otimes \psi(x)\Big)-\frac{2a}{b^2}\,\psi(x)\psi(y)\\
		&\quad -\frac{a}{b^2}\,\psi(y)\Big(\psi(x)\otimes \Id+\Id\otimes \psi(x)\Big)+\frac{2a^2}{b^2}\,\psi(y)+\kappa\,\psi(y).
	\end{align*}
	Thus the generating relation of modified Rota-Baxter Lie algebra becomes
	\begin{align*}
		&\ell(R\otimes R)-R\ell(R\otimes \Id+\Id\otimes R)-\kappa\,\ell\\
		&=\frac{1}{b^2}\Big(\psi(y)(\psi(x)\otimes \psi(x))-\psi(x)\psi(y)(\psi(x)\otimes \Id+\Id\otimes \psi(x))+2a\,\psi(x)\psi(y)\Big)-\left(\frac{a^2}{b^2}+\kappa\right)\psi(y).
	\end{align*}
	This implies that
	\begin{align*}
		0&=\varphi^{-1}\bigl(\ell(R\otimes R)-R\ell(R\otimes \Id+\Id\otimes R)-\kappa\,\ell\bigr)\\
		&=\frac{1}{b^2}\Big(p(y)(p(x)\otimes p(x))-p(x)p(y)(p(x)\otimes \Id+\Id\otimes p(x))+2ap(x)p(y)\Big)-\left(\frac{a^2}{b^2}+\kappa\right)p(y)\\
		&=p\left(\frac{1}{b^2}\Big(y(x\otimes x)-xy(x\otimes \Id+\Id\otimes x)+2a\,xy\Big)-\left(\frac{a^2}{b^2}+\kappa\right)y\right).
	\end{align*}
	 Hence
	$$
	\mathcal R:=\frac{1}{b^2}(y(x\otimes x)-xy(x\otimes \Id+\Id\otimes x)+2axy)-\left(\frac{a^2}{b^2}+\kappa\right)y\in\operatorname{im}(\partial_1).
	$$
	Therefore, there exists $z\in\calF(M)_1$ such that $\partial(z)=\mathcal R$. However, the minimality of $\calF(M)$ requires that $\partial(M)\subseteq \calF(M)^{\geqslant 2}$, the part of $\calF(M)$ of weight at least $2$. Since $\partial$ is a morphism of operads, we must have $\mathcal R=\partial(z)\in \calF(M)^{\geqslant 2}$. It follows that $\frac{a^2}{b^2}+\kappa=0$, i.e., $\sqrt{-\kappa}=\pm\frac{a}{b}$ exists in $\bfk$.
\end{proof}

\medskip

\section{From the ``minimal model'' to the controlling \texorpdfstring{$L_\infty$}{L∞}-algebras}\ 
\label{sec: from minimal model to the controlling L_infty algebras}

\subsection{The \texorpdfstring{$L_\infty$}{L∞}-structure on the deformation complex of modified Rota-Baxter Lie algebras}\

Let $V$ be a vector space. There are two important isomorphisms:
	\begin{align}
		\Hom((sV)^{\odot n}, sV)&\cong\Hom(\wedge^nV, V), &f&\mapsto \widetilde f:=s^{-1}\circ f\circ s^{\otimes n},\label{iso: widetilde}\\
		\Hom((sV)^{\odot n}, V)&\cong\Hom(\wedge^nV, V), &g&\mapsto \widehat g:=g\circ s^{\otimes n}\label{iso: widehat}.
	\end{align}

By the theory of homotopy symmetric (co)operads, we can now use the cofibrant resolution $\MRBLinfty$---or, more precisely, the Koszul dual homotopy symmetric cooperad $\MRBL^\ac$---to determine the controlling $L_\infty$-algebra for modified Rota-Baxter Lie algebras of arbitrary weight.

Let $V$ be a graded vector space. Define 
$$
\frakC_{\MRL}(V):={\bf{Hom}}(\MRBL^\ac, \End_V)_{\mathbb S}^{\prod}.
$$ 
We wish to determine the $L_\infty$-algebra structure on $\frakC_{\MRL}(V)$. However, the signs in the symmetric homotopy cooperad $\MRBL^\ac$ are rather complicated, so we apply a change of variables via the following isomorphisms:
\begin{align*}
	{\bf Hom}(\MRBL^\ac, \End_V)&\cong {\bf Hom}(\MRBL^\ac, {\bf Hom}(\mathcal S, \End_{sV}))\\
	&\cong {\bf Hom}(\MRBL^\ac\otimes_{\rmH}\mathcal S, \End_{sV})\\
	&\cong {\bf Hom}(\mathscr S(\MRBL^\ac), \End_{sV}).
\end{align*}
Hence
$$
\frakC_{\MRL}(V)\cong{\bf Hom}(\mathscr S(\MRBL^\ac), \End_{sV})_{\mathbb S}^{\prod}.
$$ 
Recall that $\mathscr{S}(\MRBL^\ac)(n)=\bfk u_n\oplus \bfk v_n$ with trivial $\mathbb S_n$-action, and that $|u_n|=0$, $|v_n|=1$. Then 
\begin{align*}
{\bf Hom}(\mathscr S(\MRBL^\ac), \End_{sV})_{\mathbb S}(n)&=\Hom_{\mathbb{S}_n}(\bfk u_n\oplus \bfk v_n,\Hom((sV)^{\otimes n},sV))\\
&\cong\Hom(\bfk u_n\oplus \bfk v_n,\Hom((sV)^{\odot n},sV))\\
&\cong\Hom(\bfk u_n,\Hom((sV)^{\odot n},sV))\oplus\Hom(\bfk v_n,\Hom((sV)^{\odot n},sV))\\
&\cong\Hom((sV)^{\odot n},sV)\oplus \Hom((sV)^{\odot n},V).
\end{align*}
Denote 
\begin{align*}
	\frakC_{\Lie}(V)=\prod_{n\geqslant 1}\Hom((sV)^{\odot n},sV) \qquad \text{and} \qquad \frakC_{\MRO}(V)=\prod_{n\geqslant 1}\Hom((sV)^{\odot n},V).
\end{align*}
Then we may identify $\frakC_{\MRL}(V)$ with $\frakC_{\Lie}(V)\oplus\frakC_{\MRO}(V)$. Consequently, by Proposition \ref{prop:Linfty on subspace of sym homotopy operad}, there is an $L_\infty$ structure on $\frakC_{\MRL}(V)$ described as follows.
\begin{enumerate}
	\item For $sh\in \Hom((sV)^{\odot n}, sV)\subset \frakC_{\Lie}(V)$ with $n= 2k$,  define
	$$
	l_1(sh) = (-\kappa)^{k}h\in \frakC_{\MRO}(V).
	$$
	\item For homogeneous elements $sf,sh\in \frakC_{\Lie}(V)$, define
	$$
	l_2(sf\otimes sh):=[sf,sh]_{\NR}\in \frakC_{\Lie}(V),
	$$
	where $[-,-]_{\NR}$ is the Nijenhuis-Richardson bracket introduced in Remark \ref{rmk: brace operation and NR bracket} (c).
	\item
		
    Let $1\leqslant m\leqslant n$ with $n-m=2k$. For homogeneous elements $sh\in \Hom((sV)^{\odot n},sV)\subset \frakC_{\Lie}(V)$ and
		$g_1,\dots,g_m\in \frakC_{\MRO}(V)$, define
		$l_{m+1}(sh\otimes g_1\otimes \dots \otimes g_m)\in \frakC_{\MRO}(V)$ by
		\begin{align*}
			\hspace{1.5cm} l_{m+1}(sh\otimes g_1\otimes \dots \otimes g_m)
			=&\sum_{\sigma\in \mathbb{S}_m}(-1)^\eta(-\kappa)^ks^{-1}sh\{sg_{\sigma(1)},\dots, sg_{\sigma(m)}\}\\
			&-\sum_{\sigma\in \mathbb{S}_m}(-1)^{\xi}(-\kappa)^{k}s^{-1}(sg_{\sigma(1)})\{sh\{sg_{\sigma(2)},\dots,sg_{\sigma(m)}\}\},
		\end{align*}
		where
		\begin{align*}
			(-1)^\eta&=\chi(\sigma;g_1,\dots, g_m)(-1)^{m(|h|+1)+\sum_{i=1}^{m-1}\sum_{j=1}^i|g_{\sigma(j)}|},\\
			(-1)^{\xi}&=\chi(\sigma;g_1,\dots, g_m)(-1)^{m(|h|+1)+\sum_{i=1}^{m-1}\sum_{j=1}^i|g_{\sigma(j)}|+(|h|+1)(|g_{\sigma(1)}|+1)}.
		\end{align*}
	
	\item Let $n\geqslant m\geqslant k\geqslant 1$. For homogeneous elements $sh\in \Hom((sV)^{\odot n},sV)\subset \frakC_{\Lie}(V)$ and
	$g_1,\dots,g_m\in \frakC_{\MRO}(V)$, define
	$$
	l_{m+1}(g_1\otimes\dots\otimes g_k \otimes sh\otimes g_{k+1}\otimes\dots \otimes g_m)\in \frakC_{\MRO}(V)
	$$
	by
	$$
    l_{m+1}(g_1\otimes\dots \otimes g_k \otimes sh\otimes g_{k+1}\otimes\dots \otimes g_m)=(-1)^{(|h|+1)(\sum_{j=1}^{k}|g_j|)+k}l_{m+1}(sh\otimes g_1\otimes \dots \otimes g_m),
    $$
	where the right-hand is as defined in item (c).
	
	\item All other components of the operations $\{l_n\}_{n\geqslant 1}$ vanish.
\end{enumerate}

\begin{thm}
	\label{thm:L-infinity on C_MRL}
	Let $V$ be a graded vector space and let $\kappa\in\bfk$. Then the graded space $\frakC_{\MRL}(V)$, endowed with the operations $\{l_n\}_{n\geqslant 1}$ defined above, forms an $L_\infty$-algebra.
\end{thm}

\medskip

\subsection{Homotopy modified Rota-Baxter Lie algebras}\ 
\label{subsec: homotopy Rota-Baxter Lie algebras}

Recall that we have constructed the operad for homotopy modified Rota-Baxter Lie algebras of weight $\kappa$. This naturally leads to the notion of homotopy modified Rota-Baxter Lie algebras.
\begin{defn}\label{def:homotopy Rota-Baxter Lie}
	Let $(V,d_V)$ be a chain complex. A homotopy modified Rota-Baxter Lie algebra of weight $\kappa$ on $V$ is a morphism of symmetric dg operads from $\MRBLinfty$ to the endomorphism operad $\End_V$.
\end{defn}

More explicitly, such a structure is described as follows. 
We still denote by $\ell_n$ and $R_n$ the images of $\ell_n, R_n\in\MRBLinfty$, respectively, under the morphism in Definition \ref{def:homotopy Rota-Baxter Lie}, and set $\ell_1=d_V$. Then Equations \eqref{eq:differential of l_n in MRBLinfty} and \eqref{eq:differential of R_n in MRBLinfty} give 
\begin{align}\label{eq:initial equations for l_n in homotopy MRBL}
	\sum_{j=1}^n\sum_{i=1}^{n-j+1}\sum_\sigma(-1)^{i+j(n-i)} \sgn(\sigma)\ell_{n-j+1}(\Id^{\otimes i-1}\otimes\ell_j\otimes\Id^{\otimes n-i-j+1})r_{\sigma^{-1}}=0,
\end{align}
and
\begin{align}\label{eq:initial equations for R_n in homotopy MRBL}
	&\sum_{\substack{0\leqslant q\leqslant p\\ 2\mid(p-q)}}
    \sum_{\substack{1\leqslant i_1<\dots<i_q\leqslant p\\ r_1+\dots+r_q+p-q=n\\r_1,\dots,r_q\geqslant 1}}
    \sum_{\sigma}(-1)^\alpha(-\kappa)^{\frac{p-q}{2}} \sgn(\sigma)\ell_p(\Id^{\otimes i_1-1}\otimes R_{r_1}\otimes\dots\otimes\Id^{\otimes i_q-i_{q-1}-1}\otimes R_{r_q}\otimes\Id^{p-i_q})r_{\sigma^{-1}}\\
	&\quad +\sum_{\substack{1\leqslant q\leqslant p\\ 2\mid(p-q)}}\sum_{\substack{ r_1+\dots+r_q+p-q=n\\r_1, \dots, r_q\geqslant 1\\1\leqslant i\leqslant r_1\\1\leqslant k_1<\dots< k_{q-1}\leqslant p }}\sum_{\sigma}(-1)^\beta(-\kappa)^{\frac{p-q}{2}}\sgn(\sigma)\notag\\ 
	&\qquad R_{r_1}(\Id^{\otimes i-1}\otimes\ell_p(\Id^{\otimes k_1-1}\otimes R_{r_2}\otimes\dots\otimes\Id^{k_{q-1}-k_{q-2}-1}\otimes R_{r_q})\otimes\Id^{r_1-i}\otimes\Id^{p-k_{q-1}})r_{\sigma^{-1}}=0,\notag
\end{align}
where $\sigma$, $\alpha$, and $\beta$ are the same as those appearing in Equations \eqref{eq:differential of l_n in MRBLinfty} and \eqref{eq:differential of R_n in MRBLinfty}.

\begin{remark}
    It follows from the proof of Lemma \ref{lem:shuffle brace operation on End_sV} and the isomorphism \eqref{iso: widetilde} that Equation \eqref{eq:initial equations for l_n in homotopy MRBL} is equivalent to 
\begin{align}
	\sum_{i=1}^{n}\sum_{\sigma\in\Sh(i,n-i)}(-1)^{i(n-i)}\sgn(\sigma)\ell_{n-i+1}(\ell_i\otimes\Id^{\otimes n-i})r_\sigma=0,
\end{align}
which is precisely the generalized Jacobi identity for $L_\infty$-algebras. 
\end{remark}

By Proposition \ref{prop:Linfinity give MC}, we have an equivalent definition for homotopy modified Rota-Baxter Lie algebras.
\begin{prop}\label{prop:MC element<=>MRBL}
	A homotopy modified Rota-Baxter Lie algebra is equivalent to a Maurer-Cartan element in $\frakC_{\MRL}(V)$. In particular, if $V$ is concentrated in degree $0$, a Maurer-Cartan element in $\frakC_{\MRL}(V)$ is equivalent to a modified Rota-Baxter Lie algebra of weight $\kappa$ on $V$.
\end{prop}
\begin{proof}
    Let $\alpha=(\nu,\tau)\in\frakC_{\MRL}(V)_{-1}=\Hom((sV)^{\odot 2}, sV)\oplus\Hom(sV, V)$. Then 
	\begin{align*}
		l_1(\alpha)&=(0, -\kappa s^{-1}\nu),\\
		l_2(\alpha^{\otimes 2})&=(l_2(\nu^{\otimes 2}), 0)=([\nu,\nu]_{\NR},0),\\
		l_3(\alpha^{\otimes 3})&=(0, l_3(\nu\otimes\tau\otimes\tau+l_3(\tau\otimes\nu\otimes\tau+l_3(\tau\otimes\tau\otimes\nu))\\
		&=(0, 3l_3(\tau\otimes\nu\otimes\tau))\\
		&=(0, -6s^{-1}\nu\{s\tau, s\tau\}+6\tau\nu\{s\tau\}).
	\end{align*}
	Thus $\alpha$ is a Maurer-Cartan element if and only if 
	\begin{align}\label{eq:NR bracket=0}
		[\nu,\nu]_{\NR}=0,
	\end{align}
    and
    \begin{align}\label{eq:tau in MC-eq sym version}
		-\kappa s^{-1}\nu+s^{-1}\nu\{s\tau, s\tau\}-\tau\nu\{s\tau\}=0.
	\end{align}
Set $\ell:=\widetilde\nu=s^{-1}\circ\nu\circ(s\otimes s)$ and $R:=\widehat\tau=\tau\circ s$. Then Equation \eqref{eq:NR bracket=0} says that $\ell$ satisfies the Jacobi identity, while Equation \eqref{eq:tau in MC-eq sym version} is equivalent to
\begin{align*}
	\kappa\ell-\ell(R\otimes R)+R\ell(R\otimes\Id+\Id\otimes R)=0,
\end{align*}
which is precisely the defining relation for a modified Rota-Baxter operator of weight $\kappa$ on the Lie algebra $(V,\ell)$.
\end{proof}

\medskip

\subsection{Cohomology theory of modified Rota-Baxter operators}\  
\label{subsec: cohomology theory of modified Rota-Baxter operators}

Let $(\frakg,\ell=[-,-])$ be a Lie algebra and let $M$ be a $\frakg$-module. Recall that the Chevalley-Eilenberg cochain complex of $\frakg$ with coefficients in $M$ is 
$$
\rmC_{\Lie}^{\bullet}(\frakg, M):=\Bigg(\bigoplus_{n=0}^\infty\rmC_{\Lie}^n(\frakg, M), \partial_\Lie^\bullet\Bigg),
$$ 
where $\rmC_{\Lie}^n(\frakg, M)=\Hom(\wedge^n\frakg, M)$, and for $f\in\rmC_{\Lie}^n(\frakg, M)$, $x_1,\dots,x_{n+1}\in\frakg$,
\begin{align*}
	\partial_\Lie^n(f)(x_1\wedge\dots \wedge x_{n+1})=&\sum_{i=1}^{n+1}(-1)^{n+i}x_i f(x_1\wedge\dots\wedge \widehat{x_i}\wedge\dots\wedge x_{n+1})\\
	&+\sum_{1\leqslant i<j\leqslant n+1}(-1)^{i+j+n+1}f([x_i,x_j]\wedge x_1\wedge\dots\wedge \widehat{x_i}\wedge\dots\wedge \widehat{x_j}\wedge\dots\wedge x_{n+1}).
\end{align*}

\begin{defn}
	Let $(\frakg, \ell, R)$ be a modified Rota-Baxter Lie algebra of weight $\kappa$, and let  $M$ be a module over the Lie algebra $(\frakg,\ell)$. We say that $M$ is a \textbf{module over the modified Rota-Baxter Lie algebra} $(\frakg, \ell, R)$ or a \textbf{modified Rota-Baxter Lie module} if $M$ is equipped with a linear operator $R_{M}:M\to M$ such that  
	\begin{align*}
		R(a)R_{M}(m)=R_{M}(a R_{M}(m)+R(a) m)+\kappa\,am,
	\end{align*}
    for all $a\in \frakg$ and $m\in M$.
\end{defn}

Of course, $(\frakg, \ell)$ itself is a module over the modified Rota-Baxter Lie algebra $(\frakg, \ell, R)$, called the \textbf{regular modified Rota-Baxter Lie module}.

\begin{prop} 
Let $(\frakg, \ell, R)$ be a modified Rota-Baxter Lie algebra of weight $\kappa$. Define a new binary operation by
	\begin{align*}
		[a,b]_R:= [a,R(b)]+[R(a),b]
	\end{align*}
	for $a,b\in \frakg$. Then
	\begin{enumerate}
		\item $(\frakg,[-,-]_R)$ is again a Lie algebra;
		
		\item the triple $(\frakg,[-,-]_R,R)$ also forms a modified Rota-Baxter Lie algebra of weight $\kappa$, which we denote simply by $\frakg_R$;
		
		\item the operator $R$ satisfies $R([a,b]_R)=[R(a),R(b)]-\kappa~[a,b]$, for all $a,b\in \frakg$.
	\end{enumerate}
\end{prop}

One can construct new modified Rota-Baxter Lie modules from old ones.

\begin{prop}
	Let $(\frakg, \ell, R)$ be a modified Rota-Baxter Lie algebra of weight $\kappa$, and let $(M,R_{M})$ be a modified Rota-Baxter Lie module over it. Define a new action $\star$ of $\frakg$ on $M$ by 
	\begin{align*}
		a\star m&:=R(a)m-R_{M}(am),
	\end{align*}
    for all $a\in \frakg, m\in M$. Then this action makes $M$ into a modified Rota-Baxter Lie module over $\frakg_R$. We denote this new module by $M_\star$.
\end{prop}

Let $(\frakg, \ell, R)$ be a modified Rota-Baxter Lie algebra and let $(M, R_M)$ be a modified Rota-Baxter Lie module over it. One may then consider the Chevalley-Eilenberg cochain complex of $\frakg_R$ with coefficients in $M_\star$, namely $\rmC_{\Lie}^\bullet(\frakg_R,{M_\star})$.

\begin{defn} \label{def:cohomology of modified Rota-Baxter Lie operator}
	Let $(\frakg, \ell, R)$ be a modified Rota-Baxter Lie algebra of weight $\kappa$, and let $M = (M, R_{M})$ be a modified Rota-Baxter Lie module over it. Define 
	$$ 
	\rmC^\bullet_{\MRO}(\frakg,M):=\rmC^\bullet_{\Lie}(\frakg_R,M_\star)=\Bigg( \bigoplus_{n=0}^\infty\rmC_{\Lie}^n(\frakg_R,M_\star), \partial_\MRO^\bullet\Bigg)
	$$ 
	and call it the \textbf{cochain complex of the modified Rota-Baxter operator $R$ with coefficients in $(M, R_{M})$}. The cohomology of $\rmC^\bullet_{\MRO}(\frakg,M)$, denoted by $\rmH^\bullet_{\MRO}(\frakg,M)$, is called the \textbf{cohomology of modified Rota-Baxter operator $R$ with coefficients in $M=(M, R_{M})$}.
	
	When $M$ is the regular modified Rota-Baxter Lie module $(\frakg,R)$, we denote $\rmC^\bullet_{\MRO}(\frakg,\frakg)$ by $\rmC^\bullet_{\MRO}(\frakg)$
	and call it the \textbf{cochain complex of modified Rota-Baxter operator $R$}; the corresponding cohomology is denoted by $\rmH^\bullet_{\MRO}(\frakg)$ and called the \textbf{cohomology of modified Rota-Baxter operator $R$}.
\end{defn}

More explicitly, for $ n\geqslant 0$, $\rmC^n_{\MRO}(\frakg,M)= {\Hom}(\wedge^n\frakg, M)$, and the differential $\partial_\MRO^n: \rmC^n_{\MRO}(\frakg,M) \to \rmC^{n+1}_{\MRO}(\frakg,M)$ is given, for $f\in \rmC^n_{\MRO}(\frakg,M)$ and $a_{1},\dots , a_{n+1}\in \frakg$, by
\begin{align*}
	& \partial_\MRO^n(f)(a_{1,n+1}) \\
	=& \sum_{i=1}^{n+1}(-1)^{n+i}a_{i}\star f(a_1\wedge\dots\wedge\widehat{a_i}\wedge\dots\wedge a_{n+1})\\
	&+\sum_{1\leqslant i<j\leqslant n+1}(-1)^{i+j+n+1}f([a_i,a_j]_R\wedge a_1\wedge\dots\wedge\widehat{a_i}\wedge\dots\wedge\widehat{a_j}\wedge\dots\wedge a_{n+1})\\
	=& \sum_{i=1}^{n+1}(-1)^{n+i}R(a_{i})f(a_1\wedge\dots\wedge\widehat{a_i}\wedge\dots\wedge a_{n+1})
	-\sum_{i=1}^{n+1}(-1)^{n+i}R_M(a_{i}f(a_1\wedge\dots\wedge\widehat{a_i}\wedge\dots\wedge a_{n+1}))\\
	&+\sum_{1\leqslant i<j\leqslant n+1}(-1)^{i+j+n+1}f([a_i,R(a_j)]\wedge a_1\wedge\dots\wedge\widehat{a_i}\wedge\dots\wedge\widehat{a_j}\wedge\dots\wedge a_{n+1})\\
	&+\sum_{1\leqslant i<j\leqslant n+1}(-1)^{i+j+n+1}f([R(a_i),a_j]\wedge a_1\wedge\dots\wedge\widehat{a_i}\wedge\dots\wedge\widehat{a_j}\wedge\dots\wedge a_{n+1}).
\end{align*}

\subsection{Cohomology theory of modified Rota-Baxter Lie algebras}  \label{subsec: cohomology theory of modified Rota-Baxter Lie algebras}\ 

In this subsection, we combine the Chevalley-Eilenberg cochain complex of the Lie algebra $(\frakg,\ell)$ with the cochain complex of modified Rota-Baxter operators to define a cohomology theory for modified Rota-Baxter Lie algebras.  

Let $\frakg=(\frakg, \ell, R)$ be a modified Rota-Baxter Lie algebra of weight $\kappa$, and let $M = (M, R_{M})$ be a modified Rota-Baxter Lie module over it. Let $\rmC_{\Lie}^\bullet(\frakg,M)$ be the Chevalley-Eilenberg cochain complex of $(\frakg,\ell)$ with coefficients in $M$, and let $\rmC_{\MRO}^\bullet(\frakg,M)$ be the cochain complex of modified Rota-Baxter operators $R$ with coefficients in $(M, R_M)$. We now construct a chain map $$
\Psi^\bullet : \rmC_{\Lie}^\bullet(\frakg,M) \to \rmC_{\MRO}^\bullet(\frakg,M).
$$
Define $\Psi^0=\Id_{\Hom(\bfk,M)}=\Id_M$. For $f\in \rmC^n_{\Lie}(\frakg,M)$ with $n\geqslant 1$, define $\Psi^n(f)$ by
\begin{align*}
	& \Psi^n(f)(a_1\wedge\dots\wedge a_n)\\
	=  & \sum_{\substack{i=n-2k\geqslant 0\\ k\geqslant 0}}(-\kappa)^{k}\sum_{1\leqslant t_{1}<t_{2}<\dots <t_{i}\leqslant n}f(a_{1\wedge(t_{1}-1)}\wedge R(a_{t_{1}})\wedge a_{(t_1+1)\wedge (t_2-1)}\wedge\dots\wedge R(a_{t_{i}})\wedge a_{(t_{i}+1)\wedge n})\\
	&- \sum_{\substack{i=n-2k-1\geqslant 0\\ k\geqslant 0}}(-\kappa)^{k}\sum_{1\leqslant t_{1}<t_{2}<\dots <t_{i}\leqslant n}R_{M}\circ f(a_{1\wedge(t_{1}-1)}\wedge R(a_{t_{1}})\wedge a_{(t_1+1)\wedge (t_2-1)}\wedge\dots\wedge R(a_{t_{i}})\wedge a_{(t_{i}+1)\wedge n}),
\end{align*}
where $a_{m\wedge n}:=a_m\wedge a_{m+1}\wedge\dots\wedge a_{n}$ for integers $m\leqslant n$.

\begin{prop} \label{prop:chain map}
The map $\Psi^\bullet : \rmC_{\Lie}^\bullet(\frakg,M) \to \rmC_{\MRO}^\bullet(\frakg,M)$ is a chain map.
\end{prop}
This result is equivalent to the fact that the cochain complex $\rmC_{\MRL}^\bullet(\frakg, M)$ of the modified Rota-Baxter Lie algebra $(\frakg, \ell, R)$ with coefficients in $(M, R_{M})$ defined below is indeed a cochain complex; it therefore follows from Theorem \ref{thm:twisted L_infty=sC_MRBL as complex}.

\begin{defn} \label{def:cohomology of modified Rota-Baxter Lie algebra}
Let $M=(M, R_M)$ be a modified Rota-Baxter Lie module over a modified Rota-Baxter Lie algebra $\frakg=(\frakg, \ell, R)$ of weight $\kappa$. Define the \textbf{cochain complex $\rmC^\bullet_{\MRL}(\frakg,M)=\left( \rmC^\bullet_{\MRL}(\frakg,M) , \partial_\MRL^\bullet\right) $ of modified Rota-Baxter Lie algebra $(\frakg, \ell, R)$ with coefficients in $(M, R_{M})$} to be the negative shift of the mapping cone of $\Psi ^\bullet$. That is, 
	\begin{align*}
		\rmC_{\MRL}^n(\frakg,M)=	
		\begin{cases}
			\rmC_{\Lie}^0(\frakg,M), & n=0;\\
			\rmC_{\Lie}^n(\frakg,M)\oplus \rmC_{\MRO}^{n-1}(\frakg,M), & n\geqslant 1,
		\end{cases}
	\end{align*}
	with differential $\partial_\MRL^n : \rmC_{\MRL}^n(\frakg,M)\to \rmC_{\MRL}^{n+1}(\frakg,M)$ given by
	\begin{align*}
		\partial_\MRL^n(f,g)=(\partial_\Lie^n(f),-\partial_\MRO^{n-1}(g)-\Psi^n(f)),
	\end{align*}
	for $f\in \rmC_{\Lie}^n(\frakg,M)$ and $g\in \rmC_{\MRO}^{n-1}(\frakg,M)$. The cohomology of $(\rmC^\bullet_{\MRL}(\frakg,M),\partial_\MRL^\bullet)$, denoted by $\rmH_{\MRL}^\bullet(\frakg,M)$, is called the \textbf{cohomology of the modified Rota-Baxter Lie algebra $(\frakg, \ell, R)$ with coefficients in $(M, R_{M})$}. When $(M, R_{M})=(\frakg, R)$, we write $\rmC_{\MRL}^\bullet(\frakg):=\rmC_{\MRL}^\bullet(\frakg,\frakg)$ and  $\rmH_{\MRL}^\bullet(\frakg):=\rmH_{\MRL}^\bullet(\frakg,\frakg)$, and call them the \textbf{cochain complex} and the \textbf{cohomology of modified Rota-Baxter Lie algebra $(\frakg, \ell, R)$}, respectively.
\end{defn}

\begin{thm}\label{thm:twisted L_infty=sC_MRBL as complex}
	Let $(\frakg, \ell, R)$ be a modified Rota-Baxter Lie algebra of weight $\kappa$. Twist the $L_\infty$-algebra $\frakC_{\MRL}(\frakg)$ by the Maurer-Cartan element $\alpha$ corresponding to the modified Rota-Baxter Lie algebra structure $(\frakg, \ell, R)$. Then the underlying complex of $\frakC_{\MRL}(\frakg)$ endowed with differential $l_1^\alpha$ is exactly  $s\rmC_{\MRL}^\bullet(\frakg)$.
\end{thm}
\begin{proof}
	Let $\alpha=(\nu,\tau)=(-s\circ\ell\circ(s^{-1}\otimes s^{-1}),R\circ s^{-1})$ be the Maurer-Cartan element corresponding to $(\frakg, \ell, R)$ as in the proof of Proposition \ref{prop:MC element<=>MRBL}. By the twisting procedure, there is a new $L_\infty$-algebra structure $\{l_n^\alpha\}_{n\geqslant 1}$ on $\frakC_{\MRL}(\frakg)$. We will show that the following diagram commutes.
	\begin{center}
	\begin{tikzcd}
		{\Hom((s\frakg)^{\odot n},s\frakg)\oplus\Hom((s\frakg)^{\odot n-1},\frakg)} \arrow[r, "l_1^\alpha"] \arrow[d,"\cong"]  & {\Hom((s\frakg)^{\odot n+1},s\frakg)\oplus\Hom((s\frakg)^{\odot n},\frakg)} \arrow[d,"\cong"]                      \\
		{\Hom(\wedge^n\frakg,\frakg)\oplus\Hom(\wedge^{n-1}\frakg,\frakg)} \arrow[r, "-\partial_{\MRL}^n"] & {\Hom(\wedge^{n+1}\frakg,\frakg)\oplus\Hom(\wedge^n\frakg,\frakg)} 
	\end{tikzcd}
    \end{center}

For any $sf\in\Hom((s\frakg)^{\odot n},s\frakg)$,
\begin{align*}
	l_1^\alpha(sf)&=\sum_{i=0}^\infty\frac{1}{i!}(-1)^{i+\frac{i(i-1)}{2}}l_{i+1}(\alpha^{\otimes i}\otimes sf)\\
	&=\Bigg( -l_2(\nu\otimes sf), \sum_{i=0}^n\frac{1}{i!}(-1)^{\frac{i(i+1)}{2}}l_{i+1}(\tau^{\otimes i}\otimes sf)\Bigg).
\end{align*}
By definition, $-l_2(\nu\otimes sf)=[\nu,sf]_\NR$, which corresponds to $-\partial_\Lie^n(\widetilde{sf})$ under the isomorphism \eqref{iso: widetilde}. On the other hand, 
\begin{align*}
	\sum^n_{i=0}\frac{1}{i!}(-1)^{\frac{i(i+1)}{2}}l_{i+1}(\tau^{\otimes i}\otimes sf)
	&= l_1(sf)+\sum_{i=1}^{n-1}\frac{1}{i!}(-1)^{\frac{i(i+1)}{2}}l_{i+1}(\tau^{\otimes i}\otimes sf)\\
	&= l_1(sf)+\sum_{\substack{i=n-2k>0\\ k\geqslant 0}}\frac{1}{i!}(-1)^{\frac{i(i+1)}{2}}(-1)^{i(|f|+1)+i}l_{i+1}(sf\otimes\tau^{\otimes i})\\
	&= l_1(sf)+ \sum_{\substack{i=n-2k>0\\ k\geqslant 0}}\frac{1}{i!}(-1)^{\frac{i(i+1)}{2}+i|f|+i(|f|+1)+\frac{i(i-1)}{2}}i!(-\kappa)^{k}f\{\underbrace{s\tau,\dots,s\tau}_{i}\}\\
	&\ \ -{}  \sum_{\substack{i=n-2k>0\\ k\geqslant 0}}\frac{1}{i!}(-1)^{\frac{i(i+1)}{2}+i|f|+i(|f|+1)+\frac{i(i-1)}{2}}i!(-\kappa)^{k}\tau\circ(sf\{\underbrace{s\tau,\dots,s\tau}_{i-1}\})\\
	&= \sum_{\substack{i=n-2k\geqslant 0\\ k\geqslant 0}}(-\kappa)^{k}f\{\underbrace{s\tau,\dots,s\tau}_{i}\}-\sum_{\substack{i=n-2k-1\geqslant 0\\ k\geqslant 0}}(-\kappa)^{k}\tau\circ(sf\{\underbrace{s\tau,\dots,s\tau}_{i}\}),
\end{align*}
which corresponds to $\Psi^n(\widetilde{sf})$ under the isomorphism \eqref{iso: widehat}. 

For any $g\in\Hom((s\frakg)^{\odot n-1},\frakg)$, we have
\begin{align*}
	l_1^{\alpha}(g)& =\sum_{i=0}\limits^{\infty}\frac{1}{i!}(-1)^{\frac{i(i+1)}{2}}l_{i+1}(\alpha^{\otimes i}\otimes g)\\
	{} & =-\frac{1}{2!}\bigl(l_3(\nu\otimes\tau\otimes g)+l_3(\tau\otimes \nu\otimes g)\bigr)\\
	{} & =s^{-1}\nu\{s\tau, sg\}-\tau\circ(\nu\{sg\})+s^{-1}\nu\{sg, s\tau\}+(-1)^{n-1}g\{\nu\{s\tau\}\},
\end{align*}
which corresponds to $\partial_\MRO^{n-1}(\widehat{g})$ under the isomorphism (\ref{iso: widehat}). The proof is complete.
\end{proof}

\begin{prop}\label{prop:MRBO as MC element}
	Let $(\frakg, \ell)$ be a Lie algebra. Then 
	\begin{enumerate}
		\item the graded space $\frakC_{\MRO}(\frakg)$ can be endowed with a curved graded Lie algebra structure; 
		\item a modified Rota-Baxter operator $R$ of weight $\kappa$ on $(\frakg, \ell)$ is equivalent to a Maurer-Cartan element $\tau$ in this curved graded Lie algebra;
		\item for such an operator $R$, the underlying complex of the twisted dg Lie algebra by $\tau$, denoted by $(\frakC_{\MRO}(\frakg),l_1^\tau)$, is isomorphic to the cochain complex $\rmC_{\MRO}^\bullet(\frakg)$ of the modified Rota-Baxter operator $R$. 
	\end{enumerate}
\end{prop}
\begin{proof}
\begin{enumerate}
    \item Consider $\frakg$ as a graded space concentrated in degree $0$. Define $\nu=-s\circ\ell\circ(s^{-1}\otimes s^{-1})$. Then $s^{-1}\nu\in\Hom((s\frakg)^{\odot 2},\frakg)\subset\frakC_{\MRO}(\frakg)$. For $f\in \Hom((s\frakg)^{\odot n}, \frakg)$ and $g\in \Hom((s\frakg)^{\odot k}, \frakg)$, define
	\begin{align*}
		\overline{l_2}(f\otimes g)=(-1)^ns^{-1}\nu\{sf, sg\}+f\{\nu\{sg\}\}+(-1)^{nk+k+1}s^{-1}\nu\{sg, sf\}-(-1)^{nk}g\{\nu\{sf\}\}.
	\end{align*}
	
	We claim that  $\Big(\frakC_{\MRO}(\frakg), \overline{l_0}=-\kappa s^{-1}\nu, \overline{l_1}=0,\overline{l_2}\Big)$ forms a curved dg Lie algebra.
	Indeed, it is immediate that $\overline{l_1}(\overline{l_0})=0$ and $\overline{l_1}\circ \overline{l_2}=\overline{l_2}\circ(\overline{l_1}\otimes \Id+\Id\otimes \overline{l_1})$. The skew-symmetry and the graded Jacobi identity follow from the twisting procedure in Theorem \ref{thm:twisted L_infty=sC_MRBL as complex}. More precisely, $\frakC_{\MRO}(\frakg)$ is an $L_\infty$-subalgebra of the twisted $L_\infty$-algebra $(\frakC_{\MRL}(\frakg),\{l_n^\alpha\}_{n\geqslant 1})$; in fact, it is a dg Lie algebra. Hence the skew-symmetry and Jacobi identity follow from the fact that $\overline{l_2}=l_2^\alpha$ when restrict to $\frakC_{\MRO}(\frakg)$. It remains to show that $\overline{l_1}\circ \overline{l_1}=-\overline{l_2}\circ(\overline{l_0}\otimes \Id)$. By definition, 
	\begin{align*}
		\overline{l_2}(\overline{l_0}\otimes g)&=\overline{l_2}(-\kappa s^{-1}\nu\otimes g)\\
		&=-s^{-1}\nu\{\kappa \nu, sg\}-\kappa s^{-1}\nu\{\nu\{sg\}\}-(-1)^{k+1}s^{-1}\nu\{sg, \kappa \nu\}+g\{\nu\{\kappa \nu\}\}\\
        &=-\kappa s^{-1}\left(\nu\{\nu, sg\}+\nu\{\nu\{sg\}\}+(-1)^{k+1}\nu\{sg, \nu\}\right)+\kappa g\{\nu\{\nu\}\}.
	\end{align*}
	Moreover, it follows from \eqref{eq:NR bracket=0} that 
	\begin{align*}
		0&=\frac{1}{2}[\nu,\nu]_\NR=\nu\{\nu\}\\
        &=\sum_{\substack{\sigma\in\Sh(2,1)\\ \sigma(1)<\sigma(3)}}\nu(\nu\otimes \Id)r_\sigma+\sum_{\substack{\sigma\in\Sh(1,2)\\ \sigma(1)<\sigma(2)}}\nu(\Id\otimes \nu)r_\sigma\\
        &=\nu(\nu\otimes\Id)+\nu(\nu\otimes\Id)r_{132}+\nu(\Id\otimes\nu)\\
        &=\nu(\nu\otimes\Id)+\nu(\nu\otimes\Id)r_{132}+\nu(\nu\otimes\Id)r_{231}.
	\end{align*}
	Then we have 
	\begin{align*}
		\nu\{\nu,sg\}+(-1)^{k+1}\nu\{sg,\nu\}&=\sum_{\substack{\sigma\in\Sh(2,k)\\ \sigma(1)<\sigma(3)}}\nu(\nu\otimes sg)r_\sigma+(-1)^{k+1}\sum_{\substack{\sigma\in\Sh(k,2)\\ \sigma(1)<\sigma(k+1)}}\nu(sg\otimes \nu)r_\sigma\\
        &=\sum_{\substack{\sigma\in\Sh(2,k)\\ \sigma(1)<\sigma(3)}}\nu(\nu\otimes sg)r_\sigma+(-1)^{k+1}\sum_{\substack{\sigma\in\Sh(k,2)\\ \sigma(1)<\sigma(k+1)}}\nu r_{21}(sg\otimes \nu)r_\sigma\\
        &=\sum_{\substack{\sigma\in\Sh(2,k)\\ \sigma(1)<\sigma(3)}}\nu(\nu\otimes sg)r_\sigma+\sum_{\substack{\sigma\in\Sh(2,k)\\ \sigma(1)>\sigma(3)}}\nu(\nu\otimes sg)r_\sigma\\
        &=\sum_{\sigma\in\Sh(2,k)}\nu(\nu\otimes sg)r_\sigma,
	\end{align*}
    and
	\begin{align*}
		\nu\{\nu\{sg\}\}&=\sum_{\sigma\in\Sh(k,1)}\nu\{\nu(sg\otimes\Id)r_\sigma\}\\
        &=\sum_{\sigma\in\Sh(k,1)}\sum_{\pi\in\Sh(k+1,1)}\nu(\nu(sg\otimes\Id)r_\sigma\otimes\Id)r_\pi\\
        &=\sum_{\sigma\in\Sh(k,1,1)}\nu(\nu\otimes\Id)(sg\otimes\Id\otimes\Id)r_\sigma\\
        &=-\sum_{\sigma\in\Sh(k,1,1)}\nu(\nu\otimes\Id)r_{132}(sg\otimes\Id\otimes\Id)r_\sigma-\sum_{\sigma\in\Sh(k,1,1)}\nu(\nu\otimes\Id)r_{231}(sg\otimes\Id\otimes\Id)r_\sigma\\
        &=-\sum_{\sigma\in\Sh(k,1,1)}\nu(\nu\otimes\Id)(sg\otimes\Id\otimes\Id)r_\sigma-\sum_{\sigma\in\Sh(1,1,k)}\nu(\nu\otimes\Id)(\Id\otimes\Id\otimes sg)r_\sigma\\
        &=-\sum_{\sigma\in\Sh(k,1,1)}\nu(\nu\otimes\Id)(sg\otimes\Id\otimes\Id)r_\sigma-\sum_{\sigma\in\Sh(2,k)}\nu(\nu\otimes\Id)(\Id\otimes\Id\otimes sg)r_\sigma\\
        &\quad -\sum_{\substack{\sigma\in\Sh(1,1,k)\\ \sigma(1)>\sigma(2)}}\nu(\nu\otimes\Id)(\Id\otimes\Id\otimes sg)r_\sigma\\
        &=-\sum_{\sigma\in\Sh(k,1,1)}\nu(\nu\otimes\Id)(sg\otimes\Id\otimes\Id)r_\sigma-2\sum_{\sigma\in\Sh(2,k)}\nu(\nu\otimes\Id)(\Id\otimes\Id\otimes sg)r_\sigma.
	\end{align*}
    Therefore, 
    \begin{align*}
    \nu\{\nu\{sg\}\}&=\sum_{\sigma\in\Sh(k,1,1)}\nu(\nu\otimes\Id)(sg\otimes\Id\otimes\Id)r_\sigma\\
    &=-\sum_{\sigma\in\Sh(2,k)}\nu(\nu\otimes\Id)(\Id\otimes\Id\otimes sg)r_\sigma\\
    &=-\sum_{\sigma\in\Sh(2,k)}\nu(\nu\otimes sg),
    \end{align*}
	and hence $-\overline{l_2}(\overline{l_0}\otimes g)=0=\overline{l_1}\circ\overline{l_1}(g)$, which proves that $\frakC_{\MRO}(\frakg)$ is a curved graded Lie algebra.
	
	\item Since $\frakg$ is concentrated in degree $0$, we have $\frakC_{\MRO}(\frakg)_{-1}=\Hom(s\frakg,\frakg)$. Take $\tau\in \Hom(s\frakg,\frakg)$. Then $\tau$ satisfies the Maurer-Cartan equation
	$$\overline{l_0}-\frac{1}{2}\overline{l_2}(\tau\otimes \tau)=0,$$
	if and only if
	$$-\kappa s^{-1}\nu+s^{-1}\nu\{s\tau, s\tau\}-\tau\nu\{s\tau\}=0,$$
	which is precisely Equation \eqref{eq:tau in MC-eq sym version}. 
	Define $R=\tau\circ s:\frakg\rightarrow \frakg$. Then $\tau$ is a Maurer-Cartan element if and only if $R$ is a modified Rota-Baxter operator of weight $\kappa$ on $(\frakg,\ell)$.
	
	\item Now let $R$ be a modified Rota-Baxter operator on $(\frakg,\ell)$. It corresponds to the Maurer-Cartan element $\tau=R\circ s^{-1}$ in the curved dg Lie algebra $(\frakC_{\MRO}(\frakg),\overline{l_0}=-\kappa s^{-1}\nu,\overline{l_1}=0,\overline{l_2})$. For $g\in \Hom((s\frakg)^{\otimes k},\frakg)$, we have
	\begin{align*}
		\overline{l_1}^{\tau}(g)=\ &\overline{l_1}(g)-\overline{l_2}(\tau\otimes g)\\
		=\ &s^{-1}\nu\{s\tau, sg\}-\tau\nu\{sg\}+s^{-1}\nu\{sg, s\tau\}+(-1)^kg\{\nu\{s\tau\}\},
	\end{align*}
	which corresponds to $\partial_\MRO^n(\widehat{g})$ under the isomorphism \eqref{iso: widehat}. Hence the underlying complex of the twisted dg Lie algebra $\frakC_{\MRO}(\frakg)$ by the Maurer-Cartan element $\tau$ is isomorphic to the cochain complex $\rmC_{\MRO}^\bullet(\frakg)$ of modified Rota-Baxter operator $R$.
\end{enumerate}
\end{proof}

\medskip

\section{Modified Rota-Baxter associative algebras and modified Rota-Baxter Lie algebras}
\label{subsec: modified Rota-Baxter associative algebras and modified Rota-Baxter Lie algebras}

By Remark \ref{rmk: sym (co)operads to nonsym (co)operads} and a similar approach, we can obtain a series of results for modified Rota-Baxter associative algebras that are analogous to those established for modified Rota-Baxter Lie algebras. In this section, we state with proof the corresponding results for modified Rota-Baxter associative algebras and also describe how to obtain  a homotopy  modified Rota-Baxter Lie algebra from a homotopy modified Rota-Baxter associative algebra via a morphism between their dg operads.

\subsection{The ``minimal model'' of modified Rota-Baxter associative algebras}\

Inspired by Definition \ref{def:MRBO on associartive algebra}, we obtain the operad for modified Rota-Baxter associative algebras of weight $\kappa$, given by $\MRBA=\calF(M)/I$, where $\calF(M)$ is the free operad generated by $M=\bfk\,\mu\oplus\bfk\,R$, and $I$ is the operadic ideal generated by 
$$
\mu\circ(R\otimes R)-R\circ\mu\circ(\Id\otimes R)-R\circ\mu\circ(R\otimes \Id)-\kappa\,\mu.
$$

\begin{defn}\label{def:operad for homotopy modified Rota-Baxter algebras}
    The dg operad of homotopy modified Rota-Baxter algebras of weight $\kappa$, denoted by $\MRBinfty$, is the free operad generated by 
    $$
    \{m_n\}_{n\geqslant 2}, \quad |m_n|=n-2\qquad \text{and}\qquad \{R_n\}_{n\geqslant 1}, \quad |R_n|=n-1,
    $$
    equipped with a differential $\partial$ given by
    \begin{align*}
	\partial(m_n)=  \sum_{j=2}^{n-1}\sum_{i=1}^{n-j+1}(-1)^{i+j(n-i)}m_{n-j+1}\circ_i m_j,
    \end{align*}
    and
    \begin{align*}
	\partial(R_n)&=\sum_{\substack{2\leqslant p\leqslant n\\0\leqslant q\leqslant p\\2|(p-q)}}\sum_{\substack{1\leqslant i_1<\dots<i_q\leqslant p\\ r_1+\dots+r_q+p-q=n\\ r_1,\dots,r_q\geqslant 1}} (-1)^{\alpha}(-\kappa)^{\frac{p-q}{2}}\Big(\big((m_p\circ_{i_1}R_{r_1})\circ_{i_2+r_1-1} R_{r_2}\big)\dots\Big)\circ_{i_q+r_1+\dots+r_{q-1}-q+1}R_{r_q}\\
	&+\notag\sum_{{\substack{2\leqslant p\leqslant n \\ 1\leqslant q\leqslant p\\ 2|(p-q)
	}}}\sum_{\substack{ r_1+\dots+r_q+p-q=n\\r_1, \dots, r_q\geqslant 1\\1\leqslant i\leqslant r_1\\1\leqslant k_1<\dots< k_{q-1}\leqslant p }}(-1)^{\beta}(-\kappa)^{\frac{p-q}{2}}\Big(R_{r_1}\circ_i \Big(\big((( m_p\circ_{k_1}R_{r_2})\circ_{k_2+r_2-1} R_{r_3})\dots \big)\circ_{k_{q-1}+r_2+\dots+r_{q-1}-q+2}R_{r_q}\Big)\Big),
    \end{align*}
where $\alpha$ and $\beta$ are the same as those appearing in Equations \eqref{eq:differential of l_n in MRBLinfty} and \eqref{eq:differential of R_n in MRBLinfty}.
\end{defn}
The action of the differential operator $\partial$ on generators can be expressed by trees as follows.
\begin{align*}
	\begin{tikzpicture}[scale=0.9]
		\tikzstyle{every node}=[thick,minimum size=4pt, inner sep=1pt]
        \node(r)at(0,-0.5){};
		\node(v1)at(0,0)[circle, fill=black, label=right:$m_n$]{};
		\node(v1-1)at(-0.8,0.8){};
		\node(v1-2)at(0,0.8){};
		\node(v1-3)at(0.8,0.8){};
        \node(partial)at(-1,0.4){$\partial$};
        \draw(r)--(v1);
		\draw(v1)--(v1-1);
		\draw(v1)--(v1-2);
		\draw(v1)--(v1-3);
		\draw [dotted] (-0.4,0.4)--(0.4,0.4);
	\end{tikzpicture}
    \begin{tikzpicture}[scale=0.9,descr/.style={fill=white}]
			\tikzstyle{every node}=[thick,minimum size=4pt, inner sep=1pt]
            \node(r)at(0,-0.5){};
			\node(v1) at (0,0)[fill=black, circle,label=right:{\small$m_{n-j+1}$}]{};
			\node(v1-1) at (-0.8,0.8){};
			\node(v2) at(0,0.8)[fill=black,circle,label=right:{\small$m_j$}]{};
			\node(v1-2) at(0.8,0.8){};
            \node(coefficient)at(-0.8,0.4)[label=left:{$=\,\sum\limits_{j=2}^{n-1} \sum\limits_{i=1}^{n-j+1}(-1)^{i+j(n-i)}$}]{};
            \node(dot)at(1.5,0.3)[label=right:{,}]{};
			\node(v2-1)at (-0.5,1.3){};
			\node(v2-2) at(0.5,1.3){};
            \draw(r)--(v1);
			\draw(v1)--(v1-1);
			\draw(v1)--(v1-2);
			\draw(v2)--(v2-1);
			\draw(v2)--(v2-2);
			\draw[dotted](-0.4,0.4)--(0.4,0.4);
			\draw[dotted](-0.2,1)--(0.2,1);
			\path[-,font=\scriptsize]
			(v1) edge node[descr]{{\tiny$i$}} (v2);
		\end{tikzpicture}
\end{align*}
\begin{align*}
	&\begin{tikzpicture}[scale=0.9]
		\tikzstyle{every node}=[thick,minimum size=4pt, inner sep=1pt]
        \node(modify the height)at(0,-1){};
        \node(r)at(0,-0.5){};
		\node(v1)at(0,0)[circle, draw, label=right:$R_n$]{};
		\node(v1-1)at(-0.8,0.8){};
		\node(v1-2)at(0,0.8){};
		\node(v1-3)at(0.8,0.8){};
        \node(partial)at(-1,0.4){$\partial$};
        \draw(r)--(v1);
		\draw(v1)--(v1-1);
		\draw(v1)--(v1-2);
		\draw(v1)--(v1-3);
		\draw [dotted] (-0.4,0.4)--(0.4,0.4);
	\end{tikzpicture}
    \begin{tikzpicture}[scale=0.9,descr/.style={fill=white}]
			\tikzstyle{every node}=[thick,minimum size=4pt, inner sep=1pt]
            \node(r)at(0,-0.5){};
			\node(v1) at (0,0)[fill=black, circle, label=right:{\ \,\small$m_p$}]{};
			\node(v1-1) at(-2,1){};
			\node(v2) at (-0.8,1) [circle, draw, label=right:{\small$R_{r_1}$}]{};
			\node(v1-2) at (0,1){};
			\node(v3) at(0.8,1)[circle, draw, label=right:{\small$R_{r_q}$}]{};
			\node(v1-3) at(2,1){};
            \node(coefficient)at(-2,0.4)[label=left:{$=\,\sum\limits_{\substack{2\leqslant p\leqslant n\\0\leqslant q\leqslant p\\2\mid(p-q)}}\sum\limits_{ \substack{r_1+\dots+r_q+p-q=n\\ 1\leqslant i_1<\dots<i_q\leqslant p\\r_1,\dots,r_q\geqslant 1}}(-1)^{\alpha}(-\kappa)^{\frac{p-q}{2}}$}]{};
			\node(v2-1) at(-1.3,1.5){};
			\node(v2-2) at (-0.3,1.5){};
			\node(v3-1) at (0.3,1.5){};
			\node(v3-2) at(1.3,1.5){};
            \draw(r)--(v1);
			\draw(v1)--(v1-1);
			\draw(v1)--(v1-2);
			\draw(v1)--(v1-3);
			\draw(v2)--(v2-1);
			\draw(v2)--(v2-2);	
			\draw(v3)--(v3-1);
			\draw(v3)--(v3-2);
			\draw[dotted](-1,0.5)--(-0.6,0.5);
			\draw[dotted](1,0.5)--(0.6,0.5);
			\draw[dotted](-0.3,0.5)--(0.3,0.5);
			\draw[dotted](-0.6,1.2)--(-1,1.2);
			\draw[dotted](0.6,1.2)--(1,1.2);
			\path[-,font=\scriptsize]
			(v1) edge node[descr]{{\tiny$i_1$}} (v2)
			edge node[descr]{{\tiny$i_q$}} (v3);
		\end{tikzpicture}\\
&\hspace{2.7cm}
	\begin{tikzpicture}[scale=0.9,descr/.style={fill=white}]
			\tikzstyle{every node}=[thick,minimum size=4pt, inner sep=1pt]
            \node(r)at(0,-0.5){};
			\node(v1) at (0,0)[circle,draw,label=right:{\small $\ \,R_{r_1}$}]{};
			\node(v1-1) at (-1.5,0.6){};
			\node(v1-2) at(1.5,0.6){};
			\node(v2) at(0,0.8)[circle,fill=black,label=right:{\small $\ \,m_p$}]{};
			\node(v2-1) at(-1.5,1.4){};
			\node(v2-2) at (0,1.6){};
			\node(v2-3) at(1.5,1.4){};
			\node(v3) at (-0.8, 1.8)[circle,draw,label=right:{\small $R_{r_2}$}]{};
			\node(v3-1) at (-1.3,2.3){};
			\node(v3-2) at (-0.3,2.3){};
			\node(v4) at(0.8,1.8)[circle,draw,label=right:{\small $R_{r_q}$}]{};
			\node(v4-1) at (0.3,2.3){};
			\node(v4-2) at(1.3,2.3){};
            \node(coefficient)at(-1.5,0.6)[label=left:{$+\sum\limits_{{ \substack{2\leqslant p\leqslant n \\ 1\leqslant q\leqslant p\\2\mid(p-q)
				}}}\sum\limits_{ \substack{ r_1+\dots+r_q+p-q=n\\r_1, \dots, r_q\geqslant 1\\1\leqslant i\leqslant r_1\\1\leqslant k_1<\dots< k_{q-1}\leqslant p }}(-1)^{\beta}(-\kappa)^{\frac{p-q}{2}}$}]{};
            \node(dot) at(2,0.6)[label=right:{.}]{};
            \draw(r)--(v1);
			\draw(v1)--(v1-1);
			\draw(v1)--(v1-2);
			\path[-,font=\scriptsize]
			(v1) edge node[descr]{{\tiny$i$}} (v2);
			\draw(v2)--(v2-1);
			\draw(v2)--(v2-2);
			\draw(v2)--(v2-3);
			\path[-,font=\scriptsize]
			(v2) edge node[descr]{{\tiny$k_1$}} (v3)
			edge node[descr]{{\tiny$k_{q-1}$}} (v4);
			\draw(v3)--(v3-1);
			\draw(v3)--(v3-2);
			\draw(v4)--(v4-1);
			\draw(v4)--(v4-2);
			\draw[dotted](-0.7,0.4)--(0.7,0.4);
			\draw[dotted](-0.9,1.3)--(-0.5,1.3);\draw[dotted](-0.2,1.3)--(0.1,1.3);\draw[dotted](0.6,1.3)--(0.9,1.3);
			\draw[dotted](-1,2)--(-0.6,2);
			\draw[dotted](1,2)--(0.6,2);
		\end{tikzpicture}
\end{align*}

\begin{thm}\label{thm:minimal model for MRBA}
    \begin{enumerate}
        \item The dg operad $\MRBinfty$ is a cofibrant resolution of the operad $\MRBA$.
        \item When  $\sqrt{-\kappa}$ exists in the ground field $\bfk$, there is an isomorphism of dg operads
        $$
        \RBinfty\cong\MRBinfty,
        $$
        where $\RBinfty$ is the minimal model of Rota-Baxter associative algebras of weight $\lambda$ introduced in \cite{WZ24}.
        \item The operad $\MRBA$ admits a minimal model if and only if $\sqrt{-\kappa}$ exists in $\bfk$.
    \end{enumerate}
\end{thm}

\subsection{From modified Rota-Baxter associative  algebras to modified Rota-Baxter Lie algebras}
\label{subsec: from modified Rota-Baxter associative algebras to modified Rota-Baxter Lie algebras}

  For a given modified Rota-Baxter associative algebra $(A,\mu,R)$ of weight $\kappa$, define $\ell:=[-,-]$ to be the commutator on $A$. It is straightforward to verify that $(A,\ell,R)$ is a modified Rota-Baxter Lie algebra of weight $\kappa$. Let $\MRBA_{\mathbb S}$ be the \textbf{regular symmetric operad} of $\MRBA$ as in \cite[Subsection 5.9.11]{LV12}. The above construction then yields a morphism of symmetric operads 
\begin{align*}
\phi: \MRBL&\longrightarrow\MRBA_{\mathbb S}\\
\ell&\mapsto \sum_{\sigma\in\mathbb S_2}\mu\otimes\sigma,\\
R&\mapsto R.
\end{align*}
In this section, we will give an analogue of this morphism between the operads of homotopy modified Rota-Baxter associative algebras and homotopy modified Rota-Baxter Lie algebras.

Let $(\MRBinfty)_{\mathbb S}$ be the regular symmetric operad of $\MRBinfty$. Explicitly, the generating $\mathbb S$-module $M_{\mathbb S}$ of the quasi-free symmetric dg operad $(\MRBinfty)_{\mathbb S}$ is given by
$$
M_{\mathbb S}(1)=\bfk\,R_1\otimes\bfk[\mathbb S_1],
\qquad 
M_{\mathbb S}(n)=(\bfk\,R_n\oplus \bfk\,m_n)\otimes\bfk[\mathbb S_n]\quad (n\geqslant 2).
$$
We still write $m_n=m_n\otimes\id_{\mathbb S_n}$ and $R_n=R_n\otimes\id_{\mathbb S_n}$ for the identity permutation $\id_{\mathbb S_n}$. The action of the differential on the generators is given by
\begin{align*}
    \partial(m_n\otimes \sigma)=\Bigg(\sum_{j=2}^{n-1}\sum_{i=1}^{n-j+1}(-1)^{i+j(n-i)}m_{n-j+1}\circ_i m_j\Bigg)\otimes\sigma,
\end{align*}
and
\begin{align*}
    \partial(R_n\otimes\sigma)&=\sum_{ \substack{2\leqslant p\leqslant n\\0\leqslant q\leqslant p\\2\mid(p-q)}}\sum_{ \substack{r_1+\dots+r_q+p-q=n\\ 1\leqslant i_1<\dots<i_q\leqslant p\\r_1,\dots,r_q\geqslant 1}}(-1)^{\alpha}(-\kappa)^{\frac{p-q}{2}}\Big(\big(((m_p\circ_{i_1}R_{r_1})\circ_{i_2+r_1-1}R_{r_2})\dots\big)\circ_{i_q+r_1+\dots+r_{q-1}-q+1} R_{r_q}\Big)\otimes \sigma\\
    &\quad+\sum_{{\substack{2\leqslant p\leqslant n \\ 1\leqslant q\leqslant p\\2\mid(p-q)}}}\sum_{ \substack{ r_1+\dots+r_q+p-q=n\\r_1, \dots, r_q\geqslant 1\\1\leqslant i\leqslant r_1\\1\leqslant k_1<\dots< k_{q-1}\leqslant p }}(-1)^{\beta}(-\kappa)^{\frac{p-q}{2}}\\
    &\qquad\Big(R_{r_1}\circ_i\Big((((m_p\circ_{k_1}R_{r_2})\circ_{k_2+r_2-1}R_{r_3})\dots)\circ_{k_{q-1}+r_2+\dots+r_{q-1}-q+2}R_{r_q}\Big)\Big)\otimes\sigma,
\end{align*}
where $\alpha$ and $\beta$ are as in Equation \eqref{eq:differential of R_n in MRBLinfty}. 
\begin{prop}
    \label{prop:from MRBAinfty to MRBLinfty}
    There is a morphism of symmetric dg operads $\Phi:\MRBLinfty\longrightarrow(\MRBinfty)_{\mathbb S}$ induced by $\Phi(\ell_n)=\sum\limits_{\sigma\in\mathbb S_n}\sgn(\sigma)m_n\otimes\sigma$ for $n\geqslant 2$, and $\Phi(R_n)=\sum\limits_{\sigma\in\mathbb S_n}\sgn(\sigma)R_n\otimes\sigma$ for $n\geqslant 1$.
\end{prop}
\begin{proof}
    It suffices to show that $\Phi$ commutes with the differential on the generators. On one hand, 
    \begin{align*}
        \partial\Phi(\ell_n)=\sum_{\sigma\in\mathbb S_n}\sum_{j=2}^{n-1}\sum_{i=1}^{n-j+1}(-1)^{i+j(n-i)}\sgn(\sigma)(m_{n-j+1}\circ_i m_j)\otimes\sigma.
    \end{align*}
    On the other hand,
    \begin{align*}
        \Phi\partial(\ell_n)&=\Phi\Big(\sum_\tau\sum_{j=2}^{n-1}\sum_{i=1}^{n-j+1}(-1)^{i+j(n-i)}\sgn(\tau)(\ell_{n-j+1}\circ_i \ell_j)\cdot\tau\Big)\\
        &=\sum_\tau\sum_{j=2}^{n-1}\sum_{i=1}^{n-j+1}(-1)^{i+j(n-i)}\sum_{\substack{\sigma_1\in\mathbb S_{n-j+1}\\\sigma_2\in\mathbb S_j}}\sgn(\tau)\sgn(\sigma_1)\sgn(\sigma_2)((m_{n-j+1}\otimes\sigma_1)\circ_i(m_j\otimes\sigma_2))\cdot\tau,
    \end{align*}
    where $\sum_\tau$ ranges over all permutations $\tau\in\mathbb S_n$ such that the corresponding tree monomials are shuffle tree monomials. By the equivariance of symmetric operads, any element of the form $(m_{n-j+1}\circ_i m_j)\otimes\sigma$ can be written uniquely as shuffle tree monomial $((m_{n-j+1}\otimes\sigma_1)\circ_{i'}(m_j\otimes\sigma_2))\cdot\tau$. 
    Thus it suffices to compare the signs of the corresponding terms. For fixed $\sigma$ and $i$, choose $\sigma_1$, $\sigma_2$, $\tau$ and $k$ such that
    \begin{align*}
        (m_{n-j+1}\circ_i m_j)\otimes\sigma&=((m_{n-j+1}\otimes\sigma_1)\circ_k(m_j\otimes\sigma_2))\cdot\tau\\
        &=(m_{n-j+1}\circ_{\sigma_1(k)} m_j)\otimes\sigma_1'\sigma_2'\tau.
    \end{align*}
    where $\sigma_1'=\sigma_1\langle \underbrace{1,\dots,1}_{k-1},j,\underbrace{1,\dots,1}_{n-j+1-k}\rangle$ and $\sigma_2'=\id_{\mathbb S_{i-1}}\oplus\sigma_2\oplus\id_{\mathbb S_{n-i}}$. 
    Then $\sigma_1(k)=i$ and $\sigma=\sigma_1'\sigma_2'\tau$. Note that $\sgn(\sigma_1')=(-1)^{(j-1)(\sigma_1(k)-k)}\sgn(\sigma_1)$ and $\sgn(\sigma_2')=\sgn(\sigma_2)$. Hence the coefficient of $(m_{n-j+1}\circ_i m_j)\otimes\sigma=((m_{n-j+1}\otimes\sigma_1)\circ_k(m_j\otimes\sigma_2))\cdot\tau$ is 
    \begin{align*}
        (-1)^{i+j(n-i)}\sgn(\sigma)&=(-1)^{i+j(n-i)}\sgn(\sigma_1'\sigma_2'\tau)\\
        &=(-1)^{i+j(n-i)}(-1)^{(j-1)(\sigma_1(k)-k)}\sgn(\sigma_1)\sgn(\sigma_2)\sgn(\tau)\\
        &=(-1)^{k+j(n-k)}\sgn(\sigma_1)\sgn(\sigma_2)\sgn(\tau).
    \end{align*}
    Therefore $\partial\Phi(\ell_n)=\Phi\partial(\ell_n)$. The identity  $\partial\Phi(R_n)=\Phi\partial(R_n)$ follows by an analogous computation.
\end{proof}

The proposition above says that every homotopy modified Rota-Baxter associative algebra $A$ of weight $\kappa$ induces a homotopy modified Rota-Baxter Lie algebra of weight $\kappa$ on the same underlying space $A$.

\bigskip

\textbf{Declaration of competing interest:}

The authors declare that they have no known competing financial interests or personal relationships that 
could have appeared to influence the work reported in this paper.

\textbf{Data availability:}

Data sharing is not applicable to this article, as no datasets were generated or analysed during the current study.

 \textbf{Acknowledgements:}

This work was supported by  the National Key R  $\&$ D Program of China (No. 2024YFA1013803),  and by Shanghai Key Laboratory of PMMP (No.
22DZ2229014).

All results  in this paper have been obtained  by hand and the authors take full responsibility of the correctness of the results in this paper.
 AI was used for checking the computations and for revising the paper.

\end{document}